\documentclass[11pt,a4paper]{article}
\usepackage[T1]{fontenc}
\usepackage{lmodern}
\usepackage[margin=25mm]{geometry}
\usepackage{amsmath,amssymb,amsthm,mathtools,booktabs,array}
\usepackage{microtype}
\usepackage[hidelinks,bookmarksnumbered,bookmarksdepth=2]{hyperref}

\numberwithin{equation}{section}
\allowdisplaybreaks[2]
\newtheorem{theorem}{Theorem}
\newtheorem{lemma}{Lemma}
\newtheorem{corollary}{Corollary}

\newcommand{\Prob}{\mathbb P}
\newcommand{\ee}{\mathrm e}
\newcommand{\norm}[1]{\lVert#1\rVert}
\newcommand{\dist}{\operatorname{dist}}
\newcommand{\one}{\mathbf 1}
\newcommand{\R}{\mathbb R}
\newcommand{\K}{\mathcal K}
\newcommand{\D}{\mathcal D}
\newcommand{\T}{\mathcal T}
\newcommand{\atopstep}[1]{\par\smallskip\noindent\textbf{#1}\quad}
\title{Root-Superlinear Convergence of the Three-Dimensional Barzilai--Borwein Method and the Choice of Initial Points}
\author{Ran Gu\thanks{NITFID, School of Statistics and Data Science, LPMC, KLMDASR, LEBPS and AAIS, Nankai University, Tianjin 300071, China (\href{mailto:rgu@nankai.edu.cn}{\texttt{rgu@nankai.edu.cn}}).}}
\date{}
\hypersetup{pdftitle={Root-Superlinear Convergence of the Three-Dimensional Barzilai--Borwein Method and the Choice of Initial Points},pdfauthor={Ran Gu}}

\begin{document}
\maketitle

\begin{abstract}
Barzilai--Borwein (BB) step sizes are widely used to accelerate gradient methods in both unconstrained and constrained optimization.
On strictly convex quadratics, BB can converge superlinearly in two dimensions. For $n\ge4$, BB1 can fail to do so on an open set of problems and initial points.
We characterize root-superlinear convergence of BB1 and BB2 in three dimensions.
Assume an exact first line search, distinct unequally spaced Hessian eigenvalues, and three nonzero initial gradient components in an eigenbasis.
Convergence is root-superlinear if and only if a reciprocal step size comes within a positive, spectrum-dependent threshold of an eigenvalue at least once. Such initial points form a nonempty open set. For almost every point in it, no component ever vanishes.
In the superlinear case we obtain the eventual bound $\exp[-\exp(c\sqrt n)]$ on the gradient norm for some $c>0$.
For fixed relative spectral gaps and a uniform initial error direction, the probability of root-superlinear convergence for BB1 tends to one as the condition number grows. With the same fixed gaps, BB2 converges root-superlinearly from every initial point for all sufficiently large condition numbers.
\end{abstract}


\section{Introduction}\label{sec:intro}
Barzilai--Borwein (BB) step sizes can accelerate gradient methods. They are also used in spectral projected gradient methods on convex sets~\cite{BMR}.
Barzilai and Borwein~\cite{BB} analyzed superlinear convergence on two-dimensional strictly convex quadratics. For the longer step (BB1), Li, Jiang, and Hong~\cite{LiJiangHong} found in every dimension $n\ge4$ an open set of problems and initial points with two-sided geometric bounds on the gradient norm, even with an exact first line search.
This leaves open which initial points yield root-superlinear convergence in three dimensions. We study both BB1 and the shorter step (BB2).

On a quadratic, a step size equal to the reciprocal of a Hessian eigenvalue eliminates the corresponding gradient component.
If the step size is merely close to this value, the component shrinks temporarily but can still influence later step sizes and even become the largest component again.
Can one such close approach determine the asymptotic rate?

In two dimensions, Dai~\cite{Dai2013} related gradient bounds to the initial point and condition number. Huang, Dai, and Liu~\cite{HDL} used past BB steps to design a finitely terminating variant.
In any dimension, Raydan~\cite{Raydan} proved global convergence on strictly convex quadratics and Dai and Liao~\cite{DL} gave a uniform $R$-linear bound.
For BB1, Li and Sun~\cite{LiSun} obtained the factor $1-1/\kappa$, where $\kappa$ is the condition number of the Hessian.
A geometric upper bound allows the gradient norm to decay faster. To establish root-superlinear convergence, one must further determine
whether the gradient norm can eventually become smaller than any given geometric sequence \(q^n\), where \(0<q<1\).

Dai and Fletcher~\cite{DF} modeled log ratios of gradient component magnitudes. Their model predicts superlinear convergence in three dimensions and possibly only linear convergence in four. Omitted terms can reverse the order of nearly equal magnitudes. Endpoint contributions can nearly cancel, making the distance from the Rayleigh quotient to the middle eigenvalue tiny and its logarithm large in magnitude.

For cyclic steepest descent (CSD), Gu~\cite{GuCSD} confirmed the model's prediction of superlinear convergence when the number of distinct eigenvalues is less than twice the cycle length. CSD uses the gradient at the start of a cycle. BB uses the preceding gradient~\cite{ZouMagoulesReview}, so we must track two consecutive gradients.
Gu's results on dimension and superlinear convergence for cyclic BB, limited memory steepest descent and related methods~\cite{GuRitz} do not cover three-dimensional BB.

When one component vanishes, the other two can remain equal in magnitude if the reciprocal step size is the midpoint of their eigenvalues. When the third component is merely small, we must bound the time the leading pair takes to separate. The small component can then catch up and form a new nearly equal pair. We must determine whether repeated waits can limit convergence to a geometric rate.

We estimate one wait by comparing consecutive steps. Even if the magnitudes nearly agree now, their previous gap affects the next BB update. In three dimensions only one component can catch up with the leading pair. We compare the spread of all three magnitudes before and after it joins the pair. If repeated waits kept the spread at one scale too long, this comparison would force it above its maximum at that scale.
This bounds the total time spent at each scale, even when the leading pair changes several times.

For both rules, Theorem~\ref{thm:main} characterizes root-superlinear convergence in three dimensions. A single reciprocal step size sufficiently close to an eigenvalue gives $\norm{g_n}\le\exp[-\exp(c\sqrt n)]$ eventually for some $c>0$. Otherwise the gradient norm has two-sided geometric bounds. The first case holds on a nonempty open set (Corollary~\ref{cor:open}).

For BB1, the sharp worst-case factor $(\kappa-1)/(\kappa+1)$~\cite{YangYuanSharp} is attained when only the two extreme gradient components are initially nonzero and equal in magnitude. Yet with fixed relative spectral gaps, the probability of root-superlinear convergence tends to one for a uniform initial error direction as $\kappa$ grows (Theorem~\ref{thm:prob}). For BB2 with the same fixed gaps, convergence is root-superlinear from every initial point for sufficiently large $\kappa$ (Theorem~\ref{thm:bbtwo}).

\section{Algorithm and main results}\label{sec:main}
Let
\[
f(x)=\frac12 x^\top Ax-b^\top x,\qquad A\in\R^{3\times3}\ \text{symmetric positive definite},
\]
and set \(x_*=A^{-1}b\) and \(g_n=A(x_n-x_*)\). Assume
\begin{equation}
 \Lambda=\{\lambda_1,\lambda_2,\lambda_3\},\qquad
 0<\lambda_1<\lambda_2<\lambda_3,\qquad
 2\lambda_2\ne\lambda_1+\lambda_3 .
 \label{eq:spectrum}
\end{equation}
Vector norms are Euclidean norms, and matrix norms are the corresponding induced norms.
Write \(D=\lambda_3-\lambda_1\) and \(L_s=I-A/s\).
Let \(s_n\) denote the reciprocal of the step size in \(x_{n+1}=x_n-g_n/s_n\).
We stop if \(g_n=0\) and put all subsequent gradients equal to zero.
For the first step, differentiating \(f(x_0-\alpha g_0)\) gives
\[
 -\norm{g_0}^2+\alpha g_0^\top A g_0.
\]
The second derivative is positive, so exact line search gives
\(s_0=g_0^\top A g_0/\norm{g_0}^2\) for both methods.
For the subsequent steps write \(d_n=x_{n+1}-x_n=-g_n/s_n\) and
\(y_n=g_{n+1}-g_n=Ad_n\). The two choices of reciprocal step size are
\[
 \begin{aligned}
 \mathrm{BB1}:\qquad
 s_{n+1}&=\frac{d_n^\top y_n}{d_n^\top d_n}
          =\frac{g_n^\top A g_n}{\norm{g_n}^2},\\
 \mathrm{BB2}:\qquad
 s_{n+1}&=\frac{y_n^\top y_n}{d_n^\top y_n}
          =\frac{g_n^\top A^2 g_n}{g_n^\top A g_n}.
 \end{aligned}
\]
In each quotient the common factor \(s_n^{-2}\) cancels.
Set \(\epsilon=0\) for BB1 and \(\epsilon=1\) for BB2, and let
\(h_n=A^{\epsilon/2}g_n\). Since \(g_{n+1}=g_n+Ad_n=L_{s_n}g_n\)
and \(A^{\epsilon/2}\) commutes with \(L_{s_n}\), the two methods take the common form~\cite{YangYuanSharp}
\begin{equation}\label{eq:bb}
 s_0=\frac{g_0^\top A g_0}{\norm{g_0}^2},\qquad
 s_{n+1}=\mu_n=\frac{h_n^\top A h_n}{\norm{h_n}^2},\qquad
 h_{n+1}=L_{s_n}h_n .
\end{equation}
In particular,
\[
 h_1=L_{s_0}h_0,\qquad h_2=L_{\mu_0}h_1,\qquad h_3=L_{\mu_1}h_2 .
\]
For BB1 we have \(s_0=s_1=\mu_0\). For BB2, \(s_1=\norm{Ag_0}^2/(g_0^\top Ag_0)\),
whereas \(1/s_0=h_0^\top A^{-1}h_0/\norm{h_0}^2\).
This difference at the first step will be important in Section~\ref{sec:prob}.

Let \(v_1,v_2,v_3\) be orthonormal eigenvectors with \(Av_i=\lambda_i v_i\).
With \(P_i=v_iv_i^\top\) define the amplitudes
\[
 G_{n,i}=\norm{P_i h_n}=|v_i^\top h_n|=\lambda_i^{\epsilon/2}|v_i^\top g_n|.
\]
Thus \(G_{n,i}\) is the absolute value of the coefficient of \(v_i\) in \(h_n\).
Call \(x_0\) full-spectrum if all three \(G_{0,i}\) are positive.
This condition is the same for the two methods. Squaring the amplitudes and summing gives
\begin{equation}\label{eq:norm-equivalence}
 \lambda_1^{\epsilon/2}\norm{g_n}\le\norm{h_n}\le
 \lambda_3^{\epsilon/2}\norm{g_n}.
\end{equation}
We say that the iteration converges root-superlinearly if
\(\lim_{n\to\infty}\norm{g_n}^{1/n}=0\).
Equivalently, for every \(0<q<1\), we have \(\norm{g_n}<q^n\) for all sufficiently large \(n\).
By \eqref{eq:norm-equivalence} and
\(\lambda_1\norm{x_n-x_*}\le\norm{g_n}\le\lambda_3\norm{x_n-x_*}\),
taking \(n\)-th roots gives the same criterion with \(h_n\) or \(x_n-x_*\) in place of \(g_n\).
Let \(\dist(s,\Lambda)=\min_i|s-\lambda_i|\).
\begin{theorem}[Necessary and sufficient condition for root-superlinear convergence]\label{thm:main}
Under \eqref{eq:spectrum} and \eqref{eq:bb}, there exist $0<\delta_A<D$ and $c>0$, depending only on $\Lambda$, such that each full-spectrum $x_0$ falls into exactly one of the following cases.
\begin{enumerate}
\item Some $k\ge0$ satisfies $\dist(s_k,\Lambda)<\delta_A$.
Then for some $N=N(x_0)$ and all $n\ge N$,
\begin{equation}
 \norm{g_n}\le \exp[-\exp(c\sqrt n)] .
 \label{eq:rate}
\end{equation}
In particular, the iteration converges root-superlinearly.
\item Every $k\ge0$ satisfies $\dist(s_k,\Lambda)\ge\delta_A$.
In this case there exist \(C>0\) and \(0<\rho<1\), depending only on \(\Lambda\), such that
\begin{equation}
 \left(\frac{\delta_A}{\lambda_3}\right)^n\norm{g_0}
 \le \norm{g_n}\le C\rho^n\norm{g_0}\qquad (n\ge0).
 \label{eq:linear}
\end{equation}
\end{enumerate}
\end{theorem}
If \(s_k\) is close to \(\lambda_i\), then in the update from \(g_k\) to \(g_{k+1}\)
the multiplier \(|1-\lambda_i/s_k|\) is small. To obtain \eqref{eq:rate}, one also needs to explain how the other two components evolve in subsequent iterations.

\begin{corollary}[Open set of initial points for root-superlinear convergence]\label{cor:open}
Under \eqref{eq:spectrum} and \eqref{eq:bb}, all full-spectrum initial points that yield root-superlinear convergence form a nonempty open set in \(\R^3\).
It contains an open ball about every full-spectrum $x_0$ with $s_0=\lambda_2$ or $s_1=\lambda_2$.
In this open set, almost every initial point has all three spectral components nonzero at all finite steps.
\end{corollary}
Here, ``almost every'' means that an exceptional set of volume zero may be excluded. A nonempty open set contains a small ball, hence has positive volume.
To further estimate the probability when initial points are chosen randomly, we need to specify the sampling method and how the matrix varies.
Let
\[
 D=\lambda_3-\lambda_1,\qquad
 t=\frac{\lambda_2-\lambda_1}{D},\qquad
 \kappa=\frac{\lambda_3}{\lambda_1},
\]
and define
\[
 d_*=\min(t,1-t),\qquad L=\log(4/d_*).
\]
Here \(Dd_*\) is the smaller of the two adjacent spectral gaps. Fixing \(t\) and varying \(\kappa\)
is equivalent to dividing the eigenvalues by \(\lambda_1\) and taking the resulting spectrum to be \(1,\ 1+t(\kappa-1),\ \kappa\).
For each method and a given \(A,b\), let \(\mathcal N\) be the set of initial points for which the iteration does not converge root-superlinearly.
Here and below, \(\Prob(\mathcal N)\) is shorthand for \(\Prob(x_0\in\mathcal N)\).
In the full-spectrum domain, Theorem~\ref{thm:main} expresses \(\mathcal N\) as a countable intersection of sets defined by inequalities involving continuous functions.
In the whole space, with the convention that after reaching the minimizer the gradient remains zero, the gradient at each step is a piecewise rational function of the initial point, hence measurable.
The measurability of this event is also immediate from the definition \(\norm{g_n}^{1/n}\to0\).
The sampling conditions below make the probability of non-full-spectrum initial points zero.

\begin{theorem}[BB1 with random initial directions]\label{thm:prob}
Assume \eqref{eq:spectrum} holds and iterate by \eqref{eq:bb} with \(\epsilon=0\). Assume that \(e=x_0-x_*\) is almost surely nonzero and that \(e/\norm e\) is uniformly distributed on the unit sphere. Let
\[
 \alpha=\frac{\log\sqrt2}{\log((1+t)/(1-t))}.
\]
For each fixed \(t\in(0,1)\setminus\{1/2\}\), there exists a constant \(C_t\) depending only on \(t\) such that for every \(\kappa>1\),
\begin{equation}\label{eq:probability}
 \Prob(x_0\in\mathcal N)\le C_t
 \begin{cases}
 \kappa^{-\alpha},&0<\alpha<2,\\
 (1+\log\kappa)\kappa^{-2},&\alpha=2,\\
 \kappa^{-2},&\alpha>2 .
 \end{cases}
\end{equation}
There are also absolute constants \(C_{\rm th},C_0,c_0>0\) independent of \(t,\kappa\). If the spectrum satisfies the additional condition \(\log\kappa\ge C_{\rm th} L^2\), then
\begin{equation}\label{eq:uniform-prob}
 \Prob(x_0\in\mathcal N)\le C_0\exp\left(-c_0\,\frac{\log\kappa}{L}\right).
\end{equation}
\end{theorem}

For the full-spectrum subset $\mathcal N_*$ of $\mathcal N$, $\Prob(\mathcal N)=\Prob(\mathcal N_*)$ since the excluded directions lie on three great circles of area zero.
Multiplying \(e\) by any nonzero constant leaves all defined \(s_n\) unchanged and multiplies each gradient by that constant.
Therefore it suffices to consider the direction of \(e\). Sampling uniformly from any Euclidean ball centered at \(x_*\)
or drawing \(e\sim N(0,\sigma^2I)\) with \(\sigma>0\) gives the same uniform distribution of directions.
When points are chosen uniformly in a ball, the probability in the theorem is the corresponding volume ratio of initial points.
For example, when \(t=1/3\), \(\alpha=1/2\), and the probability of root-superlinear convergence is at least \(1-C_{1/3}/\sqrt\kappa\).
This is a lower bound on the probability when the relative position is fixed and the condition number grows. For each given condition number,
the upper bound for the exceptional probability also contains the constant \(C_t\).

\begin{theorem}[BB2 with an exact first line search]\label{thm:bbtwo}
Under \eqref{eq:spectrum} and \eqref{eq:bb} with $\epsilon=1$, for each fixed $t$ there is a $K_t$ such that $\mathcal N=\varnothing$ for $\kappa\ge K_t$. For varying $t$, the initial error directions leading to failure have surface measure zero if $\log\kappa\ge C L^2$ for an absolute $C$.
\end{theorem}
For BB1 at $t=1/2$, equal nonzero endpoint amplitudes give $s_0=s_1=\lambda_2$. The middle component vanishes and both endpoints shrink by $D/(\lambda_1+\lambda_3)$ at each step.

\paragraph{Proof structure}
If some reciprocal step size equals the middle eigenvalue, then after that update the gradient has only two components, and Section~\ref{sec:middle-hit} treats this case directly.
We first consider how to prove the first case of Theorem~\ref{thm:main} when all three components remain nonzero.
Use \(F_n\) to measure the relative sizes of the three components and how close the reciprocal step size is to the spectrum,
and use \(U_n\) to denote the logarithm of the ratio of the largest amplitude to the second largest amplitude.
Section~\ref{sec:state} defines, for each pair of eigenvalues \(\lambda_i,\lambda_j\), an equal-amplitude fixed point \(P_{ij}\).
At this point, the corresponding two components of \(h_n\) have equal amplitude, the third component is zero, and the current reciprocal step size equals \((\lambda_i+\lambda_j)/2\).
Near \(P_{ij}\), the absolute values of the update multipliers for the two larger components are close, so the ratio of their amplitudes may remain close to \(1\) for several consecutive steps.

We choose a small neighborhood around each of the three fixed points and call states outside these three neighborhoods exterior states.
Starting from an exterior state, if \(F_n\) is already sufficiently large, one can control the number of steps needed for \(F\) to double.
In the subsequent iteration there will be a time when one component is much larger than the other two. At that time, two consecutive updates can substantially reduce the gradient norm.
The proof yields the following relations
\[
\begin{aligned}
 \dist(s_k,\Lambda)<\delta_A
 &\ \Longrightarrow\ \text{Step } k \text{ is an exterior state, and } F_{k}\ge H_2\\
 &\ \Longrightarrow\ \begin{gathered}[t]\text{All subsequent steps are exterior states, and}\\[-2pt] F_n\ge\exp(c_1\sqrt n)\quad(n\text{ sufficiently large})\end{gathered}\\
 &\ \Longrightarrow\ \max_{\lfloor n/2\rfloor\le j\le n-2}U_j\ge\exp(c_2\sqrt n)\quad(n\text{ sufficiently large}).
\end{aligned}
\]
Here \(H_2,c_1,c_2>0\). Take \(j\) attaining the maximum in the preceding display. The gradient norm after two steps is at most \(C\exp(-U_j)\) times \(\norm{g_j}\).
All other steps contribute at most a geometric factor, yielding \eqref{eq:rate}.
The second implication is the key to the proof. \(F\) can decrease at individual steps, so one needs to estimate both the size of the decrease and the number of steps required to exceed twice the original value.

\begin{center}
\small
\begin{tabular}{@{}p{.22\linewidth}p{.27\linewidth}p{.44\linewidth}@{}}
\toprule
Step & Lemmas in the main text & Purpose \\
\midrule
Limit recursion in Section~\ref{sec:state}
 & \ref{lem:log-update}--\ref{lem:limit}
 & Fix a sequence of counterexample segments, construct the limit point set \(\K\), take the maximum of the depth sum over the whole set, and derive the adjacent relations.\\
Segment estimates in Section~\ref{sec:real}
 & \ref{lem:rec}--\ref{lem:no-bad}
 & Find the equal-amplitude state attaining the maximum, estimate the number of steps for the two main components to separate, and then derive a contradiction from seven consecutive states.\\
Convergence criterion in Section~\ref{sec:mainproof}
 & \ref{lem:scale-growth}--\ref{lem:two-filter}
 & Use the growth of \(F\) to find a sufficiently large \(U\), and then estimate the gradient norm after two steps.\\
Initial points (\S\ref{sec:prob})
 & \ref{lem:outside}, \ref{lem:angle}
 & Bound the initial scale outside the neighborhoods. For BB2 exclude the neighborhoods directly. For BB1 restrict the angle of the initial direction and integrate on the sphere.\\
\bottomrule
\end{tabular}
\end{center}
Details of the fixed-point neighborhoods, segment truncation, and diagonal subsequence selection are in Appendix~\ref{app:state-details}.
Appendix~\ref{app:table} gives the two cases of the first switch and proves the increment estimate for the depth sum by induction. Appendix~\ref{app:real-estimates} proves the two-eigenvalue estimates on the actual segments.
Appendix~\ref{app:tech} proves a third scale estimate, uniform in \(t\), for both methods and derives \eqref{eq:uniform-prob} for BB1.

In the following, \(\log\) always denotes the natural logarithm. Writing \(a=O(b)\) means \(|a|\le C|b|\),
where \(C\) does not depend on the index being taken to the limit. Writing \(a=o(b)\) means \(a/b\to0\).
For example, when \(a=\sqrt R\), \(a=o(R)\), even though \(a\) itself tends to infinity.
For positive numbers, \(a\asymp b\) means \(a/b\) lies between two fixed positive constants.
For a fixed spectrum the constants may depend on the spectrum. When varying spectra are discussed, this dependence will be stated separately.

\section{Logarithmic states and segment limits}\label{sec:state}\label{sec:limit}

To deduce subsequent growth from a large \(F\) at some step, we first rule out one possibility.
When two components are nearly equal and the third is very small, \(F\) can be large while \(U\) is close to zero.
We first explain which states should be avoided and then express the failure of the growth estimates in terms of two types of finite iteration segments.

\subsection{Logarithmic coordinates and fixed points}
In the following we fix the matrix \(A\) and omit step indices. Use \(+\) to denote quantities at the next step.
Let \(w_i=G_i^2/\norm h^2\), so \(w_i\ge0\) and \(\sum_iw_i=1\).
Knowing \(w\) gives the relative sizes of the three components, but we also need the reciprocal step size \(s\) used at this step.
Call the pair \((w,s)\) a state.
From the update for \(h\) in \eqref{eq:bb}
\[
h^+ = \left(I - \frac{A}{s}\right)h,
\]
the update formula for each component is
\begin{equation}\label{eq:amplitude-update}
G_i^+ = \left|1 - \frac{\lambda_i}{s}\right| G_i = \frac{|\lambda_i - s|}{s}G_i .
\end{equation}
Squaring both sides gives \((G_i^+)^2 = (\lambda_i - s)^2 / s^2 \cdot G_i^2\). The next-step weights are defined by
\[
w_i^+ = \frac{(G_i^+)^2}{\|h^+\|^2}, \quad \|h^+\|^2 = \sum_{j=1}^3 (G_j^+)^2 = \frac{1}{s^2}\sum_{j=1}^3 (\lambda_j - s)^2 G_j^2.
\]
Substituting the squared amplitudes, we first cancel the common factor \(1/s^2\), then substitute \(G_j^2=w_j\norm h^2\) and cancel \(\norm h^2\).
The next reciprocal step size is given by the Rayleigh quotient of the current vector \(h\):
\[
s^+ = \mu(h) = \frac{h^\top A h}{\|h\|^2} = \frac{\sum_{i=1}^3 \lambda_i G_i^2}{\|h\|^2} = \sum_{i=1}^3 \lambda_i w_i,
\]
so the one-step update of the state is
\begin{equation}
 \T(w,s)=(T_sw,\mu(w)),\qquad
 (T_sw)_i=\frac{w_i(\lambda_i-s)^2}{\sum_j w_j(\lambda_j-s)^2},
 \qquad \mu(w)=\sum_i w_i\lambda_i .
 \label{eq:map}
\end{equation}
As long as both endpoint components are nonzero, \(\mu\) is a weighted average strictly between the two endpoints.
The quotient defining \(s_0\) uses \(g_0\), whose endpoint components are also nonzero. Thus \(\lambda_1<s_0<\lambda_3\) and the first update preserves both endpoints.
Then by induction using \(s_{n+1}=\mu_n\), the endpoint components remain nonzero at every finite step.
Hence the denominator in \eqref{eq:map} is always positive. If at some step \(s=\lambda_2\), the middle component is zero after the update.
After that \(w_2=0\), and \eqref{eq:map} can still be used to compute the weights of the other two components and the next reciprocal step size.
We first discuss the case where all three components are nonzero, because the logarithmic coordinates use the reciprocals of the amplitudes of every component.

When all three components are nonzero and \(s\notin\Lambda\), define
\begin{equation}
 X_i=\log\frac{\max_jG_j}{G_i},\qquad p_i=\log\frac{D}{|\lambda_i-s|},
 \qquad W=\sum_iX_i,\qquad F=W+\sum_i p_i .
 \label{eq:scale}
\end{equation}
Here \(s=s_n\), and during the iteration \(s\in[\lambda_1,\lambda_3]\).
Thus \(|\lambda_i-s|\le D\), so \(p_i\ge0\). Each \(X_i\) is also nonnegative, and at least one is zero.
Write the three \(X_i\) in increasing order as \(0,U,U+V\); then \(W=2U+V\).
\(U\) is the logarithmic amplitude gap between the two largest components. Call \(X_i\) the depth of the \(i\)-th component,
\(p_i\) the corresponding step term, and \(F\) the total scale. The larger \(p_i\), the closer the reciprocal step size \(s\) is to \(\lambda_i\).
Write \(\mathbf X_n=(X_{n,1},X_{n,2},X_{n,3})\) and \(\mathbf p_n=(p_{n,1},p_{n,2},p_{n,3})\).
For example, \(\mathbf X_1\) is the whole vector at step \(1\), while when the step index is omitted, \(X_1\) denotes only the depth of the first spectral component.
Below, a state for which all these logarithmic variables are finite is called a finite state.
For example, if the amplitudes are \(1,\ee^{-2},\ee^{-5}\) in order, the depths are \(0,2,5\),
with \(U=2,V=3,W=7\). A smaller depth means a larger component.
A large \(F\) can arise in two possible ways. The gaps between components can be large, or the reciprocal step size can be very close to some eigenvalue.
Write \(\one=(1,1,1)^\top\), and let \(e_i\) denote the \(i\)-th standard coordinate vector.

\begin{lemma}[Logarithmic update formula]\label{lem:log-update}
If the current and next states are both finite, then
\begin{equation}
 X^+=X+p-\min_i(X_i+p_i)\one,\qquad
 p_i^+=\log\frac{D}{|\lambda_i-\mu(w)|}.
 \label{eq:logs}
\end{equation}
\end{lemma}
\begin{proof}
Taking logarithms on both sides of the component update \eqref{eq:amplitude-update} gives
\[
\log G_i^+ = \log |\lambda_i - s| - \log s + \log G_i.
\]
By the definition of \(X_i\), \(\log G_i = \log(\max_j G_j) - X_i\); substituting this gives
\[
\log G_i^+ = \log |\lambda_i - s| - \log s + \log(\max_j G_j) - X_i.
\]
Taking the maximum over all components gives
\[
\log(\max_j G_j^+) = \log(\max_k G_k) - \log s + \max_j \left( \log |\lambda_j - s| - X_j \right).
\]
The logarithmic depth at the next step is
\[
X_i^+ = \log(\max_j G_j^+) - \log G_i^+.
\]
Substituting the two formulas above, \(\log(\max_k G_k)\) and \(-\log s\) cancel, yielding
\[
X_i^+ = X_i - \log |\lambda_i - s| - \min_j \left( X_j - \log |\lambda_j - s| \right).
\]
By the definition of \(p_i\), \(\log |\lambda_i - s| = \log D - p_i\); substituting and cancelling \(\log D\) gives
\[
X_i^+ = X_i + p_i - \min_j (X_j + p_j).
\]
This is the first formula in \eqref{eq:logs}. The second formula is the definition of \(p_i\), obtained directly by substituting \(s^+ = \mu(w)\).
\end{proof}
\(X_i\) records the gap between the \(i\)-th component and the largest component.
From \eqref{eq:logs}, adding the current \(p\) to the current \(X\) gives the next depths up to a common shift,
and subtracting the minimum corresponds to resetting the largest component to \(1\) at each step.
\atopstep{Equal-amplitude fixed points and their neighborhoods}
Take two eigenvalues \(a<b'\), let \(B=(a+b')/2\), and let \(\lambda_f\) denote the remaining eigenvalue.
In this paragraph and in Appendix~\ref{app:fixed-point}, when subscripts are eigenvalues, \(w_a,w_{b'}\) are the weights corresponding to these two eigenvalues, and \(w_f\) is the remaining weight.
When \((w_a,w_{b'},w_f)=(1/2,1/2,0)\) and \(s=B\), the absolute values of the multipliers for the two nonzero components are equal,
and the Rayleigh quotient is still \(B\); this is a fixed point \(P\) of \eqref{eq:map}. If the selected two eigenvalues are \(\lambda_i,\lambda_j\), we also denote it by \(P_{ij}\).
By the non-equidistance condition \eqref{eq:spectrum}, none of the three midpoints \(B\) lies in the spectrum.
Here we allow \(w\) to lie on the boundary. Near a fixed point, the third component can be arbitrarily small,
so \(F\) can be large while the two main components have almost no gap.
We first study the step immediately before entering these neighborhoods from outside.
Let \(\Delta=\{w\in\R^3:w_i\ge0,\ \sum_iw_i=1\}\).
\(\Delta\times[\lambda_1,\lambda_3]\) is compact. At points where the denominator in \eqref{eq:map} is positive,
\(\T\) is continuous.

\begin{lemma}[Necessary condition for entering a neighborhood of an equal-amplitude fixed point]\label{lem:neighborhood}
In the domain of \eqref{eq:map}, if \(\T(Y)=P\), then \(Y=P\). There exist three arbitrarily small pairwise disjoint open neighborhoods \(\D_P\),
and \(H_{\rm nb}>0\) depending only on the spectrum, such that any finite state \(Y\) satisfying
\begin{equation}
 F(Y)\ge H_{\rm nb},\qquad \T(Y)\in\D_P,
 \label{eq:enter}
\end{equation}
must satisfy \(Y\in\D_P\). In these three neighborhoods, \(s\) remains at a uniform positive distance from \(\Lambda\).
\end{lemma}
Therefore, as long as \(F\) never falls below \(H_{\rm nb}\), an iteration starting outside these three neighborhoods cannot enter any of them.
This also explains why below we first study segments that remain outside the neighborhoods. The proof of the lemma is in Appendix~\ref{app:fixed-point}.

\subsection{Three scale estimates and two types of finite segments}\label{sec:segments}
Call a state outside the three neighborhoods an \textbf{exterior state}. Take \(T+1\) consecutive finite states and renumber them \(0,1,\ldots,T\).
If every state is an exterior state, call it an \textbf{exterior segment}.
The segment has \(T\) updates. If the original iteration first enters a neighborhood at step \(17\),
one may take steps \(5\) through \(16\); then the new index \(0\) corresponds to the original \(5\), and \(T=11\).
When truncating, the actually used \(s_5\) is carried along, so the starting point of the segment does not need a new line search.
Each segment can be chosen independently. For example, one may also take steps \(10\) through \(14\) from the same iteration;
these two segments overlap and both skip the first five states.
Different segments may come from different initial points for the same matrix. All states of any one segment come from a single iteration. The selected segments need not cover all exterior states.

To state the estimates in a form independent of the width of the spectral interval, put
\(a_i=(\lambda_i-\lambda_1)/D\) and \(r=(s-\lambda_1)/D\).
Thus \((a_1,a_2,a_3)=(0,t,1)\). Subtracting \(\lambda_1\) in the mean in \eqref{eq:map} and cancelling \(D^2\) in the weight update gives
\begin{equation}\label{eq:normalized-map}
 r^+=\sum_i a_iw_i,\qquad
 w_i^+=\frac{w_i(r-a_i)^2}{\sum_jw_j(r-a_j)^2},\qquad p_i=\log\frac1{|r-a_i|}.
\end{equation}
Neither this map nor the scale in \eqref{eq:scale} depends on \(\kappa\) at fixed \(t\).

For a pair \(a_i<a_j\) and the remaining index \(f\), let
\begin{equation}\label{eq:pair-coordinates}
 \xi=\log(G_i/G_j),\qquad z=\tfrac12\log\frac{r-a_i}{a_j-r},\qquad
 y=\frac{G_f^2}{G_iG_j},\qquad E(\xi,z)=\sqrt{\xi^2+\xi z+2z^2}.
\end{equation}
Here \(G_iG_j>0\) and \(a_i<r<a_j\). At \(P_{ij}\) all three coordinates vanish.
The norm \(E\) is convenient because when \(y=0\) the update multiplies it by \(\sqrt2\), as shown in Appendix~\ref{app:fixed-point}.
For the two adjacent pairs define the neighborhoods
\begin{equation}\label{eq:early-adj}
 \D^*_{ij}=\{a_i<r<a_j,\ E(\xi,z)<\sigma d_*,\ y<\sigma^2d_*^8\},
 \qquad j=i+1.
\end{equation}
The radii in \eqref{eq:early-adj} allow us to compare different values of \(t\).
To see how the coordinates evolve, write \(\ell=a_j-a_i\). Divide the three squared amplitudes by \(G_iG_j\) to obtain the ratios \(\ee^\xi:\ee^{-\xi}:y\) in the order \(i,j,f\).
By \eqref{eq:normalized-map}, with \(S=\ee^\xi+\ee^{-\xi}+y\),
\[
 r^+-a_i=\frac{\ell\ee^{-\xi}+(a_f-a_i)y}{S},\qquad
 a_j-r^+=\frac{\ell\ee^\xi+(a_j-a_f)y}{S}.
\]
When both distances are positive, divide the two identities and take half the logarithm. For \(\xi^+\) and \(y^+\) use the ratios in \eqref{eq:amplitude-update}. These calculations give
\begin{equation}\label{eq:pair-general}
 \begin{aligned}
 \xi^+&=\xi+2z,\qquad
 z^+=-\xi+\tfrac12\log\frac{1+(a_f-a_i)y\ee^\xi/\ell}{1+(a_j-a_f)y\ee^{-\xi}/\ell},\\
 y^+&=y\,\frac{(r-a_f)^2}{(r-a_i)(a_j-r)} .
 \end{aligned}
\end{equation}
Section~\ref{sec:prob} uses this formula for adjacent eigenvalues. Appendix~\ref{app:tech} also uses it for the endpoints.

\begin{theorem}[Three scale estimates]\label{thm:scale}
For fixed \(t\) and fixed neighborhoods from Lemma~\ref{lem:neighborhood}, there are constants \(H_1,R_*>1\), \(0<\theta<1\) and \(C_*>0\) such that (i) and (ii) hold.
\begin{enumerate}
\renewcommand{\labelenumi}{\textup{(\roman{enumi})}}
\item On an exterior segment with \(F_0\ge H_1\),
\(F_n\ge\theta\max_{0\le j\le n}F_j\) at every step.
\item If an exterior segment starts at \(F_0\ge R\ge R_*\) and lasts at least \(\lceil C_*\log R\rceil\) updates, then \(F_n>2R\) for some \(n\le\lceil C_*\log R\rceil\).
\item For any sufficiently small fixed absolute \(\sigma>0\) there exists \(C_5>0\) depending only on \(\sigma\) such that the following holds for all \(t\in(0,1)\setminus\{1/2\}\).
If an infinite sequence of finite states follows \eqref{eq:normalized-map} outside both neighborhoods in \eqref{eq:early-adj}, then
\[
 \sup_{n\ge0} F_n<\infty\quad\Longrightarrow\quad
 \sup_{n\ge0} F_n\le C_5L^2 .
\]
\end{enumerate}
\end{theorem}

The first estimate controls how much scale can be lost. The second bounds the total time to double the scale, including all changes of the leading pair. We prove these two estimates together in Sections~\ref{sec:state}--\ref{sec:mainproof}.
For the third estimate, boundedness is a hypothesis. Only the two adjacent neighborhoods are excluded, so the iteration may spend many steps near \(P_{13}\).
Appendix~\ref{app:uniform} gives the proof, including the extra argument needed for this pair.

\atopstep{What would failure of (i) or (ii) imply?}
Suppose we have selected a sequence of exterior segments. The \(m\)-th segment is numbered from \(0\) to \(T_m\),
and \(F_n^{(m)}\) denotes the value of \(F\) at step \(n\) of this segment. Define directly
\[
 R_m=\max_{0\le n\le T_m}F_n^{(m)} .
\]
\(R\) is the threshold given in the doubling problem above, while \(R_m\) is the maximum computed after selecting the \(m\)-th segment.
Below we consider a sequence of segments with \(R_m\) tending to infinity, and require that the starting point of each segment attain at least a fixed proportion of the maximum of that segment.
In formulas, for some \(0<\varepsilon\le1\) independent of \(m\), we have
\begin{equation}\label{eq:row}
 R_m\to\infty,\qquad F_0^{(m)}\ge\varepsilon R_m .
\end{equation}
After omitting finitely many segments, we may assume \(R_m>1\).
Under these common conditions, we will rule out two types of sequences separately. Type I also satisfies the condition on the left, and Type II also satisfies the condition on the right.
\begin{equation}\label{eq:segments}
 \text{Type I}\quad F_{T_m}^{(m)}/R_m\to0,
 \qquad\qquad
 \text{Type II}\quad T_m/\log R_m\to\infty .
\end{equation}

In Type I the final scale is negligible compared with the maximum. In Type II the scale never exceeds \(F_0^{(m)}/\varepsilon\), yet the number of updates divided by \(\log R_m\) tends to infinity.
How the two types of sequences are extracted from counterexamples is given in Appendix~\ref{app:segment-details}.
Below we fix a sequence of segments satisfying one of the two types and rule it out by contradiction.

\atopstep{A lower bound on the scale within finitely many steps}
\begin{lemma}[Lower bound within a fixed number of steps]\label{lem:slow}
Let \(d_\Lambda=\min_{i\ne j}|\lambda_i-\lambda_j|=Dd_*\),
\(K_0=\log(2D/d_\Lambda)\), and \(C_\Lambda=3K_0+\log 2\).
On any finite-state segment \(0,\ldots,T\), for integers \(n,j\ge0\) with \(n+j\le T\), we have
\begin{equation}\label{eq:slow}
 F_{n+1}\ge\tfrac12F_n-C_\Lambda\quad(n<T),\qquad
 F_{n+j}\ge2^{-j}F_n-2C_\Lambda .
\end{equation}
\end{lemma}
\begin{proof}
First consider one step, temporarily omitting \(n\). A number \(s\) cannot simultaneously be within \(d_\Lambda/2\) of two distinct spectral points,
since otherwise the distance between these two spectral points would be less than \(d_\Lambda\). Hence at most one \(p_i\) exceeds \(K_0\).
The depths of the two largest components are \(0,U\), and at least one of them has \(p_i\le K_0\). Therefore
\[
 b=\min_i(X_i+p_i)\le U+K_0,\qquad W^+=F-3b\ge F-3U-3K_0 .
\]
Here \(W^+=F-3b\) follows by summing the three components of \eqref{eq:logs}.
To explain how a very large \(F_n\) is reflected in the depth sums of two adjacent steps, rearrange the inequality above and use \(2U_n\le W_n\) to obtain
\begin{equation}\label{eq:F-W}
 F_n\le W_{n+1}+3U_n+3K_0\le W_{n+1}+\tfrac32W_n+3K_0\qquad(n<T).
\end{equation}

Choose a largest component \(i\), so \(X_i=0\), and the other two depths are both at least \(U\).
Dividing the numerator and denominator of the Rayleigh quotient by the square of the largest amplitude gives
\begin{equation}\label{eq:ray-depth}
 \mu-\lambda_i=
 \frac{\sum_{j\ne i}(\lambda_j-\lambda_i)\ee^{-2X_j}}
      {\sum_j\ee^{-2X_j}},\qquad
 |\mu-\lambda_i|\le2D\ee^{-2U}.
\end{equation}
The denominator is at least \(1\), and the numerator has only two terms. Taking logarithms gives \(p_i^+\ge2U-\log2\).
Adding back this one nonnegative coordinate is enough, because
\[
 F^+\ge W^++p_i^+\ge F-U-C_\Lambda\ge F/2-C_\Lambda .
\]
The last step uses \(F\ge W=2U+V\ge2U\). One more step gives
\(F_{n+2}\ge F_n/4-(1+1/2)C_\Lambda\). Repeating this substitution \(j\) times,
the coefficient of the constant term is \(1+1/2+\cdots+2^{1-j}<2\), which gives the second formula. The case \(j=0\) also holds.
\end{proof}

\atopstep{From the chosen position to the end of the segment}
In the \(m\)-th segment, choose a position \(n_m\); from here to the end there remain \(T_m-n_m\) updates.
Saying that this tends to infinity means: given any integer \(k\) first, for all sufficiently large \(m\) the number of remaining steps is at least \(k\).
For example, the requirement on \(m\) may differ when \(k=10\) and when \(k=1000\).

In Type I, if the chosen position satisfies \(F_{n_m}^{(m)}/R_m\to f_0>0\), then necessarily
\(T_m-n_m\to\infty\). Indeed, if infinitely many segments have at most \(k\) steps left,
applying \eqref{eq:slow} to the end of these segments gives
\[
 \frac{F_{T_m}^{(m)}}{R_m}
 \ge 2^{-k}\frac{F_{n_m}^{(m)}}{R_m}-\frac{2C_\Lambda}{R_m}
 \longrightarrow 2^{-k}f_0>0
 \quad\text{(taking the limit on the right)}.
\]
This contradicts the endpoint condition of Type I. The same argument only requires that the chosen ratio eventually have a positive lower bound.
In particular, taking \(n_m=0\) gives \(T_m\to\infty\) for Type I.
For Type II, \(T_m\to\infty\) follows directly from the definition.

\subsection{The normalized limit point set and the maximum depth sum}\label{sec:pick}
Now fix a sequence of exterior segments satisfying \eqref{eq:row} and one of the two conditions in \eqref{eq:segments}.
Below we take limits from these segments twice. The first time we seek a limit state with the largest possible depth sum.
The second time, we change the selected positions within the same sequence of segments to study what happens after the two main components separate.
To compare the depth sums obtained in the two limits, we first put the limits from all admissible choices into the same set.

\atopstep{Which step can be chosen in each segment}
Fix the \(m\)-th segment. Combine the three depths and three step terms at step \(n\) into
\begin{equation}\label{eq:normalized-vector}
 q_{m,n}=\frac{1}{R_m}(\mathbf X_n^{(m)},\mathbf p_n^{(m)})\qquad(0\le n\le T_m).
\end{equation}
This segment has only \(T_m+1\) vectors. For example, if \(T_m=1\), there are only \(q_{m,0},q_{m,1}\).
For a six-dimensional vector \(q=(X,p)\), write
\[
 W(q)=\sum_{i=1}^3 X_i,\qquad S(q)=\sum_{i=1}^3(X_i+p_i).
\]
By \eqref{eq:scale} and the definition of \(R_m\),
\begin{equation}\label{eq:q-bounds}
 0\le W(q_{m,n})=\frac{W_n^{(m)}}{R_m}
 \le S(q_{m,n})=\frac{F_n^{(m)}}{R_m}\le1 .
\end{equation}
All coordinates are nonnegative, so \(q_{m,n}\in[0,1]^6\).

In the \(m\)-th segment, choose an integer \(n_m\) with \(0\le n_m\le T_m\).
The positions chosen in different segments may differ. The boxes below show the first four entries of one choice; a blank means that this step does not exist.
\[
\begin{array}{c|ccccc|c}
 m &0&1&2&3&4& n_m\\ \hline
 1&\boxed{q_{1,0}}&q_{1,1}&q_{1,2}&q_{1,3}&q_{1,4}&0\\
 2&q_{2,0}&q_{2,1}&\boxed{q_{2,2}}&q_{2,3}&&2\\
 3&q_{3,0}&\boxed{q_{3,1}}&&&&1\\
 4&q_{4,0}&q_{4,1}&q_{4,2}&q_{4,3}&\boxed{q_{4,4}}&4
\end{array}
\]
We now distinguish the two types according to the entire sequence of chosen positions.

In Type I, any choice is allowed. By the estimate at the end of Section~\ref{sec:segments}, as long as the chosen normalized states converge to a nonzero vector,
the number of steps from the chosen position to the end tends to infinity.

In Type II, we additionally require
\begin{equation}\label{eq:room}
 \frac{T_m-n_m}{\log R_m}\longrightarrow\infty .
\end{equation}
For example, both \(n_m=0\) and \(n_m=\lfloor T_m/2\rfloor\) satisfy this condition, because the number of remaining steps is at least \(T_m/2\).
Why compare with \(\log R_m\)? When choosing a position the second time, we may need to move \(b_m\) steps from the position chosen the first time,
where \(0\le b_m\le C\log R_m\) with \(C\) independent of \(m\). By \eqref{eq:room},
\begin{equation}\label{eq:room-move}
 \frac{T_m-(n_m+b_m)}{\log R_m}
 \ge\frac{T_m-n_m}{\log R_m}-C\longrightarrow\infty .
\end{equation}
Hence, for sufficiently large \(m\), step \(n_m+b_m\) certainly exists, and the new choice still satisfies \eqref{eq:room}.
If one only required the number of remaining steps to tend to infinity, the new position might not be reachable. For example, considering only the step counts, let
\(\log R_m=m^2,\ T_m=m^4,\ n_m=T_m-m\); then the remaining \(m\) steps are not enough to move another \(m^2\) steps.

\atopstep{Collecting the limits from all choices}
Let \(m_1<m_2<\cdots\) be a sequence of segment indices, and take step \(n_{m_j}\) in segment \(m_j\).
Define \(\K\) as the set of all \(q\) that can be obtained as follows:
\begin{equation}\label{eq:pick}
 \begin{gathered}
 q=\lim_{j\to\infty}q_{m_j,n_{m_j}},\qquad 0\le n_{m_j}\le T_{m_j},\\
 \frac{T_{m_j}-n_{m_j}}{\log R_{m_j}}\to\infty
 \quad\text{(required only in Type II)}.
 \end{gathered}
\end{equation}
Here the original sequence of segments is fixed. For two different limit points, one may choose different subsequences of segments,
and one may also choose different positions within the same segment. Even if later we compute along only one subsequence, \(\K\) still denotes the whole set just defined.

\begin{lemma}[Maximum depth sum on the limit point set]\label{lem:compact}
The set \(\K\) is nonempty and compact. Let
\begin{equation}\label{eq:peak}
 B_*=\max_{q\in\K}W(q).
\end{equation}
Then \(\frac25\varepsilon\le B_*\le1\).
\end{lemma}
\begin{proof}
\atopstep{Why some point has positive depth sum}
\eqref{eq:row} gives a lower bound on \(F_0^{(m)}\). It may come mainly from the step terms, so we must also consider step \(1\).
Both types have \(T_m\to\infty\), so we may omit finitely many segments that do not have step \(1\).
By \eqref{eq:F-W} in the proof of Lemma~\ref{lem:slow},
\[
 \varepsilon R_m-3K_0
 \le W_1^{(m)}+\tfrac32 W_0^{(m)}
 \le\tfrac52\max\{W_0^{(m)},W_1^{(m)}\}.
\]
Choose \(n_m\in\{0,1\}\) with the larger depth sum. Type I allows this choice.
Type II also allows it, because \((T_m-n_m)/\log R_m\ge(T_m-1)/\log R_m\to\infty\).
By compactness of \([0,1]^6\), the chosen vectors have a convergent subsequence; denote its limit by \(q\). By \eqref{eq:pick}, \(q\in\K\).
Dividing the inequality above by \(R_m\) and taking the limit along the subsequence gives
\[
 W(q)=\lim_{j\to\infty}\frac{W_{n_{m_j}}^{(m_j)}}{R_{m_j}}
 \ge\lim_{j\to\infty}\frac25\left(\varepsilon-\frac{3K_0}{R_{m_j}}\right)
 =\tfrac25\varepsilon>0 .
\]

\atopstep{Why the limit remains in the set}
Suppose \(q^{[j]}\in\K\) and \(q^{[j]}\to q\). By \eqref{eq:pick}, each \(q^{[j]}\)
can be approximated by vectors chosen from a subsequence of segments. These subsequences may differ. For example, the first may use only even-numbered segments,
and the second only odd-numbered segments.

We need to choose a vector from the \(j\)-th subsequence so that the final sequence of vectors tends to \(q\).
Set \(m_0=0\). After choosing the \((j-1)\)-st vector, choose \(q_{m_j,n_{m_j}}\) from the \(j\)-th subsequence so that
\[
 m_j>m_{j-1},\qquad \norm{q_{m_j,n_{m_j}}-q^{[j]}}<1/j .
\]
For Type II, we also require \((T_{m_j}-n_{m_j})/\log R_{m_j}\ge j\).
When choosing this one vector, \(j\) and \(m_{j-1}\) are fixed. Along the \(j\)-th subsequence, the indices tend to infinity,
the error tends to zero, and in Type II the ratio of the remaining steps to \(\log R_{m_j}\) can be made arbitrarily large, so all these requirements can be met simultaneously.
By the triangle inequality,
\[
 \norm{q_{m_j,n_{m_j}}-q}\le 1/j+\norm{q^{[j]}-q}\to0 .
\]
The newly chosen segment indices are strictly increasing, and in Type II the ratio is at least \(j\), so all conditions in \eqref{eq:pick} hold and \(q\in\K\).
This proves closedness. Since \(\K\) is contained in \([0,1]^6\), it is compact.
The function \(W\) is the sum of the first three coordinates, hence continuous, and must attain its maximum on \(\K\).
The point just found gives the lower bound, and the upper bound follows by taking the limit in \eqref{eq:q-bounds}.
\end{proof}

\atopstep{Obtaining adjacent limit states from a maximum point}
Choose \(q_*\in\K\) such that \(W(q_*)=B_*\).
By \eqref{eq:pick}, there exist a subsequence of segments and corresponding step indices such that the chosen vectors tend to \(q_*\).
Below, when computing along the segment subsequence, we still use \(m\) for the original segment index. Denote the selected step index by \(u_m\), so
\(q_{m,u_m}\to q_*\).

By \eqref{eq:q-bounds}, \(F_{u_m}^{(m)}/R_m\to S(q_*)\ge B_*>0\).
Hence in Type I, \(T_m-u_m\to\infty\); in Type II this also follows directly from \eqref{eq:room}.
For any fixed integer \(h\ge0\), step \(u_m+h\) eventually exists.
By the diagonal subsequence method of Appendix~\ref{sec:diagonal}, we can pass to a single further subsequence along which the following limit exists for every fixed \(h\)
\begin{equation}\label{eq:forward-limits}
 q_h=\lim_{m\to\infty}q_{m,u_m+h},\qquad q_0=q_* .
\end{equation}
Here each finite segment only provides the steps it has. Fixing \(h\) first and then letting \(m\) tend to infinity yields all terms
\(q_0,q_1,\ldots\) one by one.

For each fixed \(h\), \(u_m+h\) is a position within the segment in Type I; in Type II, \eqref{eq:room-move} also shows that it satisfies the remaining-step condition.
Hence all these limit points satisfy \eqref{eq:pick}. By Lemma~\ref{lem:compact},
\begin{equation}\label{eq:all-below}
 q_h\in\K,\qquad W(q_h)\le W(q_0)=B_*\qquad(h\ge0).
\end{equation}
This is where taking the maximum over the whole \(\K\) is used. If later we can find a point in this set whose depth sum is strictly larger than \(B_*\),
we obtain a contradiction.

\atopstep{What relations two adjacent steps satisfy}
As long as the normalized vectors at two adjacent positions converge along the same subsequence, the following relations hold.

Below we write \(q_h=(X,p)\) and \(q_{h+1}=(X^+,p^+)\), and use the same \(U,V,W\) to describe the limit depths.
Let \(\widetilde X,\widetilde p,\widetilde U\) denote the unnormalized quantities of the \(m\)-th segment at the corresponding position,
so \(\widetilde X/R_m\to X\) and \(\widetilde p/R_m\to p\). Denote the unnormalized quantities at the next step by
\(\widetilde X^+,\widetilde p^+\).
Every unnormalized depth vector satisfies \(\min_i\widetilde X_i=0\). Taking the minimum of three numbers is continuous (see \eqref{eq:min-cont} in Appendix~\ref{app:limit-rule}),
so \(\min_i X_i=\lim_m\min_i(\widetilde X_i/R_m)=0\).
Here, saying that a component is largest means that its \emph{limit depth} is zero.
Equality of two limit depths means only that the actual logarithmic difference is \(o(R_m)\).

\begin{lemma}[Relations between two adjacent steps in the limit]\label{lem:limit}
Suppose \((X,p)\) and \((X^+,p^+)\) are the limits of two adjacent steps normalized by the same \(R_m\) along the same subsequence. Then
\begin{enumerate}
  \item \(p\) has at most one nonzero coordinate.
  \item The update formula for the limit depths is
    \begin{equation}\label{eq:limit-X}
    X_i^+ = X_i + p_i - \min_j (X_j + p_j).
    \end{equation}
  \item If the \(i\)-th component is the unique largest component, so that \(X_i=0\) and \(X_j>0\) for every \(j\ne i\), then there exists \(H\ge0\) such that
    \begin{equation}
     p^+=2Ue_i+He_2,\qquad H\ge0,\qquad
     H>0\ \Longrightarrow\ X_1=X_3 .
     \label{eq:limit-rule}
    \end{equation}
    Here \(U=\min_{j\ne i}X_j\) is the normalized depth gap between the two largest components. In particular, if \(H>0\), then \(i=2\).
  \item If two or three components are tied for largest, then there exists \(H\ge0\) such that
    \begin{equation}\label{eq:limit-tie}
     p^+=He_2,\qquad H>0\ \Longrightarrow\ X_1=X_3 .
    \end{equation}
\end{enumerate}
\end{lemma}
The proof is in Appendix~\ref{app:limit-rule}.

In \eqref{eq:limit-rule} and \eqref{eq:limit-tie}, \(H\) denotes the extra step term that may arise from cancellation between the two endpoint components when computing \(\mu-\lambda_2\). This can happen even for fixed \(t\). For example, take normalized weights \((w_1,w_2,w_3)\propto(1,1,(t+\ee^{-R})/(1-t))\).
All three depths are \(O_t(1)\), but \eqref{eq:normalized-map} gives
\[
 r^+-t=\frac{-t+(1-t)(t+\ee^{-R})/(1-t)}{2+(t+\ee^{-R})/(1-t)}
       =\frac{\ee^{-R}}{2+(t+\ee^{-R})/(1-t)}=w_1\ee^{-R}.
\]
Thus the next middle step term is \(R+O_t(1)\). This example concerns one update and explains why the limit rule allows \(H>0\).
In \eqref{eq:forward-limits}, two adjacent states come from the same sequence of actual updates, so they satisfy Lemma~\ref{lem:limit}.
Below we use only these adjacent relations; we do not need \(q_h\) to determine \(q_{h+1}\) uniquely.

\section{Ruling out the two types of counterexample segments}\label{sec:real}

We still assume that one of the two types of counterexample segments in Section~\ref{sec:segments} exists. Fix this sequence of segments and its limit point set \(\K\).
We already know that the maximum depth sum on \(\K\) is \(B_*>0\).
If the two main components repeatedly approach each other, the pair that approaches may differ each time.
Taking the maximum over the whole set \(\K\) gives the same upper bound on the depth sum regardless of which two components approach each other.

This section obtains a contradiction in three steps. First, among all points attaining the maximum, find a point with two zero depths and all step terms equal to zero.
Second, return to the actual segments producing this point and estimate the number of steps needed for the two main components to separate.
Third, change the limit position within the same sequence of segments and prove that the resulting limit is still in \(\K\),
yet at some step its depth sum exceeds \(B_*\).

\subsection{Equal-amplitude states in bounded limit sequences}\label{sec:switch-origin}

We seek a state of the following form in \eqref{eq:forward-limits}. Ordered by increasing depth, it satisfies
\begin{equation}\label{eq:equal-limit}
 X=(0,0,B),\qquad p=0,\qquad B>0 .
\end{equation}
The ordering here is only to display the sizes; the original eigenvalue labels are retained in actual computations.
Call this an \textbf{equal-amplitude limit state}. It has \(W=B\). For example, if the actual amplitudes are
\(1,\ee^{-\sqrt R},\ee^{-BR}\), then dividing the depths by \(R\) gives
\(0,1/\sqrt R,B\); the first two limits are both zero, even though the ratio of the second amplitude to the first tends to zero.
This example only illustrates how normalization changes depth gaps.
Thus, equal amplitude in \eqref{eq:equal-limit} only means that two depths are both zero after normalization.
An equal-amplitude fixed point in Section~\ref{sec:state} also requires the two actual weights both to equal \(1/2\), with the reciprocal step size equal to the corresponding midpoint.

To explain why \eqref{eq:equal-limit} appears when the depth sum attains the upper bound, we first discuss the case of a unique largest component.
To write the recursion for the two largest components, we need to know both their current depth gap and the step term \(p_I\) added to the largest component at this step.
Therefore call a state satisfying the following conditions a \textbf{comparison starting point} (below, when comparing switches, simply a starting point): the largest component is unique, with label \(I\), and \(p_j=0\) for every \(j\ne I\).
In such a state, write \(p_I/2\) as \(\zeta\), so
\begin{equation}\label{eq:switch-start}
 \zeta=\tfrac12p_I,\qquad p=2\zeta e_I,\qquad \zeta\ge0 .
\end{equation}
For example, if \(I=1\) and \(p=(0.4,0,0)\), then \(\zeta=0.2\).
Dividing this coordinate by \(2\) lets us write the first update from the starting point in the same form as the second-order recursion below.

Why study such starting points first? If the largest component \(I\) is unique and the nonzero coordinate of \(p\) is elsewhere,
then \(\min_j(X_j+p_j)=0\). Summing \eqref{eq:limit-X} shows that the depth sum strictly increases at the next step.
Hence, when the depth sum has attained the upper bound and the largest component is unique, that step must be a comparison starting point.

\begin{lemma}[Recursion for the two main components]\label{lem:rec}
Suppose a sequence of limit states \(q_0,q_1,\ldots\) satisfies the adjacent relations of Lemma~\ref{lem:limit}
and \(q_0\) is a starting point with \(V>0\). Ordered by increasing depth, the three labels at the starting point are \(I,J,C\), with depths \(0,U,U+V\).
Fix these three labels. Renumber the starting point as step \(0\), and write
\[
 \xi_{-1}=\zeta,\qquad \xi_j=X_{j,J}-X_{j,I}\quad(j\ge0),\qquad \xi_0=U .
\]
Here \(\xi_{-1}\) is the initial value supplied for the update of step \(0\).
As long as \(C\) remains strictly smallest from step \(0\) through step \(j\), we have
\begin{equation}\label{eq:rec}
 \xi_{j+1}=\xi_j-2\xi_{j-1}.
\end{equation}
From \eqref{eq:rec} it follows that
\begin{equation}\label{eq:rec-energy}
 \xi_{j+1}^2-\xi_{j+1}\xi_j+2\xi_j^2
 =2(\xi_j^2-\xi_j\xi_{j-1}+2\xi_{j-1}^2).
\end{equation}
If the sequence is bounded, then there must be an update in which \(C\) reaches or exceeds one of the two main components; call this update a switch.
\end{lemma}
The proof is in Appendix~\ref{app:pair-recurrence}.

After a switch, only one more step is needed. The following lemma gives the increase of the larger depth sum among these two steps relative to the starting point.
Here the step at which the component enters the top two is included. If the switch is the update from step \(k\) to \(k+1\),
we compare \(W_{k+1}\) and \(W_{k+2}\). Sometimes the depth sum at step \(k+1\) is still small,
but the step term determined by the components at step \(k\) is used only at step \(k+1\), so one more update must be computed.

\begin{lemma}[Increase caused by the first switch]\label{lem:switch}
Under the conditions of Lemma~\ref{lem:rec}, suppose the limit sequence is bounded and the first switch occurs at \(k\to k+1\).
Let \(W_h=W(q_h)\) and \(W'=\max\{W_{k+1},W_{k+2}\}\). Then
\begin{equation}\label{eq:gain}
 W'\ge W_0,\qquad k\ge3\ \Longrightarrow\ W'\ge\tfrac{16}{15}W_0.
\end{equation}
If \(W'=W_0\), then \(k=1,\ \xi_1=0\), and step \(2\) is a comparison starting point satisfying \(W_2=W_0,\ \mathbf p_2=0\).
\end{lemma}
Below we explain the idea of the switch estimate. Let \(W_0\) be the depth sum at the original starting point.
Assume that before the switch, the third component always stays behind. Sum the step terms added to it during this period and denote the sum by \(H_C\ge0\),
and let \(\widehat W=W_0+H_C\). Using the data at the switch, we compute a number \(Q\) such that
\[
 \underbrace{\max\{W_{k+1},W_{k+2}\}}_{W'}\ \ge\ Q\ \ge\ \widehat W\ \ge\ W_0 .
\]
Each of these three inequalities has a role. The rightmost one includes the step terms accumulated by the third component before the switch.
The middle inequality compares the recursion of the two main components before the switch with the depth gap at the switch. If \(k\ge3\),
this step gives the strict increase \(Q\ge(16/15)\widehat W\).
The leftmost inequality transfers this lower bound to the depth sum at some step after the switch.

For example, fix the labels in increasing order of depth at step \(k\) and consider
\(\mathbf X_k=(0,a,a+d)\), \(\mathbf p_k=(2b,0,0)\), where \(a,d>0\) and \(2b\ge a+d\).
By \eqref{eq:limit-X}, we first add the two vectors and then subtract their smallest resulting entry \(a\) from each entry, obtaining
\[
 \mathbf X_{k+1}=(2b-a,0,d),\qquad W_{k+1}=2b-a+d .
\]
The three depths at step \(k\) are pairwise distinct, so \eqref{eq:limit-rule} gives \(\mathbf p_{k+1}=(2a,0,0)\).
Therefore
\[
 \mathbf X_{k+2}=(2b+a,0,d),\qquad W_{k+2}=2b+a+d .
\]
In this case take \(Q=2b+a+d\). If one computes only up to step \(k+1\), one misses \(2a\).

In the general case, Lemma~\ref{lem:first-switch} gives formulas for \(\widehat W\) and \(Q\),
Lemma~\ref{lem:certificate} proves the middle inequality, and Appendix~\ref{app:switch-steps} checks the last two updates and the equality conditions.
The main text uses two conclusions of Lemma~\ref{lem:switch}. First, we use the equality condition to determine the state at which the maximum is attained.
Then, in Section~\ref{sec:reselect}, we use the strict increase for \(k\ge3\) to exceed this maximum.

\begin{lemma}[The state when the depth sum attains the upper bound]\label{lem:peak-tie}
Suppose a sequence of limit states satisfies the adjacent relations of Lemma~\ref{lem:limit} and \(W_h\le W_0=B_*>0\) for all \(h\ge0\).
Then step \(0\) or step \(2\) is an equal-amplitude limit state in \eqref{eq:equal-limit} with \(B=B_*\).
\end{lemma}
\begin{proof}
Let \(b_h=\min_i(X_{h,i}+p_{h,i})\). Summing \eqref{eq:limit-X} over the three components gives
\begin{equation}\label{eq:cap-sum}
 W_{h+1}=W_h+\sum_i p_{h,i}-3b_h .
\end{equation}
By Lemma~\ref{lem:limit}, at least one of the two largest components has a zero step term, so \(b_h\le U_h\).
Also \(2U_h\le W_h\le B_*\). Hence
\[
 0\le\sum_i p_{h,i}=W_{h+1}-W_h+3b_h\le B_*+3B_*/2 .
\]
Each depth also lies in \([0,B_*]\). This verifies the boundedness required by Lemma~\ref{lem:switch}.

If step \(0\) has two zero depths, then \(U_0=0\), hence \(b_0=0\).
From \eqref{eq:cap-sum} and \(W_1\le W_0\), we get \(\sum_i p_{0,i}\le0\).
All step terms are nonnegative, so \(\mathbf p_0=0\), the third depth is \(B_*\), and the conclusion holds.

Now assume that the largest component \(I\) is unique. If a nonzero step term is added to another component, then \(b_0=0\),
and \eqref{eq:cap-sum} gives \(W_1>W_0\), a contradiction. Hence step \(0\) is a comparison starting point.
Write \(U=U_0>0,\ V=V_0,\ \zeta=p_{0,I}/2\), and put \(I\) first.

\atopstep{First consider the case \(V=0\) where the other two components are equal}
Then \(\mathbf X_0=(0,U,U)\) and \(W_0=2U\). By \eqref{eq:limit-X} and \eqref{eq:limit-rule},
\[
 b_0=\min(2\zeta,U),\qquad
 \mathbf X_1=(2\zeta,U,U)-b_0\one,\qquad
 \mathbf p_1=(2U+H)e_I,\quad H\ge0 .
\]
The last formula uses the fact that \(I\) must be the label of the middle eigenvalue if \(H>0\). Adding the last two formulas gives
\[
 \mathbf X_1+\mathbf p_1=(2\zeta+2U+H,U,U)-b_0\one .
\]
The minimum in the parentheses is \(U\), so \(b_1=U-b_0\). Subtracting \(b_1\one\) gives
\[
 \mathbf X_2=(2\zeta+U+H,0,0),\qquad W_2=2\zeta+U+H\le2U .
\]
Hence \(2\zeta+H\le U\). If \(2\zeta<U\), then \(b_0=2\zeta\),
\(\mathbf X_1=(0,U-2\zeta,U-2\zeta)\). The largest component is still \(I\),
so \eqref{eq:limit-rule} gives \(p_{2,I}\ge2(U-2\zeta)\).
Since \(\mathbf X_2\) has two zero depths, \(b_2=0\), so
\[
 W_3=W_2+\sum_i p_{2,i}\ge(2\zeta+U+H)+2(U-2\zeta)
 =3U-2\zeta+H>2U .
\]
This contradicts \(W_3\le W_0\). Hence \(2\zeta=U\), and then \(2\zeta+H\le U\) gives \(H=0\).
At this point \(W_2=2U=B_*\); from \(W_3\le W_2\) and \(b_2=0\) we get \(\mathbf p_2=0\),
and the desired state appears at step \(2\).

The argument above applies to any comparison starting point attaining the upper bound. In particular, if step \(h\) is such a starting point with largest component \(I_h\), then
\begin{equation}\label{eq:cap-v-zero}
 V_h=0\quad\Longrightarrow\quad p_{h,I_h}=U_h>0 .
\end{equation}

\atopstep{Next consider the case \(V>0\) where the other two components are unequal}
Lemma~\ref{lem:switch} gives \(W'\ge W_0=B_*\), while \(W'\) is the larger of the depth sums at the next two steps,
so \(W'\le B_*\). By the equality condition of that lemma, step \(2\) is again a comparison starting point,
with \(W_2=B_*,\ \mathbf p_2=0\). Since the largest component is unique, \(U_2>0\).
If \(V_2=0\), \eqref{eq:cap-v-zero} requires \(\mathbf p_2\ne0\), already a contradiction.
If \(V_2>0\), renumber from step \(2\) and apply Lemma~\ref{lem:switch} a second time; equality must again hold.
By that lemma, the first step after renumbering must have \(\xi_1=0\).
But at the new starting point \(\zeta=0\), so \eqref{eq:rec} gives, in the new numbering,
\(\xi_1=U_2-2\zeta=U_2>0\), also a contradiction. Hence \(V>0\) cannot occur.
\end{proof}

\subsection{Returning to the actual iteration: estimating the number of steps needed for the two main components to separate}\label{sec:max-equal-state}

For the sequence in \eqref{eq:forward-limits}, \eqref{eq:all-below} and Lemma~\ref{lem:limit} ensure all conditions of Lemma~\ref{lem:peak-tie}.
Hence there exists a fixed \(a_*\in\{0,2\}\) such that \(q_{a_*}\in\K\) is an equal-amplitude limit state with depth sum equal to \(B_*\).
In each actual segment, let
\[
 n_m=u_m+a_* .
\]
Here \(u_m\) is the step index used in Section~\ref{sec:pick} to obtain the maximum point \(q_*\).
If \(q_*\) itself satisfies \eqref{eq:equal-limit}, we may take \(a_*=0\).
Otherwise, take two steps in every segment of the same subsequence, and set \(a_*=2\).
By \eqref{eq:forward-limits}, \(q_{m,n_m}\to q_{a_*}\).

Below we renumber step \(n_m\) as step \(0\), temporarily omitting the segment index \(m\). Write
\begin{equation}\label{eq:shift-index}
 R=R_m,\qquad T=T_m-n_m,\qquad
 \text{new step }h\text{ corresponds to original step }n_m+h\quad(0\le h\le T).
\end{equation}
Here \(R\) always denotes the maximum scale of the whole original segment, so the same state is divided by the same number under the two numbering schemes.
From \(T_m-u_m\to\infty\) and \(a_*\le2\), we have \(T\to\infty\).
In Type I the endpoint is unchanged, so we still have \(F_T/R\to0\). In Type II, by \eqref{eq:room},
\[
 \frac{T}{\log R}=\frac{T_m-u_m}{\log R_m}-\frac{a_*}{\log R_m}\longrightarrow\infty .
\]

From now on, until a limit is taken again, \(X_{h,i},p_{h,i}\) denote the actual quantities in the iteration, not yet divided by \(R\).
Let \(i<j\) be the labels of the two zero depths in \(q_{a_*}\), and let \(f\) be the remaining label. Then
\begin{equation}\label{eq:real-pair-zero}
 X_{0,i}/R,\ X_{0,j}/R\to0,\qquad X_{0,f}/R\to B_*,\qquad \mathbf p_0/R\to0 .
\end{equation}
Use the following two quantities to record the gap between the main components and the extent to which the third component lags behind them:
\begin{equation}\label{eq:real-pair}
 \xi_h=\log\frac{G_{h,i}}{G_{h,j}}=X_{h,j}-X_{h,i},\qquad
 Y_h=\log\frac{\sqrt{G_{h,i}G_{h,j}}}{G_{h,f}}=X_{h,f}-\tfrac12(X_{h,i}+X_{h,j}).
\end{equation}
All depths are nonnegative, so \(Y_h\le X_{h,f}\le W_h\le F_h\).
By \eqref{eq:real-pair-zero}, we get \(\xi_0/R\to0\) and \(Y_0/R\to B_*\).
Substituting \eqref{eq:logs} into these two depth differences cancels the common minimum, giving
\begin{align}
 \xi_{h+1}-\xi_h&=p_{h,j}-p_{h,i},\nonumber\\
 Y_{h+1}-Y_h&=p_{h,f}-(p_{h,i}+p_{h,j})/2. \label{eq:Ydiff}
\end{align}
Use \eqref{eq:Ydiff} at \(h=0\). Since \(\mathbf p_0/R\to0\), both differences divided by \(R\) tend to zero,
hence
\begin{equation}\label{eq:real-pair-start}
 \xi_0/R,\ \xi_1/R\to0,\qquad Y_0/R,\ Y_1/R\to B_* .
\end{equation}

In \eqref{eq:real-pair-start}, what tends to zero is \(\xi_0/R,\xi_1/R\); the actual \(\xi_0,\xi_1\) may even grow with \(R\).
Taking the limit the first time retains only gaps of order \(R\), so it does not reveal how many steps a smaller gap needs to grow.
We track these quantities in the actual segment until \(|\xi_h|\) reaches a fixed proportion of \(R\),
while ensuring that the third component is much smaller than both main components.

\atopstep{Two-eigenvalue estimates on actual segments}

\begin{lemma}[Approximate recursion for the two main components]\label{lem:real-rec}
Fix the labels \(i<j\) of the two main components, and define \(\xi_h,Y_h\) by \eqref{eq:real-pair}.
Suppose the actual segment contains three consecutive finite states \(h,h+1,h+2\). Fix \(\beta>0\) and take \(0<\delta\le\beta/2\).
If \(Y_h\ge\beta R\) and \(|\xi_h|\le\delta R\), then for sufficiently large \(R\),
\begin{equation}
 \xi_{h+2}=\xi_{h+1}-2\xi_h+O(e^{-cR}),\qquad
 Y_{h+2}\ge Y_{h+1}-K(1+|\xi_h|).
 \label{eq:real-rec}
\end{equation}
Here \(c,K\), the constants in \(O(\cdot)\), and the threshold for \(R\) may depend only on the spectrum and \(\beta\).
\end{lemma}
The proof is in Appendix~\ref{app:real-estimates}.

A single \(|\xi_h|\) can decrease at the next step, for example when \(\xi_h\) is very close to \(2\xi_{h-1}\).
Therefore we estimate two adjacent terms together, using the quadratic form in \eqref{eq:rec-energy} that doubles at each step.
In this section let \(\gamma_E=13/10\), as a lower bound for the factor by which the energy grows at each step.
\begin{lemma}[Energy growth]\label{lem:energy}
Let
\begin{equation}\label{eq:real-norm}
 E_h=(\xi_h^2-\xi_h\xi_{h-1}+2\xi_{h-1}^2)^{1/2}.
\end{equation}
In an exterior segment containing steps \(h-1,h\), if \(Y_{h-1}\ge\beta R\) and \(Y_h\ge\beta R\), then for sufficiently large \(R\),
\[
 |\xi_{h-1}|+|\xi_h|\ge\tau
\]
(\(\tau\) depends only on the spectrum, the fixed-point neighborhoods, and \(\beta\)), hence
\[
 E_h\ge e_*=\frac{\tau}{2},
\]
and if in addition \(|\xi_{h-1}|\le\delta R\), \(0<\delta\le\beta/2\), and the segment contains step \(h+1\),
then \eqref{eq:real-rec} of Lemma~\ref{lem:real-rec} gives
\begin{equation}\label{eq:energy-growth}
 |E_{h+1}-\sqrt2 E_h|\le K'e^{-cR},\qquad
 E_{h+1}\ge\gamma_E E_h .
\end{equation}
\end{lemma}
The proof is in Appendix~\ref{app:real-estimates}.

For example, if \(\xi_h=0\), \eqref{eq:real-rec} at \(h-1\) gives
\(\xi_{h+1}=-2\xi_{h-1}+O(\ee^{-cR})\).
Thus even if the two components are equal at the current step, they may still separate at the next step.
If the gaps at two adjacent steps both tend to zero, and the ratio of the third component to the two main components also tends to zero,
then the two main weights at this step both tend to \(1/2\), and the reciprocal step size computed from the previous step also tends to the corresponding midpoint.
This is precisely the situation excluded by an exterior segment. Hence \(E_h\) has a positive lower bound, and growing geometrically from this lower bound to a fixed proportion of \(R\) requires only \(O(\log R)\) steps.

Before the gap between the two main components first reaches \(\delta R\), the gap between the third component and the main components must remain sufficiently large.
For this purpose, we use Lemma~\ref{lem:sum-back} in Appendix~\ref{app:real-estimates} to obtain an upper bound on the sum of the amplitude gaps from the growth of the energy at each step.

Below we denote the stopping step of each segment by \(N\), which varies with the segment index.
To avoid assuming in advance that \(Y\) is always large, we allow any of three events to terminate the computation, and then rule out two of them one by one.
\begin{lemma}[The logarithmic amplitude gap reaches a given threshold]\label{lem:gap}
Suppose a sequence of exterior segments has been renumbered according to \eqref{eq:shift-index}, satisfies \eqref{eq:real-pair-start},
\(R\to\infty,\ T\to\infty\), and satisfies either \(F_T/R\to0\) for Type I or \(T/\log R\to\infty\) for Type II.
Take \(\beta=B_*/2\). There exists \(\delta_0\in(0,\beta/2]\) such that every fixed \(0<\delta<\delta_0\) has the following property.
Let
\[
 N=\min\{h\in\{0,\ldots,T\}:Y_h\le\beta R\ \text{or}\ |\xi_h|\ge\delta R\ \text{or}\ h=T\}.
\]
Then for sufficiently large \(R\), \(N<T\), and \(N\) is the first time \(|\xi_N|\ge\delta R\);
moreover,
\[
 N=O(\log R),\qquad
 \sum_{h=0}^N|\xi_h|\le K_1\delta R,\qquad
 Y_h\ge(B_*-K_2\delta-o(1))R\quad(0\le h\le N),
\]
where \(K_1,K_2\) are independent of \(\delta\); one may take \(\delta_0=B_*/[32(K_2+1)]\), and \(N\to\infty\) along this sequence of segments.
\end{lemma}
\begin{proof}
By \eqref{eq:real-pair-start} and \(T\to\infty\), for sufficiently large \(R\)
we have \(N\ge2\), and Lemma~\ref{lem:energy} gives \(E_1\ge e_*\).
For \(1\le h<N\), the values of \(Y\) at steps \(h-1\) and \(h\) are both greater than \(\beta R\),
and \(|\xi_{h-1}|<\delta R\). Hence \eqref{eq:energy-growth} of Lemma~\ref{lem:energy}
applies all the way to \(h+1=N\).
Therefore \(E_N\ge\gamma_E^{N-1}E_1\ge\gamma_E^{N-1}e_*\).
Taking \(h=N-2\) in the first formula of \eqref{eq:real-rec} gives
\(|\xi_N|\le3\delta R+O(e^{-cR})\). After fixing \(\delta\), take \(R\) sufficiently large
so that the error is at most \(\delta R\). Together with \(|\xi_{N-1}|<\delta R\),
we get \(E_N\le\sqrt{22}\delta R<5\delta R\).
Since \(\delta\le1\), taking logarithms gives
\[
 N\le1+\frac{\log(5R/e_*)}{\log\gamma_E}.
\]
By Lemma~\ref{lem:sum-back}, one may take \(K_1=40>5\sqrt2(1+\gamma_E/(\gamma_E-1))\).
For each \(2\le r\le N\), summing the second formula of \eqref{eq:real-rec} from \(h=0\) to \(r-2\) gives
\[
 Y_r\ge Y_1-K(r-1)-K\sum_{h=0}^{r-2}|\xi_h|
 \ge Y_1-KN-KK_1\delta R .
\]
Since \(N/R\to0\) and \(Y_0/R,Y_1/R\to B_*\), setting \(K_2=KK_1\) gives the stated uniform lower bound.
After fixing \(\beta\), \(K\) is independent of \(\delta\), so \(K_2\) is also independent of \(\delta\).
Take \(\delta_0=B_*/[32(K_2+1)]\le\beta/2\). The calculation above holds for every fixed \(0<\delta<\delta_0\).
Since \(K_2\delta<B_*/32\), for sufficiently large \(R\) the absolute value of the remainder is also less than \(B_*/32\).
Thus \(Y_N/R>B_*-2B_*/32>\beta\), ruling out stopping triggered by \(Y_N\).
In Type I, if \(N=T\), then \(F_T/R\ge Y_T/R>\beta\), contradicting the endpoint condition.
In Type II, if \(N=T\), then \(T=O(\log R)\), contradicting the remaining-length condition.
Hence the first event to occur is \(|\xi_N|\ge\delta R\).

It remains to prove \(N\to\infty\). If \(N\) were bounded along a subsequence, taking a further subsequence would make \(N\) the same integer.
Applying \eqref{eq:real-rec} finitely many times from \(\xi_0,\xi_1=o(R)\) up to this integer
gives \(\xi_N=o(R)\), contradicting the stopping condition.
\end{proof}

\subsection{After the switch, the depth sum exceeds the upper bound}\label{sec:reselect}

Lemma~\ref{lem:gap} found the first time \(N\) at which the logarithmic amplitude gap between the two main components reaches \(\delta R\).
To apply the strict increase of Lemma~\ref{lem:switch}, we need a comparison starting point and need the first three updates from there to have no switch.
Below we prove that counting six steps back from \(N\) is enough. The first three updates are used to find a comparison starting point, and the next three to ensure \(k\ge3\).
These six steps only determine where to start the comparison; the first switch may still occur long after step \(N\).

\begin{lemma}[Finding a comparison starting point among seven consecutive states]\label{lem:six}
Suppose a bounded sequence of limit states \(q_0,q_1,\ldots\) satisfies the adjacent relations of Lemma~\ref{lem:limit}.
Suppose the same component \(f\) is strictly smallest at every step from \(0\) through \(6\) and the two main components have different depths at step \(6\).
Then there exist integers \(s\in\{1,2,3\}\) and \(r>6\) such that step \(s\) is a comparison starting point and
\begin{equation}\label{eq:six-gain}
 W_r\ge\tfrac{16}{15} W_s .
\end{equation}
\end{lemma}
\begin{proof}
Fix the other two labels as \(i,j\), and let \(\xi_h=X_{h,j}-X_{h,i}\).
When \(\xi_h>0\), \(i\) is the unique largest component; when \(\xi_h<0\), \(j\) is the unique largest component.
By \eqref{eq:limit-X}, subtracting the two components gives
\(\xi_{h+1}=\xi_h+p_{h,j}-p_{h,i}\).
For \(1\le h\le5\), component \(f\) at step \(h-1\) is strictly smallest, so by \eqref{eq:pair-step-sum} in the proof of Lemma~\ref{lem:rec},
\[
 p_{h,j}-p_{h,i}=-2\xi_{h-1},\qquad \xi_{h+1}=\xi_h-2\xi_{h-1}.
\]
Here the recursion starts at \(h=1\), using the known \(\xi_0,\xi_1\) directly, without assuming that step \(0\) is a comparison starting point.
If \(\xi_0=\xi_1=0\), the recursion gives \(\xi_6=0\), contradicting the assumption.

Among \(\xi_0,\xi_1,\xi_2,\xi_3\), there must be two adjacent terms with the same strict sign.
If \(\xi_0\xi_1>0\), the first two terms already satisfy the requirement.
If \(\xi_1\ne0\) and \(\xi_0\xi_1\le0\), then \(\xi_1\xi_2=\xi_1^2-2\xi_0\xi_1>0\).
In the remaining case \(\xi_1=0\), we have \(\xi_2=-2\xi_0\ne0\) and \(\xi_3=\xi_2\).

Denote the two terms found by \(\xi_{s-1},\xi_s\); the three cases above correspond respectively to \(s=1,2,3\).
The two terms have the same strict sign, so at these two steps there is the same unique largest component; denote its label by \(I\).
At step \(s-1\), the depth of \(f\) exceeds the two main depths, and \(\xi_{s-1}\ne0\) separates those two. Thus all three depths are distinct and \eqref{eq:limit-rule} forces \(H=0\).
Hence at step \(s\) we have \(\mathbf p_s=2|\xi_{s-1}|e_I\). Since \(I\) is still the unique largest component at this step,
comparison with \eqref{eq:switch-start} shows that this step is a comparison starting point with \(\zeta=|\xi_{s-1}|\).
Component \(f\) is still strictly smallest, so \(V_s>0\).

Starting from step \(s\), use the numbering of Lemma~\ref{lem:rec}. That lemma guarantees the existence of a first switch.
If the switch occurs at \(k\to k+1\) in the new numbering, it occurs from step \(s+k\) to step \(s+k+1\) in the original sequence.
Up to original step \(6\), \(f\) is still strictly smallest, so
\[
 s+k+1\ge7,\qquad k\ge6-s\ge6-3=3 .
\]
This also shows why seven states are taken. Even if the comparison starting point is found only at step \(3\), one can still guarantee \(k\ge3\).
Thus \eqref{eq:gain} of Lemma~\ref{lem:switch} gives
\[
 \max\{W_{s+k+1},W_{s+k+2}\}\ge\tfrac{16}{15}W_s .
\]
Choose \(r\) among these two step numbers to be the one attaining the maximum; necessarily \(r>6\).
\end{proof}

\begin{lemma}[Ruling out the two types of counterexample segments]\label{lem:no-bad}
Among exterior segment sequences satisfying \eqref{eq:row}, neither of the two types in \eqref{eq:segments} exists.
\end{lemma}
\begin{proof}
\atopstep{Starting from step \(N-6\), how many steps can still be taken}
In Lemma~\ref{lem:gap}, fix \(0<\delta<B_*/[32(K_2+1)]\).
Let \(N=N_m\) be the stopping step of the \(m\)-th segment. Since \(N\to\infty\), eventually \(N\ge6\).
In Type I, \(F_N/R\ge Y_N/R>\beta\). If along some subsequence \(T-N\le l\), where \(l\) is a fixed integer,
then \eqref{eq:slow} of Lemma~\ref{lem:slow} gives
\[
 F_T/R\ge2^{-(T-N)} F_N/R-2C_\Lambda/R\ge2^{-l}\beta-2C_\Lambda/R .
\]
For sufficiently large \(m\), the right-hand side is bounded below by a positive constant, contradicting \(F_T/R\to0\). In Type II,
\((T-N)/\log R=T/\log R-N/\log R\to\infty\), because the first term tends to infinity and the second is bounded.
In both types, \(T-N\to\infty\).

\atopstep{The second limit still lies in the same set}
Take step \(N-6\) as the new step \(0\). By \eqref{eq:shift-index}, its step number in the original segment is
\(\ell_m=n_m+N_m-6\). The correspondence between the three numbering schemes is
\[
\begin{array}{c|ccc}
 &\text{\shortstack{Current\\starting point}}
 &\text{\shortstack{Gap reaches\\threshold}}
 &\text{\shortstack{\(j\) steps from the\\current starting point}}\\ \hline
 \text{current numbering}&0&6&j\\
 \text{numbering in Lemma~\ref{lem:gap}}&N_m-6&N_m&N_m-6+j\\
 \text{original segment numbering}&\ell_m&n_m+N_m&\ell_m+j
\end{array}
\]
Take any fixed integer \(j\ge0\). Since \(N_m\ge6\) and
\[
 T_m-(\ell_m+j)=(T-N_m)+6-j\longrightarrow\infty ,
\]
for sufficiently large \(m\) we have \(0\le\ell_m+j\le T_m\). This already satisfies the requirement of Type I.
For Type II, from \((T-N_m)/\log R_m\to\infty\) obtained above, we also have
\begin{equation}\label{eq:second-room}
 \frac{T_m-(\ell_m+j)}{\log R_m}
 =\frac{T-N_m}{\log R_m}+\frac{6-j}{\log R_m}\longrightarrow\infty .
\end{equation}
The Type I argument above and \eqref{eq:second-room} for Type II show that \(\ell_m+j\) is an allowed position in \eqref{eq:pick}.

Now take \(\ell_m\) as the starting point and, by Appendix~\ref{sec:diagonal}, take another common subsequence to obtain
\begin{equation}\label{eq:second-limits}
 \bar q_j=\lim_{m\to\infty} q_{m,\ell_m+j}\quad(j\ge0).
\end{equation}
What changes here is the chosen position in each segment. The segments come from the sequence fixed in Section~\ref{sec:pick},
and normalization still uses the original \(R_m\), so all conditions of \eqref{eq:pick} have been checked item by item above.
By \eqref{eq:peak},
\begin{equation}\label{eq:second-cap}
 \bar q_j\in\K,\qquad \bar W_j:=W(\bar q_j)\le B_*\quad(j\ge0).
\end{equation}
This upper bound comes from the maximality of \(B_*\) over the whole \(\K\). The \(\bar q_j\) may differ from the \(q_j\) obtained the first time.
Since two adjacent terms in \eqref{eq:second-limits} converge along the same subsequence, Lemma~\ref{lem:limit} can still be used.
Boundedness of the sequence follows from \(\K\subset[0,1]^6\).

\atopstep{Checking the seven states and applying Lemma~\ref{lem:six}}
Let \(\bar\xi_j,\bar Y_j\) denote the quantities computed from the depths of \(\bar q_j\) according to \eqref{eq:real-pair}.
For example, \(\bar\xi_6=\lim_m \xi_{N_m}/R_m\), with the limit on the right taken along the subsequence just chosen.
Before step \(N\), \(|\xi_h|<\delta R\). At step \(N\),
Lemma~\ref{lem:gap} and its proof give \(\delta R\le|\xi_N|\le3\delta R+O(\ee^{-cR})\).
Dividing these quantities by \(R\) and taking limits, together with the uniform lower bound on \(Y\) in that lemma, gives
\[
 |\bar\xi_6|\ge\delta,\qquad |\bar\xi_j|\le3\delta,\qquad
 \bar Y_j\ge B_*-K_2\delta\qquad(0\le j\le6).
\]
For any two depths \(u,v\), the depth of the component with smaller amplitude is \(\max\{u,v\}=(u+v+|v-u|)/2\).
Hence the extra depth of component \(f\) over it is at least
\[
 \bar Y_j-|\bar\xi_j|/2\ge B_*-(K_2+3/2)\delta>0 .
\]
The last step uses \((K_2+3/2)\delta\le(3/2)(K_2+1)\delta<3B_*/64\).
Thus during these seven steps \(f\) is always strictly smallest, and the other two depths at step \(6\) are different.
Lemma~\ref{lem:six}, \eqref{eq:six-gain}, gives \(s\in\{1,2,3\}\) and \(r>6\) such that \(\bar W_r\ge(16/15)\bar W_s\).
Although the value of \(r\) is not known when taking the subsequence, \eqref{eq:second-cap} already holds for every integer \(j\ge0\), so \(\bar W_r\le B_*\).
Using \(\bar W_s\ge\bar Y_s\) and \(K_2\delta<B_*/32\), we obtain
\begin{equation}\label{eq:gain-contradiction}
 B_*\ge \bar W_r\ge\tfrac{16}{15}\bar W_s
 \ge\tfrac{16}{15}(B_*-K_2\delta)>B_* .
\end{equation}
The last step uses \((16/15)(1-1/32)=31/30>1\).
Thus we obtain a point \(\bar q_r\in\K\) whose depth sum is larger than \(B_*\),
contradicting \eqref{eq:peak}. This rules out the two types of counterexample segments.
\end{proof}

\section{Convergence criterion and open set of initial points}\label{sec:mainproof}
We first convert the segment estimates into a lower bound on the growth of \(F\), then find a time when the largest component is much larger than the second largest component.
At that time we use the gradient norm estimate for two consecutive steps.

\subsection{Scale growth and gradient norm decrease}
\begin{proof}[Proof of Theorem~\ref{thm:scale}(i) and (ii)]
We first establish
\begin{equation}
 F_n\ge\theta\max_{0\le j\le n}F_j.
 \label{eq:no-drop}
\end{equation}
for every exterior segment starting at \(F_0\ge H_1\), with \(H_1>1\) large enough and \(0<\theta<1\) independent of the segment.

If no \(H_1,\theta\) satisfy \eqref{eq:no-drop}, then for each \(m\ge2\) we can take \(H_1=m\) and \(\theta=1/m\)
and find a segment starting from \(F_0\ge m\) but satisfying \(F_N< m^{-1}\max_{0\le j\le N}F_j\) at some step \(N\).
Using the Type I truncation method in Appendix~\ref{app:segment-details}, take the time at which the maximum up to step \(N\) is attained as the new starting point.
The maximum of the new segment satisfies \(R_m\ge m\), and the ratio of the endpoint value to the maximum is less than \(1/m\), yielding a Type I sequence.

If no \(R_*,C_*\) satisfy the doubling conclusion, then for each \(m\ge2\) we can take \(R_*=m\) and \(C_*=m\)
and find a threshold \(r_m\ge m\) and a corresponding exterior segment with starting point \(F_0\ge r_m\),
such that \(F\le2r_m\) throughout the first \(\lceil m\log r_m\rceil\) updates.
Truncating this piece from the starting point and using the calculation in Appendix~\ref{app:segment-details} yields a Type II sequence.
Lemma~\ref{lem:no-bad} rules out both types of sequences. This proves (i) and (ii).
\end{proof}

\begin{lemma}[Scale growth]\label{lem:scale-growth}
There exist \(H_2,c_1>0\). If the initial state is outside the three neighborhoods, \(F_0\ge H_2\), and all subsequent
logarithmic variables are finite, then all subsequent states remain outside the three neighborhoods, and all sufficiently large \(n\) satisfy \(F_n\ge\exp(c_1\sqrt n)\).
\end{lemma}
\begin{proof}
Use \(H_1,\theta,R_*,C_*\) from Theorem~\ref{thm:scale}(i) and (ii).
Take \(H_2>\max(H_1,H_{\rm nb}/\theta,R_*)\), where \(H_{\rm nb}\) is given by Lemma~\ref{lem:neighborhood}.
Then starting from \(F_0\ge H_2\),
if the first entry into \(\D_P\) is at step \(n+1\), the segment through step \(n\) is exterior.
Thus \eqref{eq:no-drop} gives \(F_n\ge\theta F_0>H_{\rm nb}\). By \eqref{eq:enter}, step \(n\) already lies in \(\D_P\), a contradiction.
Hence under the assumptions of this lemma, the iteration always remains outside the three neighborhoods.

Next we estimate the growth rate of \(F\). Let \(\tau_j=\min\{n:F_n\ge2^jH_2\}\). We have \(\tau_0=0\).
If \(\tau_j\) already exists, then starting from that step and using the doubling estimate just proved gives
\[
 0\le\tau_{j+1}-\tau_j\le\lceil C_*\log(2^jH_2)\rceil
 \le C'(j+1).
\]
If two thresholds are crossed at once, the difference on the left is zero. By induction, every \(\tau_j\) is finite, and
\[
 \tau_m\le C'\sum_{j=0}^{m-1}(j+1)=C'm(m+1)/2\le C_1(m+1)^2 .
\]
Given a very large \(n\), we need to find a threshold that must already have been crossed by step \(n\).
Take \(m=\lfloor\sqrt{n/(4C_1)}\rfloor\); when \(n\ge4C_1\),
\(m+1\le\sqrt{n/C_1}\), so \(\tau_m\le n\). By \eqref{eq:no-drop},
\[
 F_n\ge \theta F_{\tau_m}\ge\theta 2^m H_2,\qquad
 \log F_n\ge\log(\theta H_2/2)+\frac{\log2}{2\sqrt{C_1}}\sqrt n .
\]
Halving the coefficient of \(\sqrt n\) absorbs the constant term for sufficiently large \(n\).
\end{proof}

\atopstep{From the total scale to the gap between the two largest components}
Here \(R\) is used as a \emph{lower bound} on \(F\) along a segment of the iteration. We need to find a large \(U\) within finitely many steps.
\begin{lemma}[Lower bound on the logarithmic gap between the two largest components]\label{lem:gap-escape}
Suppose an exterior segment \(0,\ldots,T\) satisfies \(F\ge R\) everywhere.
Fix \(\delta_1=1/128\). There exists \(K_3\), depending only on the spectrum and the fixed-point neighborhoods,
such that when \(R\) is sufficiently large and \(T\ge\lfloor K_3\log R\rfloor\),
some step in \(0,\ldots,\lfloor K_3\log R\rfloor\) satisfies \(U\ge\delta_1R\).
\end{lemma}
\begin{proof}
Consider only the first \(\lfloor K_3\log R\rfloor\) updates. For simplicity, still denote the length of this piece by \(T\).
Assume for contradiction that every step of this piece satisfies \(U<\delta_1R\).
Continue to use \(K_0=\log(2D/d_\Lambda)\) from Lemma~\ref{lem:slow}.
By the distance estimate in the proof of that lemma, at most one \(p_i\) exceeds \(K_0\).
The two largest components each have a depth \(X_i\) not exceeding \(U\), and at least one of them satisfies \(p_i\le K_0\);
hence \(\min_i(X_i+p_i)\le U+K_0\). Require \(R\ge\max(\mathrm e,96K_0)\).
Let \(m=\min_i(X_i+p_i)\). Summing \eqref{eq:logs} and using the bound on \(m\) gives
\[
 W^+=F-3m\ge R-3\delta_1 R-3K_0>R/2.
\]
Thus from step \(1\) onward \(V=W-2U>31R/64\). The largest depth \(U+V=W-U\) is attained by a unique component, say \(f\).
At each step from \(1\) through \(T-1\), the next value \(U^+\) of \(U\) also satisfies \(U^+<\delta_1R\), while
\[
 X_f^+=X_f+p_f-m\ge W-2U-K_0>
 (1/2-2\delta_1-1/96)R>\delta_1R>U^+ .
\]
The only depth strictly greater than \(U^+\) is the largest one. Hence \(f\) stays the smallest component, and we can use the same two leading labels from step \(1\) through step \(T\).
By \eqref{eq:real-pair} and \eqref{eq:scale}, throughout these steps
\[
 Y=(U+V)-U/2=W-3U/2>R/4,\qquad |\xi|=U<\delta_1R.
\]
In Lemma~\ref{lem:energy} take \(\beta=1/4\) and \(\delta=\delta_1<\beta/2\).
For sufficiently large \(R\), if \(T\ge2\), then the values of \(Y\) at steps \(1\) and \(2\) are both at least \(\beta R\),
so \(E_2\ge e_*\), and for \(2\le h<T\) we have \(E_{h+1}\ge\gamma_E E_h\).
On the other hand, \(|\xi_T|,|\xi_{T-1}|<\delta_1R\). Estimating the quadratic form in \eqref{eq:real-norm} term by term gives \(E_T\le2\delta_1R\),
so \(e_*\gamma_E^{T-2}\le2\delta_1R\), i.e.
\(T\le2+(\log R+\log(2\delta_1/e_*))/\log\gamma_E\).
One may take \(K_3=4+(1+|\log(2\delta_1/e_*)|)/\log\gamma_E\).
For \(\log R\ge1\), the right-hand side is at most \((K_3-2)\log R<\lfloor K_3\log R\rfloor\), a contradiction.
\end{proof}
\atopstep{Total number of steps used by repeated approaches}
Lemma~\ref{lem:gap-escape} guarantees that the two largest components will separate.
Lemma~\ref{lem:scale-growth} also controls the effect of subsequent approaches.
For example, starting from an exterior state with \(F_0\ge R\), assume that the logarithmic variables remain finite and \(R\) is sufficiently large.
Until \(F\) first exceeds \(2R\), no matter how many times the labels of the top two change, at most \(\lceil C_*\log R\rceil\) updates occur in total.
Taking the thresholds \(H_2,2H_2,\ldots,2^{m-1}H_2\) successively, the upper bound on the total number of steps accumulates to \(O(m^2)\).
This explains the \(\sqrt n\) in \eqref{eq:rate}.

\atopstep{Controlling the gradient after two steps by the gap between the two largest components}
Continue to use \(L_s=I-A/s\), and fix in this section the operator norm bound
\[
 M=1+\lambda_3/\lambda_1,\qquad \norm{L_s}\le M\quad(s\in[\lambda_1,\lambda_3]).
\]
\begin{lemma}[Upper bound on the gradient norm after two steps]\label{lem:two-filter}
Suppose \(g_j,g_{j+1},g_{j+2}\) are updated according to \eqref{eq:bb}, and \(g_j\) has at least two nonzero components.
Let \(U_j\) be the logarithm of the ratio of the largest amplitude to the second largest amplitude. There exists a constant \(C_{\rm filt}>0\), depending only on the spectrum, such that
\begin{equation}
 \norm{g_{j+2}}\le C_{\rm filt}e^{-U_j}\norm{g_j}.
 \label{eq:two-filters}
\end{equation}
\end{lemma}
\begin{proof}
Choose a component \(i\) of largest amplitude. By \eqref{eq:map},
\[
 |\mu_j-\lambda_i|
 \le \frac{\sum_{\ell\ne i}|\lambda_\ell-\lambda_i|G_{j,\ell}^2}{\sum_\ell G_{j,\ell}^2}
 \le 2D\ee^{-2U_j}.
\]
The last step uses \(G_{j,\ell}\le \ee^{-U_j}G_{j,i}\) (\(\ell\ne i\)), which also applies when \(G_{j,\ell}=0\).
First estimate the size of \(L_{\mu_j}h_j\). Its multiplier in the \(i\)-th direction satisfies
\[
 |1-\lambda_i/\mu_j|\le (2D/\lambda_1)\ee^{-2U_j}.
\]
The absolute values of the other two multipliers are at most \(M\), and the corresponding component amplitudes are already at most \(\ee^{-U_j}\norm{h_j}\).
Summing the squares of the three components gives
\[
 \norm{L_{\mu_j}h_j}^2
 \le[(2D/\lambda_1)^2\ee^{-4U_j}+2M^2\ee^{-2U_j}]\norm{h_j}^2 .
\]
The actual iteration first uses \(s_j\), then uses \(s_{j+1}=\mu_j\).
Multiplying the two matrices gives \(I-(1/s_j+1/\mu_j)A+A^2/(s_j\mu_j)\), and the order does not matter.
Therefore we can use the bound just computed:
\[
 \norm{h_{j+2}}=\norm{L_{\mu_j}L_{s_j}h_j}
 =\norm{L_{s_j}L_{\mu_j}h_j}\le M\norm{L_{\mu_j}h_j}.
\]
Using \(\ee^{-4U_j}\le\ee^{-2U_j}\) gives the claimed estimate for \(h\) with constant \(M\sqrt{(2D/\lambda_1)^2+2M^2}\).
By \eqref{eq:norm-equivalence}, passing from \(h\) to \(g\) costs at most a factor \(\kappa^{\epsilon/2}\). Thus both rules satisfy \eqref{eq:two-filters} with \(C_{\rm filt}=\sqrt\kappa\,M\sqrt{(2D/\lambda_1)^2+2M^2}\).
\end{proof}
\subsection{Proof of the spectral criterion and openness of the initial-point set}\label{sec:middle-hit}
\atopstep{When the reciprocal step size equals the middle eigenvalue}
As long as the components corresponding to the smallest and largest eigenvalues are both nonzero, the Rayleigh quotient lies strictly in
\((\lambda_1,\lambda_3)\). By induction using \eqref{eq:bb}, \(s_n\) for a full-spectrum initial point always lies in this interval,
so the endpoint components are nonzero at every finite step. A zero multiplier at some step can only eliminate the \(\lambda_2\) component.
After elimination, only the two endpoint components remain. Let
\[
 \xi_j=\log(G_{j,1}/G_{j,3}),\quad
 z_j=\tfrac12\log\frac{s_j-\lambda_1}{\lambda_3-s_j},\quad
 E(\xi,z)=(\xi^2+\xi z+2z^2)^{1/2}.
\]
Here \(z_j\) denotes the relative position of the reciprocal step size between the two endpoints.
By \eqref{eq:two-mode-map} and \eqref{eq:two-mode-norm} in Appendix~\ref{app:fixed-point},
\((\xi_{j+1},z_{j+1})=(\xi_j+2z_j,-\xi_j)\), so \(E\) is multiplied by \(\sqrt2\) at each step.
If \(E=0\) at some step, then that step is at the two-endpoint equal-amplitude fixed point \(P_{13}\).
Lemma~\ref{lem:neighborhood} shows that its preceding step can only be \(P_{13}\).
Working backward step by step, the initial state can only be \(P_{13}\), contradicting that the middle component of the initial gradient is nonzero. Hence \(E>0\).
Specifically, if \(k\) is the first index with \(s_k=\lambda_2\), then \(G_{k+1,2}=0\) by \eqref{eq:amplitude-update}. Set \(n_0=k+1\). The two coordinates above are defined at every \(j\ge n_0\).
Write \(\mathcal E_j=E(\xi_j,z_j)\); then \(\mathcal E_j=\mathcal E_{n_0}(\sqrt2)^{j-n_0}\).
From \(z_{j+1}=-\xi_j\) in \eqref{eq:two-mode-map}, we obtain
\begin{equation}\label{eq:two-mode-gap}
 E(\xi_{j+1},z_{j+1})^2\le4\max\{|\xi_j|,|\xi_{j+1}|\}^2 .
\end{equation}
Since only the two endpoint components remain, \(U_j=|\xi_j|\), and \eqref{eq:two-filters} still applies.
Let \(m=\lfloor n/2\rfloor\); for sufficiently large \(n\), steps \(m,m+1\) are both after elimination.
By \eqref{eq:two-mode-gap} and \eqref{eq:two-mode-norm}, at least one of \(j=m,m+1\) satisfies
\(U_j\ge c_2(\sqrt2)^m\), where \(c_2>0\) may depend on the spectrum and the initial point.
Then \(j+2\le n\); applying \eqref{eq:two-filters} to these two steps and using the uniform operator norm bound for the remaining steps gives
\(\log\norm{g_n}\le O(n)-c_2(\sqrt2)^m\), hence \eqref{eq:rate}. Indeed \((\sqrt2)^m/\exp(c\sqrt n)\to\infty\) for any fixed \(c>0\).

The same argument applies if exactly two components \(i,j\), with \(\lambda_i<\lambda_j\), are present from the start. In that case use these two eigenvalues in the definitions of \(\xi,z\) and take \(n_0=0\). The initial exact line search and all subsequent weighted means are strictly between them. If \(E(\xi_0,z_0)>0\), the growth of this norm and \eqref{eq:two-filters} again give \eqref{eq:rate}.
\medskip
\begin{proof}[Proof of Theorem~\ref{thm:main}]
Since the eigenvalues are distinct and unequally spaced, none of the three pair midpoints belongs to \(\Lambda\).
Choose the neighborhoods in Lemma~\ref{lem:neighborhood} small enough that the distance of \(s\) to \(\Lambda\) on their union is bounded below by a positive constant. Fix \(H_2\) from Lemma~\ref{lem:scale-growth} for these neighborhoods. Take \(0<\delta_A<D\) smaller than this lower bound and small enough that \(\log(D/\delta_A)>H_2\).

Suppose \(\dist(s_k,\Lambda)<\delta_A\). If \(s_j=\lambda_2\) for some \(j\), the argument above gives \eqref{eq:rate}. Otherwise all states are finite.
At step \(k\), choosing a nearest eigenvalue \(\lambda_i\) gives
\[
 F_k\ge p_{k,i}=\log\frac D{|\lambda_i-s_k|}>\log(D/\delta_A)>H_2 .
\]
The state is exterior by the choice of \(\delta_A\).
Apply Lemma~\ref{lem:scale-growth} starting at step \(k\).
Since \(\sqrt{n-k}\ge\sqrt{n/2}\) for \(n\ge 2k\), we have
\(F_n\ge\exp(c_1\sqrt n)\) eventually, with \(c_1\) equal to the constant in that lemma divided by \(\sqrt2\).
Let \(m=\lfloor n/2\rfloor\), \(R=\exp(c_1\sqrt m)\). On the segment from \(m\) to \(n-2\),
\(F\ge R\) and the length exceeds \(K_3\log R\), so Lemma~\ref{lem:gap-escape} gives a step \(j\) with \(U_j\ge\delta_1R\).
Since \(\sqrt m/\sqrt n\to1/\sqrt2\), for any \(0<c_2<c_1/\sqrt2\),
all sufficiently large \(n\) satisfy \(\delta_1R\ge\exp(c_2\sqrt n)\).
Here \(n-2-m\) is at least \(n/2-2\), while \(K_3\log R=K_3c_1\sqrt m\), so the segment is indeed sufficiently long.
Using Lemma~\ref{lem:two-filter} between \(j\) and \(j+2\), and the uniform operator norm bound for the remaining steps,
we have \(\norm{g_n}\le M^{n-2}C_{\rm filt}\ee^{-U_j}\norm{g_0}\). Taking logarithms on both sides gives
\(\log\norm{g_n}\le O(n)-\delta_1\exp(c_1\sqrt m)\). Taking \(c=c_1/4\), independently of the initial point,
for sufficiently large \(n\) the right-hand side is less than \(-\exp(c\sqrt n)\), which is \eqref{eq:rate}.
This is because the ratio of \(\exp(c_1\sqrt m)\) to \(\exp(c\sqrt n)\) tends to infinity, and the former divided by \(n\) also tends to infinity.
Taking the \(n\)-th root of both sides of \eqref{eq:rate}, the upper bound becomes
\(\exp[-\exp(c\sqrt n)/n]\to0\).

In the second case, \(\dist(s_n,\Lambda)\ge\delta_A\) for all \(n\). Since
\(|1-\lambda_i/s_n|\ge\delta_A/\lambda_3\) for each \(i\), squaring the components of the actual gradient and summing gives
\(\norm{g_{n+1}}\ge(\delta_A/\lambda_3)\norm{g_n}\),
and multiplying step by step gives the lower bound in \eqref{eq:linear}, hence
\(\liminf_{n\to\infty}\norm{g_n}^{1/n}\ge\delta_A/\lambda_3>0\).

Next we prove the upper bound by induction in increasing order of the eigenvalues. Fix \(r_0=\max(1/2,1-\lambda_1/\lambda_3)\) and \(r_0<\rho<1\). In particular \(\delta_A/\lambda_3<D/\lambda_3=1-1/\kappa\le r_0\).
If \(s_n\ge2\lambda_i/3\), the absolute value of the \(i\)-th multiplier is at most \(r_0\).
This follows from \(\lambda_1/\lambda_3\le\lambda_i/s_n\le3/2\).
Otherwise, for \(n\ge1\), the identity \(s_n=\mu_{n-1}\) gives
\(\lambda_i\sum_{\ell\ge i}G_{n-1,\ell}^2/\sum_\ell G_{n-1,\ell}^2
 \le s_n<2\lambda_i/3\). Rearranging gives
\(\sum_{\ell\ge i}G_{n-1,\ell}^2\le2\sum_{\ell<i}G_{n-1,\ell}^2\).
Using the uniform operator norm bound \(M\) given in this section, we have
\(G_{n+1,i}\le M^2G_{n-1,i}\le\sqrt2 M^2(\sum_{\ell<i}G_{n-1,\ell}^2)^{1/2}\).

Start the induction from \(i=1\). Since \(s_n\ge\lambda_1\), the modulus of the multiplier for the first component is at most \(r_0\) at every step,
so one may take \(C_1=1\).
Suppose \(G_{n,\ell}\le C_\ell\rho^n\norm{h_0}\) for all \(n\) and \(\ell<i\). Define
\[
 D_i=M^2\Big(2\sum_{\ell<i}C_\ell^2\Big)^{1/2},\qquad
 C_i=\max\{1,M/\rho,D_i/\rho^2\}.
\]
For \(n=0,1\) the claimed bound follows from \(G_{0,i}\le\norm{h_0}\) and \(G_{1,i}\le M\norm{h_0}\).
For \(n\ge1\), assume the bound through step \(n\).
If \(s_n\ge 2\lambda_i/3\), then \(G_{n+1,i}\le r_0G_{n,i}\le C_i\rho^{n+1}\norm{h_0}\).
Otherwise the preceding two-step estimate gives
\[
 G_{n+1,i}\le M^2G_{n-1,i}
 \le D_i\rho^{n-1}\norm{h_0}\le C_i\rho^{n+1}\norm{h_0}.
\]
This proves the bound for component \(i\) at all steps. Squaring and summing gives
\(\norm{h_n}\le(\sum_i C_i^2)^{1/2}\rho^n\norm{h_0}\).
By \eqref{eq:norm-equivalence}, \(C=\sqrt\kappa\,(\sum_i C_i^2)^{1/2}\) works for both methods in \eqref{eq:linear}.
\end{proof}

\atopstep{A fact about volume.}
The zero set of a nonzero polynomial has volume zero. In one variable there are only finitely many roots.
Induct on the number of variables: expand the polynomial in powers of the last variable and take a nonzero coefficient polynomial.
By the induction hypothesis, the set of values of the first variables for which this coefficient vanishes has volume zero.
On each remaining line parallel to the last coordinate axis, there are only finitely many zeros.
First integrate with respect to the last variable in any bounded box, then integrate with respect to the other variables, obtaining volume zero.
Letting the box range over all positive integer side lengths suffices. Here we used that a countable union of zero-measure sets still has measure zero,
because for any \(\eta>0\), the covering volume of the \(j\)-th set may be taken to be less than \(\eta/2^j\).
\begin{proof}[Proof of Corollary~\ref{cor:open}]
The set of root-superlinear initial points in the full-spectrum domain is
\[
 \bigcup_{k\ge0}\{x_0\ \text{full spectrum}:\ \dist(s_k(x_0),\Lambda)<\delta_A\}.
\]
Even if the middle component becomes zero at some step, the two endpoint components remain nonzero, so the gradient norm and \(s_n\) remain strictly positive.
\eqref{eq:bb} gives a continuous iteration with respect to the initial point, so each \(s_k\) is continuous in the full-spectrum initial-point domain.
Moreover, the full-spectrum domain is the intersection of the three sets defined by the strict inequalities \(G_{0,i}>0\) with continuous left-hand sides, so it is open in \(\R^3\).
Each strict inequality gives an open set, and an arbitrary union is still open. In particular, each full-spectrum initial point with \(s_0=\lambda_2\) or \(s_1=\lambda_2\) belongs to this set together with an open ball about it.
To construct such a point, subtract \(\lambda_2\) from the weighted mean in \eqref{eq:bb}:
\[
 s_1-\lambda_2=\frac{(\lambda_3-\lambda_2)G_{0,3}^2-(\lambda_2-\lambda_1)G_{0,1}^2}{\norm{h_0}^2}.
\]
Thus \(s_1=\lambda_2\) when
\begin{equation}\label{eq:initial-hit}
 (\lambda_3-\lambda_2)G_{0,3}^2=(\lambda_2-\lambda_1)G_{0,1}^2,\qquad G_{0,2}>0 .
\end{equation}
Choose \(G_{0,1},G_{0,2}>0\), solve \eqref{eq:initial-hit} for \(G_{0,3}>0\), and take
\(h_0=\sum_iG_{0,i}v_i\) and \(x_0=x_*+A^{-1-\epsilon/2}h_0\).

For each fixed \(k\), \eqref{eq:bb} makes \(s_k\) a rational function of \(x_0\). The denominators stay nonzero whenever both endpoint components are nonzero. To show that the numerator of \(s_k-\lambda_2\) is a nonzero polynomial, we may therefore evaluate it at points with \(G_{0,2}=0\) and both endpoints present.
For BB1, equal endpoint amplitudes give the constant midpoint \((\lambda_1+\lambda_3)/2\ne\lambda_2\). For a calculation covering both methods, vary \(P_0>0\), where
\(P_n=w_{n,1}/w_{n,3}\), and put \(r_n=(s_n-\lambda_1)/D\).
Here \(P_n\) denotes a scalar ratio, distinct from the projections used in Section~\ref{sec:main}.
By \eqref{eq:bb} the ratio of the squared endpoint components of \(g_0\) is \(\kappa^\epsilon P_0\). The weights for \(s_{n+1}\) instead have ratio \(P_n\). Consequently
\begin{equation}\label{eq:boundary}
 \begin{aligned}
 r_0&=\frac1{1+\kappa^\epsilon P_0},&
 r_{n+1}&=\frac1{1+P_n},\\
 P_1&=\frac{\kappa^{-2\epsilon}}{P_0},&
 P_{n+1}&=\frac{P_n}{P_{n-1}^2}\quad(n\ge1).
 \end{aligned}
\end{equation}
Indeed, the last row follows by substituting the first into
\(P_{n+1}=P_n[r_n/(1-r_n)]^2\), obtained from \eqref{eq:map}.
Induction now gives
\begin{equation}\label{eq:odd-exponents}
 P_n=c_nP_0^{b_n},\qquad c_n>0,\quad b_0=1,\quad b_1=-1,\quad
 b_{n+1}=b_n-2b_{n-1}\quad(n\ge1).
\end{equation}
All exponents are odd, since the recursion subtracts an even integer from an odd one. In particular \(b_n\ne0\).
Each \(r_k\) is therefore nonconstant in \(P_0\), so it cannot be identically \(t\).
This proves the polynomial claim. The zero-set argument above shows that for each \(k\), the full-spectrum initial points with \(s_k=\lambda_2\) have volume zero. Their countable union still has volume zero, and only such a step can eliminate a component.
\end{proof}

\section{The effect of the initial point}\label{sec:prob}
Theorem~\ref{thm:main} reduces the study of initial points to the second case of the criterion. For a full-spectrum point in \(\mathcal N\), all three components remain present and all logarithmic variables are finite.
We first derive an upper bound on \(F\) outside the three fixed-point neighborhoods.
For BB2 the exact first line search gives a lower bound on \(F_0\) and excludes all three neighborhoods. For BB1 it allows two large, nearly equal components. We will estimate how often this occurs by restricting the initial error direction.

\subsection{Scale bounds and local coordinates}
\begin{lemma}[Exterior segment upper bound for fixed \(t\)]\label{lem:outside}
Fix \(t\). Let \(r=(s-\lambda_1)/D\). In the normalized state space, \((\boldsymbol w,r)\) consists of the weight vector and the normalized reciprocal step size.
Choose any open neighborhood for each of the three equal-amplitude fixed points. For full-spectrum initial points in \(\mathcal N\),
whenever the state is outside these three neighborhoods, \(F\) has an upper bound depending only on \(t\) and the chosen neighborhoods.
\end{lemma}
\begin{proof}
By Theorem~\ref{thm:main}, a full-spectrum initial point that is not root-superlinearly convergent satisfies the second case,
so every \(s_n\) is at a positive distance from the spectrum, and every step has finite logarithmic variables.
Within the given neighborhoods, take the small neighborhoods of Lemma~\ref{lem:neighborhood}, respectively.
By Lemmas~\ref{lem:scale-growth}, \ref{lem:gap-escape} and \ref{lem:two-filter},
once \(F\ge H_2\) outside the small neighborhoods, the derivation in the proof of Theorem~\ref{thm:main} gives \eqref{eq:rate}. Here \(H_2\) depends only on the choice of \(\D_P\) and the growth estimates in logarithmic coordinates.

Specifically, subtract \(\lambda_1\) from \(s\) and each \(\lambda_i\)
and divide by \(D\), making the affine spectral transformation \(\lambda_i' = (\lambda_i-\lambda_1)/D\), \(s' = (s-\lambda_1)/D\).
In the weight update \eqref{eq:map}, \((\lambda_i'-s')^2 = (\lambda_i-s)^2 / D^2\), so the factors of \(D^{-2}\) in the numerator and denominator cancel and the weight update is unchanged.
Among the logarithmic variables, \(D' = 1\), so \(p_i' = \log(1/|\lambda_i'-s'|) = \log(D/|\lambda_i-s|) = p_i\).
\(X_i\) is determined only by the weights and is also unchanged.
The updated \(s'\) is the weighted average of the normalized spectral points. Hence the proof in Sections~\ref{sec:state}--\ref{sec:real}
that rules out the two types of segments, as well as the choice of \(H_2\) in Lemma~\ref{lem:scale-growth},
can all be carried out uniformly on the normalized states for the given \(t\).
When inserting the two-step gradient estimate, the constants in \eqref{eq:two-filters} may depend on the original spectrum.
This only affects the constants in the gradient decrease estimate; the resulting upper bound on \(F\) still depends only on \(t\) and the normalized neighborhoods.
\end{proof}

\atopstep{Coordinates for the two adjacent pairs}
Let the normalized spectrum be \(0,t,1\), and the normalized reciprocal step size be \(r=(s-\lambda_1)/D\). We now use \eqref{eq:pair-coordinates} to analyze \eqref{eq:early-adj}.
For the higher two eigenvalues, make the transformation \(r\mapsto1-r\) and simultaneously transform the spectrum,
so that the selected adjacent pair is \(0,\ell\), with \(1\) as the remaining point.
Denote the three amplitudes in order by \(A',B',C'\), and write
\[
 \xi=\log(A'/B'),\quad y=(C')^2/(A'B'),\quad
 z=\tfrac12\log\frac{r}{\ell-r},\quad
 E(\xi,z)=(\xi^2+\xi z+2z^2)^{1/2}.
\]
Fix a sufficiently small absolute constant \(\sigma>0\). In these coordinates the neighborhood of the selected pair is
\begin{equation}\label{eq:adjacent-neighborhood}
 \D_\ell=\{0<r<\ell,\ E(\xi,z)<\sigma d_*,\ y<\sigma^2d_*^8\}.
\end{equation}
This is precisely \eqref{eq:early-adj} in the new ordering. Reflection negates both \(\xi\) and \(z\), and therefore leaves \(E\) and \(y\) unchanged.
If the second and third spectral points are selected, reflection sends them to \(1-t\) and \(0\), respectively, and \(A'\) corresponds to the original third spectral point.
We specialize \eqref{eq:pair-general} to \(0,\ell,1\). Divide the squares of the amplitudes by \(A'B'\), obtaining \(\ee^\xi,\ee^{-\xi},y\). Substituting them into \eqref{eq:normalized-map} gives
\begin{equation}\label{eq:adjacent-mean}
 r^+=\frac{\ell B'^2+C'^2}{A'^2+B'^2+C'^2}=\frac{\ell\ee^{-\xi}+y}{\ee^\xi+\ee^{-\xi}+y}.
\end{equation}
From \(z^+=\tfrac12\log(r^+/(\ell-r^+))\), first factor out \(\ell\ee^{-\xi}\) in the numerator,
then factor out \(\ell\ee^\xi\) in the denominator. When updating \(y\), cancel the common factor using the multipliers of the three amplitudes, obtaining
\begin{align}
 \xi^+&=\xi+2z,\qquad
 z^+=-\xi+\tfrac12\log\frac{1+y\ee^\xi/\ell}{1-(1/\ell-1)y\ee^{-\xi}},\nonumber\\
 y^+&=y K(z),\qquad K(z)=\frac{(1-r)^2}{r(\ell-r)},\qquad
 K(0)=\gamma=(2/\ell-1)^2 .                                   \label{eq:local}
\end{align}
Since \(\ell\ge d_*\), within the chosen neighborhood the denominator in the formula for \(z^+\) is positive, and
\(|z^++\xi|\le C y/d_*\). Continue to use \(J(\xi,z)=(\xi+2z,-\xi)\) from \eqref{eq:two-mode-map};
for \(\mathbf Z=(\xi,z)\), by \eqref{eq:two-mode-norm}, \(E(J\mathbf Z)=\sqrt2 E(\mathbf Z)\).

From \(r=\ell\ee^{2z}/(1+\ee^{2z})\), we have
\[
 K(z)=\ell^{-2}(\ee^{-z}+(1-\ell)\ee^z)^2,\quad
 (\log K)'(z)=2\frac{(1-\ell)\ee^z-\ee^{-z}}{(1-\ell)\ee^z+\ee^{-z}} .
\]
The absolute value of the derivative is at most \(2\), so \(|\log K(z)-\log\gamma|\le2|z|\).
Let \(a=1-\ell\ge d_*\); then \(\gamma=((1+a)/(1-a))^2\).
Because \((\log((1+a)/(1-a)))'=2/(1-a^2)\ge2\), we have \(\log\gamma\ge4d_*\).
From \(E^2=(\xi+z/2)^2+7z^2/4\) we get \(|z|\le E\), so when \(\sigma<1/2\),
\(\log K\ge3d_*\). Hence \(y^+\ge(1+d_*)y\).
A full-spectrum state has \(y>0\), so the number of steps it can remain in this neighborhood is necessarily finite.

\atopstep{A scale bound for varying relative gaps}
Fix an absolute \(\sigma<1/128\) small enough for Lemma~\ref{lem:prev}.
Appendix~\ref{app:tech} gives the following counterpart of Lemma~\ref{lem:outside}:
for either method, except for a set of initial directions of surface measure zero, every full-spectrum initial point in \(\mathcal N\) satisfies
\begin{equation}\label{eq:uniform-outside}
 F_n\le C_5 L^2\quad\text{whenever step \(n\) is outside both adjacent neighborhoods.}
\end{equation}
Indeed, Lemma~\ref{lem:prev} prevents reentry after exit.
Lemma~\ref{lem:finite} gives \(\sup_n F_n<\infty\) outside the exceptional set, without prescribing its size.
Lemma~\ref{lem:uniform} then gives the numerical bound \eqref{eq:uniform-outside} with an absolute constant \(C_5\).
These three lemmas use only the common recurrence and the initial weight formulas established in Sections~\ref{sec:main}--\ref{sec:mainproof}.
In particular the exceptional set is needed only for the estimate uniform in \(t\).

\subsection{BB2 with an exact first line search}
\begin{proof}[Proof of Theorem~\ref{thm:bbtwo}]
Suppose first that \(x_0\) is full-spectrum and belongs to \(\mathcal N\).
Let \(w_i=w_{0,i}\), \(a_i=(\lambda_i-\lambda_1)/D\), and \(r=r_0=(s_0-\lambda_1)/D\).
Throughout this proof \(r\) refers to the original ordering \(0,t,1\).
Since \(h_0=A^{1/2}g_0\), the first two reciprocal step sizes satisfy
\begin{equation}\label{eq:harmonic}
 \frac1{s_0}=\frac{h_0^\top A^{-1}h_0}{\norm{h_0}^2}=\sum_i\frac{w_i}{\lambda_i},
 \qquad s_1=\sum_i w_i\lambda_i .
\end{equation}
In particular \(w_1/\lambda_1\le 1/s_0\), giving
\(w_1\le [1+(\kappa-1)r]^{-1}\).
Since \(\max_i w_i\ge1/3\), we have
\(X_{0,1}=\tfrac12\log(\max_i w_i/w_1)\ge\tfrac12\log(1/(3w_1))\).
Adding \(p_{0,1}=\log(1/r)\) and using \(0<r<1\) yields
\begin{equation}\label{eq:bb2-large}
 F_0\ge X_{0,1}+p_{0,1}\ge\frac12\log\frac1{3w_1r^2}
 \ge\frac12\log\frac{\kappa-1}{3r}\ge\frac12\log\frac{\kappa-1}{3}.
\end{equation}

We next show why a large \(F_0\) cannot be accounted for by proximity to a fixed point.
Expanding the squares and using \eqref{eq:harmonic} gives
\[
 \sum_i w_i\frac{(\lambda_i-s_0)^2}{\lambda_i}
 =s_1-2s_0+s_0^2/s_0=s_1-s_0 .
\]
As \(D/\lambda_i\ge D/\lambda_3=1-1/\kappa\), for \(\kappa\ge2\) this implies
\begin{equation}\label{eq:bb2-variance}
 r_1-r=\sum_i w_i\frac D{\lambda_i}(a_i-r)^2
 \ge \tfrac12\sum_i w_i(a_i-r)^2 .
\end{equation}
Consider any pair \(a_i<a_j\), put \(\ell=a_j-a_i\), \(B=(a_i+a_j)/2\), and let \(f\) denote the remaining index.
Use \(\xi=\log(G_{0,i}/G_{0,j})\), \(y=G_{0,f}^2/(G_{0,i}G_{0,j})\) and
\(z=\tfrac12\log((r-a_i)/(a_j-r))\) for \(a_i<r<a_j\).
For each pair take the neighborhood defined by the bounds on \(E,y\) in \eqref{eq:adjacent-neighborhood}. For the upper pair, reflection changes both \(\xi,z\) to their negatives and leaves \(E,y\) unchanged. For the endpoint pair take \(\ell=1\).

Suppose the initial state is in one of these neighborhoods.
Completing the square in \(E^2\) gives \(|z|\le E\), \(|\xi|\le 2E\).
Solving for \(r\) and then taking the weighted mean restricted to the pair gives
\[
 r=B+\tfrac{\ell}{2}\tanh z,\qquad
 \frac{a_iw_i+a_jw_j}{w_i+w_j}=B-\tfrac{\ell}{2}\tanh\xi .
\]
Indeed \(w_i/w_j=\ee^{2\xi}\). The contribution of the remaining weight changes the restricted mean by at most \(w_f\), since all spectral points lie in \([0,1]\).
Moreover \(w_f=y\sqrt{w_iw_j}\le y/2\).
Using \(|\tanh v|\le |v|\), \(d_*\le\ell\le1\) and \eqref{eq:adjacent-neighborhood}, we find
\[
 |r_1-r|\le\tfrac{\ell}{2}(|z|+|\xi|)+y/2
 \le\tfrac32\sigma\ell d_*+\tfrac12\sigma^2d_*^8
 \le2\sigma\ell^2 .
\]
On the other hand \(|r-B|\le\ell\sigma d_*/2<\ell/4\), so both distances to the pair exceed \(\ell/4\).
As \(w_i+w_j=1-w_f>1/2\), \eqref{eq:bb2-variance} gives
\(r_1-r>\tfrac12\cdot\tfrac12(\ell/4)^2=\ell^2/64\), contrary to \(2\sigma<1/64\).

For fixed \(t\), Lemma~\ref{lem:outside} now bounds \(F_0\) by a constant depending only on \(t\) and the chosen neighborhoods. This contradicts \eqref{eq:bb2-large} for all sufficiently large \(\kappa\).
For varying \(t\), use \eqref{eq:uniform-outside} outside the exceptional set. Since \(\kappa-1\ge\kappa/2\) for \(\kappa\ge2\), the assumption
\(\log\kappa\ge(2C_5+4)L^2\) implies
\[
 F_0\ge\tfrac12(\log\kappa-\log6)
 \ge C_5L^2+2L^2-\tfrac12\log6>C_5L^2,
\]
where \(L\ge\log8\). This proves the stated assertion about surface measure.

It remains to include initial points with fewer than three active components.
At the minimizer there is nothing to prove, and with one active component the first step reaches it.
With two, the square identity above gives \(s_1>s_0\), because the two distinct active eigenvalues cannot both equal \(s_0\).
If \(E(\xi_0,z_0)=0\) for this pair, then \(z_0=0\) puts \(s_0\) at its midpoint and \(\xi_0=0\) puts \(s_1\) at the same midpoint.
Thus \(E(\xi_0,z_0)>0\), and the two-component argument in Section~\ref{sec:middle-hit} applies from step zero.
\end{proof}

\subsection{BB1 with random initial directions}
We now set \(\epsilon=0\). We first prove \eqref{eq:probability} for fixed \(t\).
Appendix~\ref{app:uniform-prob} uses \eqref{eq:uniform-outside} for the varying-gap bound \eqref{eq:uniform-prob}.
Appendix~\ref{app:cone} describes a region of initial points giving root-superlinear convergence.
In the standard orthonormal eigenbasis, let \(u,v,w\) be the absolute values of the three coordinates of \(e=x_0-x_*\).
Since \(g_0=Ae\), in this basis the three initial gradient components are obtained by multiplying the corresponding error components by the corresponding eigenvalues. Hence
\begin{equation}\label{eq:phys}
 \frac1{\lambda_3}(G_{0,1},G_{0,2},G_{0,3})=(\tau_\kappa u,b_\kappa v,w),
 \qquad \tau_\kappa=\kappa^{-1},\quad b_\kappa=t+(1-t)\tau_\kappa .
\end{equation}
Here \(\lambda_1/\lambda_3=\tau_\kappa\), \(\lambda_2/\lambda_3=t+(1-t)\tau_\kappa\).
Fix \(t\) and nonzero initial error coordinates; as \(\kappa\to\infty\), the first term on the right tends to zero, and the other two tend to \(tv,w\), respectively.
To avoid confusion, below \(u,v,w\) always denote the absolute values of the error coordinates. When \(w_i\) is written, it still denotes the gradient weight.

\atopstep{Why the last two coordinates are grouped together}
Return to \eqref{eq:phys}; the full-spectrum condition gives \(u,v,w>0\). Write
\[
 R_0=\sqrt{v^2+w^2},\qquad \theta=\arctan(w/v)\in(0,\pi/2),
\]
\[
 \ell=1-t,\quad \eta=\frac{1+t}{1-t},\quad \gamma=\eta^2,\quad \nu=\sqrt2.
\]
The ratios \(u/R_0\) and \(w/v=\tan\theta\) determine all three absolute error coordinates up to a common factor, since
\[
 (u,v,w)=R_0(u/R_0,\cos\theta,\sin\theta).
\]
In \eqref{eq:phys}, \(\max(b_\kappa v,w)\ge d_* R_0/\sqrt2\).
When \(u/(\kappa R_0)\) is small compared with \(d_*\), the first amplitude is small relative to this maximum, so \(F_0\) is large. For fixed \(t\), Lemma~\ref{lem:outside} then forces any initial state in \(\mathcal N_*\) into a fixed-point neighborhood.
Near \(P_{12}\) or \(P_{13}\) the first amplitude is comparable to the largest, leaving only \(P_{23}\).
There \(b_\kappa v\) and \(w\) are close. Exact equality means \(\theta=\arctan b_\kappa\).
We will bound the width of the allowed angular interval. The complementary case, where \(u/(\kappa R_0)\) is bounded below, will be estimated using the tail of \(u/R_0\).

For the analysis near \(P_{23}\) we reflect the higher two eigenvalues, so the selected adjacent pair is \(\{t,1\}\),
written as \(0,\ell\) in the reflected coordinates, whose right endpoint is exactly \(\ell=1-t\).

At this point \(\D_\ell\) corresponds to the largest and middle eigenvalues, \(\xi=\log(G_3/G_2)\),
\(y=G_1^2/(G_2G_3)\). By \eqref{eq:local}, \(y\) is multiplied approximately by \(\gamma\) at each step,
and \((\xi,z)\) is magnified by \(\nu\) at each step when the third component is neglected.
The exponent in Theorem~\ref{thm:prob} is exactly \(\alpha=2\log\nu/\log\gamma\).
\begin{lemma}[Angle restriction for a fixed relative spectral gap]\label{lem:angle}
Fix \(t\). There exists \(C_t\ge1\), depending only on \(t\), such that every full-spectrum initial point in \(\mathcal N\) satisfies the following restriction.
When \(0<\alpha\le2\),
\begin{equation}\label{eq:fixed-angle}
 R_0\le C_t\tau_\kappa u\qquad\text{or}\qquad
 |\theta-\arctan b_\kappa|\le C_t(\tau_\kappa u/R_0)^\alpha.
\end{equation}
When \(\alpha>2\), necessarily \(R_0\le C_t\tau_\kappa u\).
\end{lemma}
\begin{proof}
\atopstep{First determine when the initial state must be near \(P_{23}\)}
In this proof, for fixed \(t\) we may shrink \(\D_\ell\), i.e., replace \(\sigma\) in \eqref{eq:adjacent-neighborhood}
within this proof by \(0<\sigma_t\le\sigma\). The two adjacent equal-amplitude neighborhoods in the appendix still use the absolute constant \(\sigma\).
If \(R_0/(\tau_\kappa u)\) has an upper bound depending only on \(t\), the first conclusion already holds.
Below assume this ratio is sufficiently large. By \eqref{eq:phys},
\[
 \max(b_\kappa v,w)\ge d_*R_0/\sqrt2,\qquad
 F_0\ge X_{0,1}\ge\log\frac{d_*R_0}{\sqrt2\,\tau_\kappa u}.
\]
Take the neighborhood \(\D_\ell\) for \(P_{23}\), and take the small neighborhoods of the other two fixed points inside
the region \(G_1>\max(G_2,G_3)/2\). When the ratio is sufficiently large, the latter two neighborhoods are excluded,
and Lemma~\ref{lem:outside} rules out an initial state lying outside all three neighborhoods. Hence the initial state lies in \(\D_\ell\).
Here \(\ee^{\xi_0}=w/(b_\kappa v)\) lies between \(1/2\) and \(2\),
so both \(b_\kappa v\) and \(w\) are at least \(d_*R_0/(2\sqrt2)\). Hence
\begin{equation}\label{eq:initial-angle-estimates}
 y_0=\frac{\tau_\kappa^2u^2}{b_\kappa vw}\le C_{11}\left(\frac{\tau_\kappa u}{d_*R_0}\right)^2,\qquad
 |\theta-\arctan b_\kappa|\le|\xi_0|/2 .
\end{equation}
The last formula uses \(\theta=\arctan(b_\kappa\ee^{\xi_0})\), and the derivative of
\(\arctan(b_\kappa\ee^\xi)\) with respect to \(\xi\) is
\(b_\kappa\ee^\xi/(1+b_\kappa^2\ee^{2\xi})\le1/2\).

Let \(n\) denote the first time of leaving \(\D_\ell\).
By \eqref{eq:local}, at step \(n\) we still have
\begin{equation}\label{eq:exit-bounds}
 |\xi_n|+|z_n|\le C_{12}\sigma_t d_*,\qquad
 y_n\le C_{12}\sigma_t^2d_*^6 .
\end{equation}
Indeed, \(\xi_n=\xi_{n-1}+2z_{n-1}\), \(z_n=-\xi_{n-1}+O(y_{n-1}/d_*)\),
and \(K(z_{n-1})\le C d_*^{-2}\). The constants in these estimates are all absolute constants.
Taking \(\sigma\) sufficiently small gives
\[
 \frac{G_{n,1}^2}{\min(G_{n,2}^2,G_{n,3}^2)}
 =y_n\exp(|\xi_n|)\le C_{12}\sigma_t^2 d_*^6\exp(C_{12}\sigma_t d_*)<\tfrac14 ,
\]
so at step \(n\) the state is simultaneously outside the chosen neighborhoods of \(P_{12}\) and \(P_{13}\).
By the definition of \(n\), it has also left the neighborhood of \(P_{23}\). Hence by Lemma~\ref{lem:outside}, \(F_n\le C_t\). On the other hand
\[
 F_n\ge X_{n,1}-(X_{n,2}+X_{n,3})/2=-\tfrac12\log y_n,
 \qquad\text{hence}\quad y_n\ge\ee^{-2C_t}=:c_t>0 .
\]

\atopstep{Deduce the initial angle from the exit time}
The following local derivation retains the dependence on \(d_*\); Appendix~\ref{app:uniform-prob} will use the same estimate to handle varying spectral gaps.
Write \(\mathbf Z_j=(\xi_j,z_j)\), and let \(|\mathbf Z_j|=E(\xi_j,z_j)\), the \(E\)-norm used for two-dimensional vectors in this section. Since \(y_{j+1}\ge(1+d_*)y_j\),
\(\sum_{j<n}y_j\le y_n/d_*\). From the update formula for \(\mathbf Z_j\),
\(|\mathbf Z_j|\le\nu^{-1}|\mathbf Z_{j+1}|+C_{14}y_j/d_*\),
summing over \(j=0,\ldots,n-1\) gives
\[
 (1-\nu^{-1})\sum_{j<n}|\mathbf Z_j|\le\nu^{-1}|\mathbf Z_n|+C_{14}y_n/d_*^2\le C_{15}.
\]
From \(y^+=yK(z)\) in the local recursion \eqref{eq:local},
we obtain \(\log(y_j/y_0)=\sum_{r<j}\log K(z_r)\).
Subtracting \(j\log\gamma\) and using the derivative estimate after \eqref{eq:local} together with \(|z_r|\le|\mathbf Z_r|\), we obtain, for \(0\le j\le n\),
\[
 \left|\log\frac{y_j}{\gamma^j y_0}\right|
 \le \sum_{r<j}|\log K(z_r)-\log\gamma|
 \le 2\sum_{r<n}|z_r|\le\frac{2C_{15}}{1-\nu^{-1}} .
\]
Taking exponentials on both sides gives the first formula below. When we substitute the inequality for \(|\mathbf Z_j|\) successively starting from \(j=0\),
each error term involving \(y_j\) acquires an extra factor \(\nu^{-j}\), and the last term is \(\nu^{-n}|\mathbf Z_n|\). Hence
\begin{equation}
 y_j\asymp\gamma^j y_0\quad(0\le j\le n),\qquad
 |\mathbf Z_0|\le C_{17}\left(\nu^{-n}+d_*^{-1}\sum_{j<n}\nu^{-j}y_j\right).
 \label{eq:reverse}
\end{equation}
Here \(a\asymp b\) means that \(a/b\) has a positive lower bound and a finite upper bound.
Both bounds and \(C_{17}\) are absolute constants. For fixed \(t\), the lower bound \(y_n\ge c_t\) and the upper bound in \eqref{eq:exit-bounds} therefore imply \(\gamma^ny_0\asymp_t1\), where the comparison constants may depend on \(t\).
Later, when passing from \(E\) to an upper bound on \(|\xi|\), we use \(E^2=7\xi^2/8+2(z+\xi/4)^2\).
\atopstep{When \(\gamma>\nu\), compute the geometric series directly.}
If \(\gamma>\nu\) (i.e., \(\alpha<2\)), then
\[
 \sum_{j<n}\nu^{-j}y_j\le C_ty_0\sum_{j<n}(\gamma/\nu)^j
 \le C_t\nu^{-n},\qquad
 \nu^{-n}=(\gamma^{-n})^{\alpha/2}\le C_ty_0^{\alpha/2},
\]
so \(|\xi_0|\le C_ty_0^{\alpha/2}\); using the estimates for \(y_0\) and \(|\theta-\arctan b_\kappa|\)
in \eqref{eq:initial-angle-estimates} yields \eqref{eq:fixed-angle}.

This is because \(\sum_{j<n}(\gamma/\nu)^j\le(\gamma/\nu)^n/(\gamma/\nu-1)\),
and \(y_0\gamma^n\asymp y_n\) has both a positive lower bound and a finite upper bound.

\atopstep{When \(\gamma\le\nu\), first eliminate the linear term.}
When \(\gamma\le\nu\), using only \eqref{eq:reverse} would produce \(n\) terms of the same order when \(\gamma=\nu\).
Therefore we retain the linear term in \(y\) and eliminate its contribution by a change of variables. Expanding \eqref{eq:local} at the origin
using \(\log(1+x)=x+O(x^2)\), the two logarithms give the linear term in \(y\)
\(\frac12[1/\ell+(1/\ell-1)]y\). Writing \(\chi=1/\ell-1/2\), we obtain
\begin{equation}\label{eq:local-linear}
 \mathbf Z^+=J\mathbf Z+(0,\chi)^\top y+O_t(y|\mathbf Z|+y^2),\qquad
 y^+=\gamma y+O_t(y|\mathbf Z|).
\end{equation}
To eliminate the linear term, solve the equation \((\gamma I-J)a=(0,\chi)^\top\).
From \(J(\xi,z)=(\xi+2z,-\xi)\), the two rows are \((\gamma-1)a_1-2a_2=0\) and \(a_1+\gamma a_2=\chi\), hence
\(a=\chi(\gamma^2-\gamma+2)^{-1}(2,\gamma-1)^\top\).
Let \(\mathbf V_j=\mathbf Z_j-ay_j\). After substituting \(\mathbf Z=\mathbf V+ay\), the coefficient of \(y\) is
\(Ja+(0,\chi)^\top-\gamma a=0\). The remaining terms satisfy \(y|\mathbf Z|\le y|\mathbf V|+|a|y^2\), so
\(\mathbf V_{j+1}=J\mathbf V_j+O_t(y_j|\mathbf V_j|+y_j^2)\).
Because \(|J\mathbf V_j|=\nu |\mathbf V_j|\), the triangle inequality gives
\((\nu-C_ty_j)|\mathbf V_j|\le |\mathbf V_{j+1}|+C_ty_j^2\).
Here \(C_t\) comes only from the remainder bound of \eqref{eq:local-linear} in the fixed small neighborhood and can be determined before shrinking the neighborhood. Hence at the beginning of the proof we may choose \(\sigma_t\) sufficiently small so that \(C_ty_j\le\nu/2\) in the neighborhood.
Using \(1/(1-x)\le1+2x\) (\(0\le x\le1/2\)), we have
\((\nu-C_ty_j)^{-1}\le\nu^{-1}(1+C'_ty_j)\),
hence \(|\mathbf V_j|\le\nu^{-1}(1+C'_ty_j)|\mathbf V_{j+1}|+C'_ty_j^2\).
Set \(\Pi_j=\prod_{l<j}(1+C'_t y_l)\), with \(\Pi_0=1\).
Multiply the last inequality by \(\nu^{-j}\Pi_j\) and sum. The terms with indices \(1,\ldots,n-1\) cancel, giving
\[
 |\mathbf V_0|\le\nu^{-n}\Pi_n|\mathbf V_n|
     +C'_t\sum_{j<n}\nu^{-j}\Pi_j y_j^2 .
\]
Since \(\Pi_j\le\exp(C'_t\sum_{l<n}y_l)\le\exp(C'_t y_n/d_*)\), both the products and \(|\mathbf V_n|\le|\mathbf Z_n|+|a|y_n\) are bounded for fixed \(t\) by \eqref{eq:exit-bounds}. Hence
\begin{equation}\label{eq:quad}
 |\mathbf V_0|\le C_t\left(\nu^{-n}+\sum_{j<n}\nu^{-j}y_j^2\right).
\end{equation}
When \(\gamma=\nu\), \(\nu^{-n}\le C_ty_0\) and
\(\sum_{j<n}\nu^{-j}y_j^2\le C_ty_0\sum_{j<n}y_j\le C'_ty_0\),
so \(|\mathbf Z_0|\le C_ty_0\), yielding \eqref{eq:fixed-angle} for \(\alpha=2\).

Finally assume \(\gamma<\nu\). If there exists a sequence of full-spectrum initial points in \(\mathcal N\) such that \(\tau_\kappa u/R_0\to0\),
then \(y_0\to0\), and from \(\gamma^ny_0\asymp y_n\ge c_t\) we know \(n\to\infty\).
Divide \eqref{eq:quad} by \(y_0\); the first term is at most \(C_t(\gamma/\nu)^n\),
and the \(j\)-th term of the sum is at most \(C_t(\gamma/\nu)^jy_j\).
For each fixed \(j\), \(y_j\to0\) and \(y_j\) is uniformly bounded;
first control the tail by a geometric series, then let the finitely many leading terms tend to zero, obtaining \(\mathbf V_0=o(y_0)\), hence \(\mathbf Z_0=ay_0+o(y_0)\).
Here we use the BB1 initialization. The exact first line search gives \(s_0=s_1\) by \eqref{eq:bb}, hence \(z_0=z_1\) in the reflected coordinates. Therefore
the second coordinate of \eqref{eq:local-linear} gives
\(\xi_0+z_0=\chi y_0+O_t(y_0(|\mathbf Z_0|+y_0))\).
Substituting \(\mathbf Z_0=ay_0+o(y_0)\), dividing both sides by \(y_0>0\), and taking the limit gives \(a_1+a_2=\chi\), i.e., \(\chi=\chi(\gamma+1)/(\gamma^2-\gamma+2)\).
Since \(\chi=1/\ell-1/2>0\), cancelling \(\chi\) and rearranging gives \((\gamma-1)^2=0\), contradicting \(\gamma>1\).
Hence when \(\alpha>2\), all such initial points satisfy \(R_0\le C_t\tau_\kappa u\).
\end{proof}

\subsection{Computing the probability from the angle restriction}
\begin{proof}[Proof of \eqref{eq:probability} in Theorem~\ref{thm:prob}]
The directions with a zero coordinate lie on the union of three great circles, which has surface measure zero. After taking absolute values of all coordinates,
the original eight octants coincide by reflection, so we obtain a uniform direction on the first octant.
Let \(a=u/\norm e\), and parametrize by
\[
 \Phi(a,\theta)=(a,\sqrt{1-a^2}\cos\theta,\sqrt{1-a^2}\sin\theta),
 \quad 0<a<1,\quad0<\theta<\pi/2 .
\]
The two tangent vectors are
\[
 \Phi_a=\left(1,-\frac{a\cos\theta}{\sqrt{1-a^2}},-\frac{a\sin\theta}{\sqrt{1-a^2}}\right),
 \quad
 \Phi_\theta=(0,-\sqrt{1-a^2}\sin\theta,\sqrt{1-a^2}\cos\theta).
\]
They are orthogonal and the product of their lengths is \(1\), so the area element is \(\mathrm da\,\mathrm d\theta\).
The joint density on this rectangle is the constant \(2/\pi\), so \(a,\theta\) are independent and each is uniform.
Let
\begin{equation}\label{eq:Z}
 Z=\frac{u}{R_0}=\frac{a}{\sqrt{1-a^2}}.
\end{equation}
Solving for \(a=z/\sqrt{1+z^2}\), using the uniform distribution of \(a\), and differentiating its transformed distribution function gives
\[
 \Prob(Z>z)=1-\frac z{\sqrt{1+z^2}}\le\frac1{2z^2},\qquad
 f_Z(z)=(1+z^2)^{-3/2}.
\]
The tail bound comes from \(1-z/\sqrt{1+z^2}
=1/[\sqrt{1+z^2}(\sqrt{1+z^2}+z)]\).
Given \(Z=z\), the probability that \(\theta\) falls into an interval of half-width \(\omega\) is at most \(4\omega/\pi\).

Fix \(t\) and suppose \(0<\alpha\le2\). Take \(C_t\ge1\) in \eqref{eq:fixed-angle}.
If \(Z<\kappa/C_t\), then \(R_0>C_t\tau_\kappa u\), and exceptional directions can only lie in an interval centered at \(\arctan b_\kappa\)
with half-width at most \(C_t(Z/\kappa)^\alpha\).
For \(Z\ge\kappa/C_t\), bound the conditional failure probability by one. For \(Z<\kappa/C_t\), use the uniform density \(2/\pi\) of the angle. Splitting at this threshold gives
\[
 \begin{aligned}
 \Prob(\mathcal N)&=\Prob(\mathcal N_*)\\
 &\le\Prob(Z\ge\kappa/C_t)+
 \int_0^{\kappa/C_t}\frac{4C_t}{\pi}(z/\kappa)^\alpha f_Z(z)\,\mathrm dz\\
 &\le \frac{C_t^2}{2\kappa^2}+
 \frac{4C_t}{\pi\kappa^\alpha}\int_0^\kappa\frac{z^\alpha}{(1+z^2)^{3/2}}\,\mathrm dz .
 \end{aligned}
\]
The last step uses \(C_t\ge1\) and the tail bound above.
On \([0,1]\) the integrand is at most \(1\). On \([1,\kappa]\) the denominator is at least \(z^3\), so the second part of the integral is bounded by
\[
 \int_1^\kappa z^{\alpha-3}\,\mathrm dz=
 \begin{cases}
 (1-\kappa^{\alpha-2})/(2-\alpha)\le1/(2-\alpha),&0<\alpha<2,\\
 \log\kappa,&\alpha=2 .
 \end{cases}
\]
For \(0<\alpha<2\), also \(\kappa^{-2}\le\kappa^{-\alpha}\). For \(\alpha>2\), Lemma~\ref{lem:angle} requires \(Z\ge\kappa/C_t\), so the tail estimate alone gives \(\Prob(\mathcal N)\le C_t^2/(2\kappa^2)\).
Enlarging the constant depending on \(t\) gives all three cases of \eqref{eq:probability}.
\end{proof}

\section*{Funding}
This work was supported by the National Key R\&D Program of China (grant 2022YFA1003800), the National Natural Science Foundation of China (grant 12671364), and the Natural Science Foundation of Tianjin (grant 25JCJQJC00300).

\appendix
\numberwithin{lemma}{section}
\renewcommand{\theHlemma}{\theHsection.\arabic{lemma}}

\section{Fixed-point neighborhoods and construction of limit sequences}\label{app:state-details}

\subsection{Fixed-point neighborhoods}\label{app:fixed-point}
\begin{proof}[Proof of Lemma~\ref{lem:neighborhood}]
We first prove that a state that reaches the fixed point in one step must already be that fixed point. Take any pair \(a<b'\) in the spectrum, including the pair of endpoints, and continue to denote the third eigenvalue by \(\lambda_f\).
Suppose \(\mathcal{T}(w,s) = P\), i.e., \(T_s w = (1/2, 1/2, 0)\) and \(\mu(w) = B\).
The third component is zero after the update. We consider two cases.
\begin{enumerate}
  \item If \(w_f = 0\), then \(w_a + w_{b'} = 1\). From \(\mu(w) = B\) we obtain
  \[
  w_a a + (1-w_a)b' = \frac{a+b'}{2} \implies w_a = w_{b'} = \frac12.
  \]
  Equality of the two main components after the update gives \((a-s)^2 = (b'-s)^2\). Solving gives \(s=B\), so \((w,s)=P\).

  \item If \(w_f > 0\), then necessarily \(s = \lambda_f\) in order that the third component be zero after the update.
  From the equality of the two main components after the update, we obtain \(w_a (a-\lambda_f)^2 = w_{b'} (b'-\lambda_f)^2\), i.e.,
  \[
  \frac{w_a}{w_{b'}} = \frac{(b'-\lambda_f)^2}{(a-\lambda_f)^2}.
  \]
  If \(\lambda_f > B\), then \(|b'-\lambda_f| < |a-\lambda_f|\), so the right-hand side is less than 1, i.e., \(w_a < w_{b'}\).
  The weighted average of the two selected eigenvalues is biased toward \(b'\) and is therefore greater than the midpoint \(B\). Including the eigenvalue \(\lambda_f>B\) with positive weight then gives
  \(\mu(w)>B\), contradicting \(\mu(w)=B\).
  If \(\lambda_f < B\), the same argument gives \(\mu(w) < B\), a contradiction. The alternative \(\lambda_f=B\) would require \(f=2\) and equally spaced eigenvalues, excluded by \eqref{eq:spectrum}. Hence this case is impossible.
\end{enumerate}
In summary, we obtain \(\mathcal{T}(Y)=P \implies Y=P\).

Near \(P\), introduce local coordinates
\[
\xi=\tfrac12\log(w_a/w_{b'}),\qquad
z=\tfrac12\log\frac{s-a}{b'-s},\qquad y=w_f/\sqrt{w_a w_{b'}},\qquad
E(\xi,z)=(\xi^2+\xi z+2z^2)^{1/2}.
\]
All three coordinates are zero at the fixed point. Here \(\xi=0\) corresponds to equal amplitudes of the two main components, \(z=0\) corresponds to the reciprocal step size taking the midpoint, and \(y=0\) corresponds to the third component being zero.

First consider the two-component case \(y=0\). From the weight update \eqref{eq:map} we obtain
\[
\frac{w_a^+}{w_{b'}^+} = \frac{w_a}{w_{b'}} \cdot \frac{(s-a)^2}{(b'-s)^2},
\]
Taking logarithms on both sides and dividing by \(2\) gives \(\xi^+ = \xi + 2z\).
The reciprocal step size at the next step is the Rayleigh quotient, satisfying
\[
\frac{s^+ - a}{b' - s^+} = \frac{w_{b'}}{w_a} = e^{-2\xi},
\]
Taking logarithms on both sides and dividing by \(2\) gives \(z^+ = -\xi\).
Hence the linear update is
\begin{equation}\label{eq:two-mode-map}
 (\xi^+,z^+)=J(\xi,z),\qquad J(\xi,z)=(\xi+2z,-\xi).
\end{equation}
Substituting \((\xi+2z,-\xi)\) into the quadratic form gives
\[
\begin{aligned}
E(\xi^+,z^+)^2 &= (\xi+2z)^2 + (\xi+2z)(-\xi) + 2(-\xi)^2 \\
&= 2\xi^2 + 2\xi z + 4z^2 = 2\,E(\xi,z)^2,
\end{aligned}
\]
i.e.,
\begin{equation}\label{eq:two-mode-norm}
 E(J(\xi,z))=\sqrt2\,E(\xi,z).
\end{equation}
Since \(E^2=(\xi+z/2)^2+7z^2/4=7\xi^2/8+2(z+\xi/4)^2\),
\(E\) is a norm on the plane.

When \(y\ne0\), the Rayleigh quotient gives
\[
\frac{\mu-a}{b'-\mu}
 =\frac{(b'-a)\ee^{-\xi}+(\lambda_f-a)y}{(b'-a)\ee^\xi+(b'-\lambda_f)y}.
\]
Let \(\ell_0=b'-a\). Factoring \(\ell_0\ee^{-\xi}\) from the numerator and \(\ell_0\ee^\xi\) from the denominator gives
\[
 z^++\xi=\tfrac12\log(1+(\lambda_f-a)y\ee^\xi/\ell_0)
          -\tfrac12\log(1+(b'-\lambda_f)y\ee^{-\xi}/\ell_0).
\]
In a fixed small open neighborhood \(U_P\) of \(P\), the absolute values of the increments in the two logarithms are both less than \(1/2\).
In this range, by the mean value theorem \(|\log(1+v)|\le2|v|\), so \(|z^++\xi|\le C y\).
Also, \(\xi^+=\xi+2z\) from \eqref{eq:map} is not affected by the third component.
Using \eqref{eq:two-mode-norm} and the triangle inequality for the norm gives
\begin{equation}\label{eq:neighbor-norm}
 E(\xi^+,z^+)\ge\sqrt2\,E(\xi,z)-Ky.
\end{equation}

We next relate the magnitude of the total scale \(F\) to that of \(y\).
Shrink \(U_P\) so that \(1/4<w_a,w_{b'}<3/4\) and the distances from the reciprocal step size to the three spectral points have a positive lower bound.
Hence for finite states in the neighborhood, the depths of the two main components satisfy \(X_a,X_{b'}=O(1)\),
so \(\sum p_i = O(1)\). The logarithmic depth of the third component is
\[
X_f = \frac12 \log\frac{\max_j w_j}{w_f} = -\frac12 \log w_f + O(1).
\]
Since \(y = w_f / \sqrt{w_a w_{b'}}\) and \(\sqrt{w_a w_{b'}}\) has a positive lower bound in the neighborhood, we have \(w_f\asymp y\). Thus \eqref{eq:scale} gives
\begin{equation}\label{eq:neighbor-scale}
 F=X_a+X_{b'}+X_f+\sum_i p_i=-\frac12\log y+O(1).
\end{equation}
That is, the total scale is dominated by the third component; the larger \(F\), the smaller \(y\).

Take \(\D_P=\{E<\varepsilon,\ y<\varepsilon\}\), where the local coordinates are taken in \(w_aw_{b'}>0,\ a<s<b'\).
As \(\varepsilon\) tends to zero, \(\xi,z,y\) all tend to zero, so this neighborhood shrinks to \(P\).
We want to prove that when it is sufficiently small, every state that enters it in one step already lies in \(U_P\).
If the conclusion fails, we can take \(Y_j=(w^{(j)},s^{(j)})\notin U_P\) such that \(\T(Y_j)\to P\).
A sequence in a closed bounded set has a convergent subsequence, so along a subsequence \(Y_j\to Y=(w,s)\notin U_P\).
By continuity of the second coordinate of the map, we first obtain \(\mu(w)=B\).
Since \(B\notin\Lambda\), \(w\) has at least two positive components, so \(\sum_iw_i(\lambda_i-s)^2>0\).
Then the first coordinate is also continuous, so \(\T(Y)=P\). By the conclusion at the beginning of this proof, \(Y=P\), a contradiction.
Hence if \(\T(Y)\in\D_P\), then \(Y\in U_P\). In \(U_P\), by \eqref{eq:neighbor-scale}, \(F(Y)\ge H_{\rm nb}\) implies \(y\le K'e^{-2H_{\rm nb}}\).
Take \(H_{\rm nb}\) sufficiently large so that \(K'\mathrm e^{-2H_{\rm nb}}<\varepsilon\) and
\[
KK'e^{-2H_{\rm nb}}<(\sqrt2-1)\varepsilon,
\]
then by \eqref{eq:neighbor-norm} and \(E(\xi^+,z^+)<\varepsilon\) we obtain
\[
 E\le\frac{\varepsilon+KK'e^{-2H_{\rm nb}}}{\sqrt2}<\varepsilon.
\]
Hence \(Y\in\D_P\). Choose pairwise disjoint neighborhoods in this way for the three fixed points, and then take the largest threshold. Since \(\varepsilon\) can be made arbitrarily small,
these neighborhoods can also be taken inside any prescribed arbitrarily small neighborhoods.
\end{proof}

\subsection{Extraction of the two types of counterexample segments}\label{app:segment-details}
Below we explain how the two types of sequences in Section~\ref{sec:segments} are obtained from counterexamples.

\atopstep{How Type I arises}
First suppose that an exterior segment contains a step \(N\) at which \(F_N\) is much smaller than the maximum attained up to that step.
Choose \(j\in\{0,\ldots,N\}\) at which \(F\) attains its maximum, and then take steps \(j\) through \(N\).
For example, if the maximum \(100\) up to step \(12\) occurs at step \(5\), while \(F_{12}=4\),
take steps \(5\) through \(12\). The starting point of the new segment is the original step \(5\),
the \(F\) at the starting point and the maximum of the segment are both \(100\), the endpoint value is \(4\), and the ratio of the endpoint value to the maximum is \(4/100\).
One segment can give only one ratio. If for each \(m\) we can choose such a segment
with maximum \(R_m\ge m\) and ratio of endpoint value to maximum at most \(1/m\),
we obtain a Type I sequence. The starting value is then \(R_m\), so we may take \(\varepsilon=1\).

\atopstep{How Type II arises}
When choosing the segment for the \(m\)-th time, denote the given threshold by \(r_m\ge2\), and let \(r_m\to\infty\).
Suppose we can find a segment with \(F\ge r_m\) at the starting point, and such that during the next \(T_m=\lceil m\log r_m\rceil\) updates,
we always have \(F\le2r_m\). Here the precise meaning of ``a long time'' is that the number of steps is at least \(m\log r_m\).
In this segment, the actual maximum satisfies
\[
 r_m\le F_0^{(m)}\le R_m\le2r_m .
\]
Hence \(R_m\to\infty\), and \(F_0^{(m)}\ge r_m\ge R_m/2\), so we may take \(\varepsilon=1/2\).
Also, since \(r_m\ge2\), we have \(\log R_m\le\log(2r_m)\le2\log r_m\), hence
\[
 \frac{T_m}{\log R_m}\ge\frac{m\log r_m}{\log(2r_m)}\ge\frac m2\longrightarrow\infty .
\]
This gives a Type II sequence.

The common lower bound \(F_0^{(m)}\ge\varepsilon R_m\) applies only at the starting point in both types.
By the definition of \(R_m\), every step in the segment satisfies \(F_n^{(m)}\le R_m\).
The lower bounds for intermediate steps are derived from the recursion in Lemma~\ref{lem:slow} of the main text. The contradiction argument in the main text selects a sequence of segments satisfying one of the two types.

\atopstep{How large are the first \(k\) steps from the starting point of the segment?}
Now we know that for every fixed \(k\), the first \(k\) steps eventually exist. For \(0\le j\le k\) we simultaneously have
\[
 \frac{F_j^{(m)}}{R_m}\ge 2^{-k}\varepsilon-\frac{2C_\Lambda}{R_m}
 \ge 2^{-k-1}\varepsilon
 \qquad\bigl(R_m\ge 2^{k+2}C_\Lambda/\varepsilon\bigr).
\]
For example, when \(k=3\), the first four states all have the lower bound \(\varepsilon R_m/16\).
The lower bound here applies to the first \(k\) steps of the segment; the coefficient \(2^{-k-1}\varepsilon\) changes with \(k\).

\subsection{Diagonal subsequences and nonzero limits}\label{sec:diagonal}
Below, \(n_m\) denotes the chosen step index in each segment. In the first limit in the main text we use \(n_m=u_m\), and in the second we use \(n_m=\ell_m\).
Suppose that in the \(m\)-th segment we choose step \(n_m\), and \(T_m-n_m\to\infty\).
Take a convergent subsequence of the vectors \(q_{m,n_m}\) in \([0,1]^6\), denote its limit by \(q_0\), and still use \(m\) for the segment index.
Given an integer \(h\ge0\), after omitting finitely many segments, step \(n_m+h\) always exists.

To retain the connection between two adjacent steps, we need the vectors corresponding to all \(h\) to converge along the same subsequence of segments.
First omit segments without step \(n_m+1\), then take a subsequence so that \(q_{m,n_m+1}\) converges.
In the second round, from the segments retained in the first round, omit those without step \(n_m+2\), then take a subsequence so that \(q_{m,n_m+2}\) also converges.
Because the segments retained in the second round are all selected from the first round, \(q_{m,n_m+1}\) still converges.
After doing this for \(j\) rounds, the vectors corresponding to \(h=1,\ldots,j\) all converge along the subsequence of the \(j\)-th round.
Next, choose one segment from each round's retained subsequence to form the final subsequence.
Choose an index \(\ell_1\) from the first round, an index \(\ell_2>\ell_1\) from the second round, and successively choose
\(\ell_j>\ell_{j-1}\) from the \(j\)-th round. Each retained subsequence has infinitely many segments, so the indices can be chosen arbitrarily large.
Requiring the indices to increase ensures that the finally chosen segments are arranged in their original order, forming a subsequence.
For any fixed \(h\), the subsequences retained after the \(h\)-th round are subsequences of the \(h\)-th round subsequence.
Hence, looking only at \(j\ge h\), the segments corresponding to indices \(\ell_j\) all lie in the subsequence retained in the \(h\)-th round,
and appear in increasing order of index. Therefore \(q_{\ell_j,n_{\ell_j}+h}\) converges as \(j\to\infty\).
This is the diagonal subsequence method.

Let \(q_h=\lim_{j\to\infty}q_{\ell_j,n_{\ell_j}+h}\). This choice only requires that the remaining steps in each segment tend to infinity,
so it can also be used after reselecting positions in Section~\ref{sec:reselect}. If \(S(q_0)>0\), then by \eqref{eq:slow} we also obtain
\[
 S(q_h)=\lim_{j\to\infty}\frac{F_{n_{\ell_j}+h}^{(\ell_j)}}{R_{\ell_j}}
 \ge 2^{-h}\lim_{j\to\infty}\frac{F_{n_{\ell_j}}^{(\ell_j)}}{R_{\ell_j}}
 =2^{-h}S(q_0)>0 .
\]
Hence every resulting limit state is nonzero.

\subsection{Update of adjacent limit states}\label{app:limit-rule}\label{sec:limit-update}
Below we continue to use the notation \(q_h=(X,p)\), \(q_{h+1}=(X^+,p^+)\) of Section~\ref{sec:pick},
as well as the pre-normalization quantities \(\widetilde X,\widetilde p,\widetilde U\).

\atopstep{Ordering and taking limits}
We need to relate the second-smallest unnormalized depth \(\widetilde U\) to the second-smallest limit depth \(U\).
If two triples \(a,b\) satisfy \(\max_i|a_i-b_i|\le\eta\), then
for each \(i\), \(b_i-\eta\le a_i\le b_i+\eta\). Taking the minimum on both sides gives
\begin{equation}\label{eq:min-cont}
 \min_i b_i-\eta\le \min_i a_i\le \min_i b_i+\eta .
\end{equation}
Hence when the three coordinates converge individually, their minimum also converges to the minimum of the limit coordinates. The same holds for the maximum.
The second smallest of three numbers equals the sum of the three minus the minimum and the maximum; this formula also holds in case of ties.
Hence the second smallest value can also be taken to the limit in this way. Taking \(a=\widetilde X/R_m\), \(b=X\), we obtain
\(\widetilde U/R_m\to U\).

\begin{proof}[Proof of Lemma~\ref{lem:limit}]
By the first step in the proof of Lemma~\ref{lem:slow}, at most one \(\widetilde p_i\) exceeds \(K_0\).
Since \(K_0/R_m\to0\), the limit cannot have two positive step terms.
Since \(R_m>0\), we can move the division in the first formula of \eqref{eq:logs} inside the minimum, obtaining
\[
 \frac{\widetilde X_i^+}{R_m}
 =\frac{\widetilde X_i}{R_m}+\frac{\widetilde p_i}{R_m}
 -\min_j\left(\frac{\widetilde X_j}{R_m}+\frac{\widetilde p_j}{R_m}\right).
\]
The three numbers inside the parentheses tend respectively to \(X_j+p_j\); using \eqref{eq:min-cont} to take the limit, the last term tends to
\(\min_j(X_j+p_j)\). Taking the limits of the other terms coordinatewise gives the formula for \(X^+\).

\atopstep{First case, \(U>0\).}
Then the unique zero depth is \(X_i\). For sufficiently large \(m\), the component with label \(i\) is also the largest in the actual state,
and \(\widetilde U/R_m\to U>0\), hence \(\widetilde U\to\infty\).
By \eqref{eq:ray-depth}, \(|\mu-\lambda_i|\le2D\ee^{-2\widetilde U}<d_\Lambda/2\) eventually holds.
Hence for \(j\ne i\), \(|\mu-\lambda_j|\ge d_\Lambda/2\),
i.e., \(\widetilde p_j^+\le K_0\), so \(p_j^+=0\). Also
\(\widetilde p_i^+\ge2\widetilde U-\log2\), hence \(p_i^+\ge2U\).

If \(i=1\) or \(3\), the two terms in the numerator of \eqref{eq:ray-depth} have the same sign,
and at least one term has absolute value at least \(d_\Lambda\ee^{-2\widetilde U}\). The denominator is at most \(3\), so
\[
 \tfrac13 d_\Lambda\ee^{-2\widetilde U}\le|\mu-\lambda_i|
 \le 2D\ee^{-2\widetilde U}.
\]
Taking logarithms and dividing by \(R_m\) gives \(p_i^+=2U\), so in these two cases we take \(H=0\).

If \(i=2\), we already have \(p_1^+=p_3^+=0\) and \(p_2^+\ge2U\).
Hence we can write the already obtained limit coordinate \(p_2^+\) as \(2U+H\), where
\(H=p_2^+-2U\ge0\). Next we must explain when \(H\) must equal zero.
Taking \(i=2\) in \eqref{eq:ray-depth} gives
\[
 \mu-\lambda_2=
 \frac{-(\lambda_2-\lambda_1)\ee^{-2\widetilde X_1}
       +(\lambda_3-\lambda_2)\ee^{-2\widetilde X_3}}
      {\sum_j\ee^{-2\widetilde X_j}} .
\]
Denote the absolute values of the two numerator terms by \(A_m=(\lambda_2-\lambda_1)\ee^{-2\widetilde X_1}\) and
\(B_m=(\lambda_3-\lambda_2)\ee^{-2\widetilde X_3}\), so the numerator is \(-A_m+B_m\).
If \(X_1<X_3\), then \((\widetilde X_3-\widetilde X_1)/R_m\to X_3-X_1>0\),
so \(\widetilde X_3-\widetilde X_1\to\infty\), hence
\[
 \frac{B_m}{A_m}
 =\frac{\lambda_3-\lambda_2}{\lambda_2-\lambda_1}
   \exp[-2(\widetilde X_3-\widetilde X_1)]\longrightarrow0 .
\]
For sufficiently large \(m\), \(B_m\le A_m/2\), so after subtracting the two terms at least \(A_m/2\) remains, i.e.,
\(|-A_m+B_m|=A_m-B_m\ge A_m/2\).
At this point \(\widetilde X_1=\widetilde U\), and \(\lambda_2-\lambda_1\ge d_\Lambda\).
The denominator is at most \(3\), so
\[
 |\mu-\lambda_2|\ge\frac{A_m}{6}\ge\frac{d_\Lambda}{6}\ee^{-2\widetilde U}.
\]
This gives \(\widetilde p_2^+\le2\widetilde U+\log(6D/d_\Lambda)\).
Dividing by \(R_m\) and taking the limit gives \(p_2^+\le2U\). Together with the already obtained \(p_2^+\ge2U\),
we know \(p_2^+=2U\), so \(H=0\).
If \(X_3<X_1\), similarly \(A_m\le B_m/2\), and from \(\widetilde X_3=\widetilde U\) we obtain the same conclusion.
Hence \(H>0\) is possible only when \(X_1=X_3\).

\atopstep{Second case, \(U=0\).}
At least two depths are zero. For an endpoint \(i=1,3\), we can always find \(j\ne i\) with \(X_j=0\).
The identity in \eqref{eq:ray-depth} holds for any spectral point \(\lambda_i\), and the denominator is still in \([1,3]\).
For an endpoint, the two numerator terms have the same sign, so \(|\mu-\lambda_i|\ge(d_\Lambda/3)\ee^{-2\widetilde X_j}\),
hence \(0\le p_i^+\le2X_j=0\).
If \(X_1\ne X_3\), the smaller depth must be zero. Denote that endpoint by \(j\).
The ratio estimate just obtained still gives \(|\mu-\lambda_2|\ge(d_\Lambda/6)\ee^{-2\widetilde X_j}\).
Hence \(0\le p_2^+\le2X_j=0\), and we take \(H=0\).
If \(X_1=X_3\), simply set \(H=p_2^+\ge0\).
\end{proof}

Above, \(R_m\) is a positive number tending to infinity, and the proof uses only convergence of the two adjacent normalized vectors along the same subsequence.
Hence the conclusion holds no matter from which position of a segment we start, as long as these two steps exist and have such limits.
\atopstep{When the spectrum varies with the segment}
Appendix~\ref{app:uniform} also needs the case \(L=\log(4/d_*)=o(R_m)\), allowing \(d_*\) to vary with \(m\).
In this case Lemma~\ref{lem:limit} still holds. The proof above only needs to check three points.
First, \(K_0=\log(2/d_*)\) and \(\log(6D/d_\Lambda)=\log(6/d_*)\) divided by \(R_m\) both tend to zero.
Second, if \(U>0\), then \(2\widetilde U>L\) eventually holds, and still
\(2D\ee^{-2\widetilde U}<d_\Lambda/2\).
Finally, if \(X_3-X_1=a>0\), then \(2(\widetilde X_3-\widetilde X_1)\ge aR_m\) eventually holds, hence
\[
 B_m/A_m\le d_*^{-1}\ee^{-aR_m}=\tfrac14\exp(L-aR_m)\to0.
\]
If \(X_1>X_3\), similarly \(A_m/B_m\to0\). Hence when subtracting the two terms we can still use the lower bound of half the larger term.

\section{Switches of limit states and comparison of depth sums}\label{app:table}

\subsection{Second-order recursion for the two main components}\label{app:pair-recurrence}
\begin{proof}[Proof of Lemma~\ref{lem:rec}]
By the depth update formula \eqref{eq:limit-X} of Lemma~\ref{lem:limit}, when subtracting two coordinates the common minimum cancels, hence
\begin{equation}\label{eq:pair-difference}
 \xi_{j+1}=\xi_j+p_{j,J}-p_{j,I}.
\end{equation}
At step \(0\), \eqref{eq:switch-start} gives \(p_{0,I}=2\zeta,\ p_{0,J}=0\), so
\(\xi_1=\xi_0-2\zeta\). With \(\xi_{-1}=\zeta\), \eqref{eq:rec} also holds at \(j=0\).
For \(j\ge1\), use \eqref{eq:limit-rule} and \eqref{eq:limit-tie} of Lemma~\ref{lem:limit}
to determine the \(p\) at step \(j\) from the depths at step \(j-1\).
\begin{itemize}
\item If \(\xi_{j-1}>0\), then \(I\) is largest, \(J\) is second, and \(C\) is strictly smallest.
The three depths are distinct, so \(H=0\), \(p_{j,I}=2\xi_{j-1}\), \(p_{j,J}=0\).
\item If \(\xi_{j-1}<0\), similarly \(p_{j,J}=2|\xi_{j-1}|\), \(p_{j,I}=0\).
\item If \(\xi_{j-1}=0\), the two main components are tied. For \(H>0\), we must have \(X_1=X_3\).
This condition holds only when the two endpoints are tied and \(C\) corresponds to the middle spectral point; then \(H\) is added only to \(C\).
Hence \(p_{j,I}=p_{j,J}=0\).
\end{itemize}
Combining the three cases gives
\begin{equation}\label{eq:pair-step-sum}
 p_{j,J}-p_{j,I}=-2\xi_{j-1},\qquad
 p_{j,I}+p_{j,J}=2|\xi_{j-1}|.
\end{equation}
Note that for \(j\ge1\), these two formulas require only that \(C\) at step \(j-1\) be strictly smallest, and do not use the condition that step \(0\) is a comparison starting point.
When \(j=0\), \eqref{eq:switch-start} and \(\xi_{-1}=\zeta\) also give these two formulas.
Substituting the first formula into \eqref{eq:pair-difference} yields the linear recursion \eqref{eq:rec}.

To derive the quadratic-form identity \eqref{eq:rec-energy}, it suffices to substitute
\(\xi_{j+1}=\xi_j-2\xi_{j-1}\) from \eqref{eq:rec} into the left-hand side and expand. The calculation is as follows:
\[
\begin{aligned}
\xi_{j+1}^2 - \xi_{j+1}\xi_j + 2\xi_j^2
&= (\xi_j - 2\xi_{j-1})^2 - (\xi_j - 2\xi_{j-1})\xi_j + 2\xi_j^2 \\
&= 2\xi_j^2 - 2\xi_j\xi_{j-1} + 4\xi_{j-1}^2 \\
&= 2\left(\xi_j^2 - \xi_j\xi_{j-1} + 2\xi_{j-1}^2\right).
\end{aligned}
\]
That is, the quadratic form doubles at each step.

The quadratic form can be written as
\begin{equation}\label{eq:pair-square}
 u^2-uv+2v^2=(u-v/2)^2+\tfrac74v^2 .
\end{equation}
At the starting point \(\xi_0>0\), so \eqref{eq:pair-square} with \(u=\xi_0,\ v=\xi_{-1}\) gives a positive initial value.
If no switch ever occurs, then by \eqref{eq:rec-energy} this positive number is multiplied by \(2\) at each step, hence tends to infinity.
But from \(\xi_j=X_{j,J}-X_{j,I}\), as long as \(X\) is bounded, all \(|\xi_j|\) have a uniform upper bound,
and substituting into the quadratic form gives a uniform upper bound. This proves that a switch must occur within finitely many steps.
\end{proof}

\subsection{The third component enters the top two for the first time}\label{sec:switch}

In a bounded limit sequence, take a starting point with \(V>0\) as defined in Section~\ref{sec:switch-origin},
and number it step \(0\) according to the convention of Lemma~\ref{lem:rec}. By that lemma, \(C\) enters the top two at some update.
Continue to use the depth sum \(W=\sum_i X_i\) from \eqref{eq:scale}. With subscripts, write \(W_r=\sum_iX_{r,i}=2U_r+V_r\).
Below \(U,V\) are taken at step \(0\), so \(W_0=2U+V\).

\begin{lemma}[Depth gap at the first switch]\label{lem:first-switch}
Continue to use the notation of Lemma~\ref{lem:rec}, and suppose the first switch occurs at update \(k\to k+1\).
Let \(i_+\) and \(i_-\) be the labels of the larger and smaller of the two main components at step \(k\).
If the two main components are tied, temporarily choose an order of the labels. Let
\begin{equation}\label{eq:first-switch-data}
 a=|\xi_k|,\qquad b=|\xi_{k-1}|,\qquad
 (X_{k,i_+},X_{k,i_-},X_{k,C})=(0,a,a+d),\quad d>0.
\end{equation}
Let
\[
 S=\sum_{j=-1}^{k-2}|\xi_j|,\qquad H_C=\sum_{r=0}^{k-1}p_{r,C},\qquad W_0=\sum_iX_{0,i},
\]
where an empty sum is zero. Then \(b>0\), and
\begin{equation}\label{eq:widehat}
 \widehat W:=W_0+H_C=\tfrac32 U+S+\tfrac a2+d .
\end{equation}
Write \(\mathbf X_k+\mathbf p_k\) in the label order of \eqref{eq:first-switch-data}. The switch satisfies the condition in the corresponding row of Table~\ref{tab:switch}.

\begin{center}
\refstepcounter{table}\label{tab:switch}
\tablename~\thetable\quad Two cases of the first switch\par\smallskip
\begin{tabular}{@{}ccccc@{}}
\toprule
\(\mathbf p_k\) & \(\xi_k\xi_{k-1}\) (for \(a>0\)) & \(\mathbf X_k+\mathbf p_k\) & Range of \(d\) & \(Q\)\\
\midrule
\(2be_{i_+}\) & \(>0\) & \((2b,a,a+d)\) & \(0<d\le 2b-a\) & \(2b+a+d\)\\
\(2be_{i_-}\) & \(<0\) & \((0,a+2b,a+d)\) & \(0<d\le 2b\) & \(2b+2a+d\)\\
\bottomrule
\end{tabular}
\end{center}
If \(a=0\), both rows have \(0<d\le2b\) and \(Q=2b+d\).
\end{lemma}

\begin{proof}
\atopstep{Computing \(d\) from the average depth of the two main components}
Let \(Y_r=X_{r,C}-(X_{r,I}+X_{r,J})/2\), the same depth gap as in \eqref{eq:real-pair}.
In \eqref{eq:limit-X}, the subtracted common minimum cancels in this difference. By \eqref{eq:pair-step-sum},
\[
 Y_{r+1}-Y_r=p_{r,C}-\tfrac12(p_{r,I}+p_{r,J})=p_{r,C}-|\xi_{r-1}|\qquad(0\le r<k).
\]
The three depths at the starting point are \(0,U,U+V\). Before the switch the depths of the two main components are \(0,a\), and that of the third is \(a+d\).
Hence
\[
 Y_0=U+V-\tfrac12 U=W_0-\tfrac32U,\qquad Y_k=a+d-\tfrac12a=d+\tfrac12a .
\]
When summing, \(Y_1,\ldots,Y_{k-1}\) cancel in turn, giving
\[
 Y_k-Y_0=\sum_{r=0}^{k-1}p_{r,C}-\sum_{r=0}^{k-1}|\xi_{r-1}|
 =H_C-\sum_{j=-1}^{k-2}|\xi_j|=H_C-S .
\]
In the second sum set \(j=r-1\); the first and last indices are \(-1\) and \(k-2\), respectively.
When \(k=0\), both sides are zero. Substituting \(Y_0,Y_k\) into the formula above and rearranging gives
\(W_0+H_C=3U/2+S+a/2+d\), which is \eqref{eq:widehat}.

\atopstep{Comparing the three depths after the update}
By \eqref{eq:limit-X}, the switch condition is
\begin{equation}\label{eq:entry-top-two}
 X_{k+1,C}\le\max(X_{k+1,I},X_{k+1,J})
 \quad\Longleftrightarrow\quad
 X_{k,C}+p_{k,C}\le\max(X_{k,I}+p_{k,I},X_{k,J}+p_{k,J}).
\end{equation}
By \eqref{eq:pair-step-sum}, \(p_{k,I}+p_{k,J}=2b\). If \(b=0\), then \eqref{eq:first-switch-data} gives
\[
 \mathbf X_k+\mathbf p_k=(0,a,a+d+p_{k,C}),\qquad a+d+p_{k,C}>a,
\]
violating \eqref{eq:entry-top-two}, so \(b>0\). Then by Lemma~\ref{lem:limit}, \(\mathbf p_k\) has at most one nonzero coordinate,
and by the difference formula in \eqref{eq:pair-step-sum}, we obtain
\[
 \mathbf p_k=
 \begin{cases}
  2be_I,&\xi_{k-1}>0,\\
  2be_J,&\xi_{k-1}<0.
 \end{cases}
 \qquad
 i_+=
 \begin{cases}
  I,&\xi_k>0,\\
  J,&\xi_k<0 .
 \end{cases}
\]
This gives the sign column of Table~\ref{tab:switch}. Substituting into \eqref{eq:entry-top-two} gives
\[
 \begin{array}{ccl}
 2b\ \text{added to } i_+ &:& a+d\le 2b \quad\Longleftrightarrow\quad d\le 2b-a,\\
 2b\ \text{added to } i_- &:& a+d\le a+2b \quad\Longleftrightarrow\quad d\le 2b.
 \end{array}
\]
\end{proof}

Below we first prove that \(Q\) in Table~\ref{tab:switch} is at least \(\widehat W\), and then explain at which step after the switch the depth sum is at least \(Q\).

\subsection{Lower bound on the depth sum after the switch}\label{sec:switch-gain}
\begin{lemma}[Lower bound on the depth sum after the switch]\label{lem:certificate}
For the switch data of Lemma~\ref{lem:first-switch},
\begin{equation}
 Q\ge\widehat W,\qquad
 k\ge3\Longrightarrow Q\ge\frac{16}{15}\widehat W.
 \label{eq:switch-bound}
\end{equation}
Equality \(Q=\widehat W\) can occur only when \(k=1,\ a=0\).
\end{lemma}
\begin{proof}
\atopstep{First consider \(k=0,1,2\)}
Before the switch and in the update where the switch occurs, \eqref{eq:rec} of Lemma~\ref{lem:rec} can be used.
Starting from \(\xi_{-1}=\zeta,\ \xi_0=U\), we have successively
\(\xi_1=U-2\zeta\), and for \(k\ge1\), \(\xi_2=\xi_1-2U=-U-2\zeta\).
Below we substitute \(a,b,S\) into \eqref{eq:widehat}, and then use Table~\ref{tab:switch} to compute \(Q\).

When \(k=0\), \(a=U,\ b=\zeta,\ S=0\), and \(2b\) is added to the larger component.
Hence \(\widehat W=2U+d\), \(Q=2\zeta+U+d\), and subtracting the two gives \(Q-\widehat W=2\zeta-U\ge d>0\).

When \(k=1\), \(b=U,\ S=\zeta,\ a=|U-2\zeta|\).
If \(U>2\zeta\), by the first row of Table~\ref{tab:switch}, \(Q-\widehat W=U/2-\zeta+a/2=a\).
If \(U<2\zeta\), by the second row, \(Q-\widehat W=U/2-\zeta+3a/2=a\).
If \(U=2\zeta\), then \(a=0\), and both rows give \(Q-\widehat W=0\).

When \(k=2\), \(a=U+2\zeta,\ b=|U-2\zeta|,\ S=U+\zeta\),
so \(\widehat W=3U+2\zeta+d\). Since the switch requires \(b>0\), when \(\zeta=U/2\) the first switch cannot occur at \(2\to3\).
If \(\zeta<U/2\), then \(2b\) is added to the smaller component,
and from \(Q=2(U-2\zeta)+2(U+2\zeta)+d\) we get \(Q-\widehat W=U-2\zeta\).
If \(\zeta>U/2\), then \(2b\) is added to the larger component, and the feasible range requires
\(0<d\le 2b-a=2\zeta-3U\), hence \(\zeta>3U/2\).
From \(Q=2(2\zeta-U)+(U+2\zeta)+d\) we get \(Q-\widehat W=4(\zeta-U)>0\).

\atopstep{Writing the sum in terms of a backward recursion}
For arbitrary initial values \(y_0,y_1\), and an integer \(N\ge3\), define
\begin{equation}\label{eq:reverse-switch}
 y_{j+2}=(y_{j+1}-y_j)/2\quad(j\ge0),\qquad
 M_N(y_0,y_1)=\sum_{j=2}^{N+1}|y_j|+\frac32|y_N|.
\end{equation}
Returning to a switch with \(k\ge3\), take \(y_0=\xi_k,\ y_1=\xi_{k-1}\).
Write \eqref{eq:rec} as \(\xi_{r-1}=(\xi_r-\xi_{r+1})/2\).
Taking \(r=k-1\) first gives \(y_2=(\xi_{k-1}-\xi_k)/2=\xi_{k-2}\).
Then taking \(r=k-2,\ldots,0\) successively gives \(y_j=\xi_{k-j}\) all the way to \(y_{k+1}=\xi_{-1}\).
Hence
\[
 \sum_{j=2}^{k+1}|y_j|=|\xi_{k-2}|+\cdots+|\xi_{-1}|=S,\qquad
 |y_k|=|\xi_0|=U .
\]
Taking \(N=k\), \eqref{eq:widehat} gives
\begin{equation}\label{eq:widehat-reverse}
 M_k(y_0,y_1)=S+\frac32 U,\qquad
 \widehat W=M_k(y_0,y_1)+\frac a2+d .
\end{equation}

\atopstep{How to obtain the increase from the backward recursion}
By \eqref{eq:reverse-switch}, each \(y_j\) is a linear function of the initial values. For two initial vectors \(u,v\in\R^2\)
and a real number \(c\), applying the triangle inequality for absolute values term by term gives
\[
 M_N(u+v)\le M_N(u)+M_N(v),\qquad M_N(cu)=|c|M_N(u).
\]
Below we first explain which upper bounds suffice, and then prove them by induction. The required upper bounds are
\begin{equation}\label{eq:reverse-three-tests}
 M_N(0,1)\le\tfrac74,\qquad M_N(2,1)\le\tfrac52,\qquad
 M_N(1,0)\le\tfrac{11}{8}\qquad(N\ge3).
\end{equation}
Changing the signs of both initial values simultaneously does not affect \(M_k\). If \(a>0\), we may choose the overall sign so that \(y_0=a\).
Then the first row of Table~\ref{tab:switch} has \(y_1=b\), and the second row has \(y_1=-b\).
If \(a=0\), the two signs give the same \(M_k\).

The initial values in the first row can be written as \((a,b)\). Since \(d\le2b-a\), we have \(b-a/2\ge0\), so
\[
 \begin{aligned}
 (a,b)&=(b-a/2)(0,1)+(a/2)(2,1),\\
 M_k(a,b)&\le(b-a/2)\tfrac74+(a/2)\tfrac52
           =\tfrac74 b+\tfrac38 a .
 \end{aligned}
\]
From \(Q=2b+a+d\) and \eqref{eq:widehat-reverse}, we obtain
\[
 Q-\widehat W=2b+a/2-M_k(a,b)\ge b/4+a/8 .
\]

The initial values in the second row can be written as \((a,-b)\). Using \((a,-b)=a(1,0)-b(0,1)\), we obtain
\[
 M_k(a,-b)\le\tfrac{11}{8}a+\tfrac74 b .
\]
In this case \(Q=2b+2a+d\), so
\[
 Q-\widehat W=2b+3a/2-M_k(a,-b)\ge b/4+a/8 .
\]
If \(a=0\), the two calculations above give the same result. Both rows in the table have \(d\le2b\), hence \(Q\le4b+2a\). Therefore
\[
 Q-\widehat W\ge(4b+2a)/16\ge Q/16,\qquad \widehat W\le\tfrac{15}{16}Q,\qquad Q\ge\tfrac{16}{15}\widehat W.
\]
This reduces the increase estimate for \(k\ge3\) to \eqref{eq:reverse-three-tests}.

\atopstep{Simultaneous induction for five pairs of initial values}
By \eqref{eq:reverse-switch}, if the initial values are \((u,v)\), the next pair of initial values is \((v,(v-u)/2)\).
Let \(\tilde y_j=y_{j+1}\), which still satisfies the same recursion. Separating the first term gives
\[
 M_{N+1}(u,v)=|y_2|+\sum_{j=3}^{N+2}|y_j|+\tfrac32|y_{N+1}|
 =|y_2|+\sum_{j=2}^{N+1}|\tilde y_j|+\tfrac32|\tilde y_N| .
\]
The last two terms together are \(M_N(\tilde y_0,\tilde y_1)\), hence
\begin{equation}\label{eq:M-step}
 M_{N+1}(u,v)=\tfrac12|v-u|+M_N\bigl(v,(v-u)/2\bigr).
\end{equation}
Why do we need two more pairs of initial values? On the right-hand side of \eqref{eq:M-step}, the pair \((2,1)\) becomes
\((1,-1/2)=\tfrac12(1,-1)+\tfrac12(1,0)\). Hence we need to estimate \(M_N(1,-1)\).
And \((1,-1)\) becomes \((-1,-1)\), which gives the same value as \((1,1)\).
After adding these two pairs, all initial values needed at the next step can be expressed in terms of the five pairs. For this purpose, write
\[
 \mathsf{A}_N=M_N(0,1),\quad \mathsf{B}_N=M_N(2,1),\quad \mathsf{C}_N=M_N(1,0),\quad
 \mathsf{D}_N=M_N(1,-1),\quad \mathsf{E}_N=M_N(1,1).
\]
From \(M_3=|y_2|+\tfrac52|y_3|+|y_4|\), substituting term by term gives
\[
\begin{array}{c|rrr|c|c}
 (y_0,y_1)&y_2&y_3&y_4&M_3&\text{Upper bound to preserve}\\ \hline
 (0,1)& 1/2&-1/4&-3/8&3/2&7/4\\
 (2,1)&-1/2&-3/4&-1/8&5/2&5/2\\
 (1,0)&-1/2&-1/4& 1/8&5/4&11/8\\
 (1,-1)&-1&0&1/2&3/2&5/2\\
 (1,1)&0&-1/2&-1/4&3/2&3/2
\end{array}
\]
For example, the second row gives \(1/2+(5/2)(3/4)+1/8=5/2\).

Suppose that for some \(N\ge3\), all five upper bounds in the last column of the table hold.
To check \eqref{eq:M-step} row by row, list the initial-value transformation and the separately extracted first term together:
\[
\begin{array}{c|c|l}
 (u,v)&|v-u|/2&(v,(v-u)/2)\\ \hline
 (0,1)&1/2&(1,1/2)=\tfrac12(2,1)\\
 (2,1)&1/2&(1,-1/2)=\tfrac12(1,-1)+\tfrac12(1,0)\\
 (1,0)&1/2&(0,-1/2)=-\tfrac12(0,1)\\
 (1,-1)&1&(-1,-1)=-(1,1)\\
 (1,1)&0&(1,0)
\end{array}
\]
The second row uses the triangle inequality, and the other four rows use \(M_N(cu)=|c|M_N(u)\). Substituting row by row into \eqref{eq:M-step} gives
\[
\begin{aligned}
 \mathsf{A}_{N+1}&=\tfrac12+\tfrac12 \mathsf{B}_N\le\tfrac12+\tfrac54=\tfrac74,\\
 \mathsf{B}_{N+1}&\le\tfrac12+\tfrac12(\mathsf{D}_N+\mathsf{C}_N)
              \le\tfrac12+\tfrac54+\tfrac{11}{16}=\tfrac{39}{16}<\tfrac52,\\
 \mathsf{C}_{N+1}&=\tfrac12+\tfrac12 \mathsf{A}_N\le\tfrac12+\tfrac78=\tfrac{11}{8},\\
 \mathsf{D}_{N+1}&=1+\mathsf{E}_N\le1+\tfrac32=\tfrac52,\\
 \mathsf{E}_{N+1}&=\mathsf{C}_N\le\tfrac{11}{8}<\tfrac32.
\end{aligned}
\]
This completes the induction; the first three upper bounds are exactly \eqref{eq:reverse-three-tests}.
Hence \eqref{eq:switch-bound} holds for \(k\ge3\). Since \(\widehat W\ge W_0>0\),
in this case \(Q>\widehat W\). Combining with the computations for \(k=0,1,2\) gives the equality condition.
\end{proof}

\subsection{Depth sums of the two steps after the switch}\label{app:switch-steps}
\begin{proof}[Proof of Lemma~\ref{lem:switch}]
Continue to use the order \((i_+,i_-,C)\) of Table~\ref{tab:switch}. By \eqref{eq:widehat} of Lemma~\ref{lem:first-switch},
\(\widehat W=W_0+H_C\ge W_0\), because \(H_C\) is a sum of nonnegative terms.
Then by \eqref{eq:switch-bound} of Lemma~\ref{lem:certificate},
\[
 Q\ge\widehat W\ge W_0,\qquad k\ge3\ \Longrightarrow\
 Q\ge\tfrac{16}{15}\widehat W\ge\tfrac{16}{15}W_0 .
\]
Hence it suffices to prove \(W'=\max(W_{k+1},W_{k+2})\ge Q\), and then check the state when \(W'=W_0\).
In the following three cases, the updated depths are all computed using \eqref{eq:limit-X}.

\atopstep{The increment is added to the smaller main component}
If \(a>0,\ \mathbf p_k=2be_{i_-}\), then the minimum of \(\mathbf X_k+\mathbf p_k=(0,a+2b,a+d)\) is zero, hence
\[
 \mathbf X_{k+1}=(0,a+2b,a+d),\qquad W_{k+1}=2b+2a+d=Q .
\]

\atopstep{The increment is added to the larger main component}
If \(a>0,\ \mathbf p_k=2be_{i_+}\), the first row of the table gives \(2b\ge a+d>a\),
so subtracting \(a\) from all three coordinates of \((2b,a,a+d)\) gives
\[
 \mathbf X_{k+1}=(2b-a,0,d).
\]
Computing \(\mathbf p_{k+1}\) uses the depths \((0,a,a+d)\) at step \(k\).
Since the three depths are distinct, \(H=0\) in \eqref{eq:limit-rule}, so \(\mathbf p_{k+1}=2ae_{i_+}\).
Then the first term of \(\mathbf X_{k+1}+\mathbf p_{k+1}\) is \(2b-a+2a=2b+a\), and the second term is still zero, hence
\[
 \mathbf X_{k+2}=(2b+a,0,d),\qquad W_{k+2}=2b+a+d=Q .
\]

\atopstep{The two main components are tied before the switch}
If \(a=0\), write the component that receives the increment \(2b\) in the second position. Then
\[
 \mathbf X_k=(0,0,d),\qquad \mathbf X_{k+1}=(0,2b,d),\qquad W_{k+1}=2b+d=Q .
\]
By \eqref{eq:limit-tie}, \(\mathbf p_{k+1}\ne0\) can occur only when the two endpoint depths are equal.
In that event the two zero depths must correspond to the endpoints, because the remaining depth is \(d>0\). Thus the nonzero step term can only be on the third component \(C\).
Hence for some \(\eta\ge0\),
\[
 \mathbf p_{k+1}=\eta e_C,\qquad \mathbf X_{k+2}=(0,2b,d+\eta),\qquad W_{k+2}=Q+\eta .
\]
All three cases give \(W'\ge Q\). If \(W'=W_0\), then \(W'\ge Q\ge\widehat W\ge W_0\) is an equality throughout.
From \(Q=\widehat W\) and Lemma~\ref{lem:certificate}, we have \(k=1,\ a=|\xi_1|=0\),
so only the last case can occur. At this point \(W_2=Q,\ W_3=Q+\eta\).
Since \(W'=Q\), necessarily \(\eta=0\), i.e., \(\mathbf p_2=0\).
Also \(\mathbf X_2=(0,2b,d)\) with \(2b,d>0\), so the largest component is unique.
Comparing with \eqref{eq:switch-start}, step \(2\) is a comparison starting point with \(\zeta=0,\ W_2=W_0\).
\end{proof}

\section{Two-eigenvalue estimates on actual segments}\label{app:real-estimates}

\subsection{Approximate recursion and energy growth}
\begin{proof}[Proof of Lemma~\ref{lem:real-rec}]
By \eqref{eq:real-pair},
\(G_{h,f}^2/\min(G_{h,i}^2,G_{h,j}^2)=\exp(-2Y_h+|\xi_h|)\),
so the squared amplitude of the third component is at most \(\exp(-3\beta R/2)\) times that of the smaller main component.

Write the Rayleigh quotient in weight form \eqref{eq:map}:
\[
\mu_h = \frac{\lambda_i G_{h,i}^2 + \lambda_j G_{h,j}^2 + \lambda_f G_{h,f}^2}{G_{h,i}^2 + G_{h,j}^2 + G_{h,f}^2}.
\]
Denote \(A_i=G_{h,i}^2,A_j=G_{h,j}^2,A_f=G_{h,f}^2\), and \(\Delta_{ij}=\lambda_j-\lambda_i>0\).
Subtracting \(\lambda_i\) times the denominator from the numerator and then factoring out \(\Delta_{ij}A_j\) gives the first formula below.
Similarly, multiplying the denominator by \(\lambda_j\) and subtracting the numerator gives the second formula:
\begin{align}
 \mu_h-\lambda_i&=
 \frac{\Delta_{ij}A_j}{A_i+A_j}
 \frac{1+(\lambda_f-\lambda_i)A_f/(\Delta_{ij}A_j)}
      {1+A_f/(A_i+A_j)},\label{eq:rayleigh-pair-lower}\\
 \lambda_j-\mu_h&=
 \frac{\Delta_{ij}A_i}{A_i+A_j}
 \frac{1+(\lambda_j-\lambda_f)A_f/(\Delta_{ij}A_i)}
      {1+A_f/(A_i+A_j)}.\label{eq:rayleigh-pair-upper}
\end{align}
In both formulas, the numerator and denominator of the last fraction are \(1+O(\ee^{-3\beta R/2})\).
Hence, for sufficiently large \(R\), both distances are positive and each is at least half of the first fraction in its formula.
This is a relative error estimate made separately for each distance, so logarithms can be taken even if one of the distances tends to zero.

By \eqref{eq:bb}, the mean \(\mu_h\) with weights proportional to \(G_{h,l}^2\) is \(s_{h+1}\).
By the component update \eqref{eq:amplitude-update},
\(\xi_{h+2}-\xi_{h+1}\) equals the logarithm of the ratio of the two distances in \eqref{eq:rayleigh-pair-lower} and \eqref{eq:rayleigh-pair-upper}, hence
\[
 \xi_{h+2}-\xi_{h+1}=\log\frac{\mu_h-\lambda_i}{\lambda_j-\mu_h}
 =\log\frac{A_j}{A_i}+O(\ee^{-3\beta R/2})
 =-2\xi_h+O(\ee^{-3\beta R/2}).
\]
Also, since \(A_i/A_j=\ee^{2\xi_h}\), both distances are at least
\(\Delta_{ij}/[2(1+\ee^{2|\xi_h|})]\). Hence
\[
 \max(p_{h+1,i},p_{h+1,j})
 \le\log(4D/\Delta_{ij})+2|\xi_h|.
\]
Replacing \(h\) by \(h+1\) in \eqref{eq:Ydiff} and using \(p_{h+1,f}\ge0\),
we obtain a lower bound on \(Y_{h+2}-Y_{h+1}\).
\end{proof}

\begin{proof}[Proof of Lemma~\ref{lem:energy}]
If there is no uniform \(\tau>0\), we can take \(R\to\infty\) and choose two corresponding steps such that
\(|\xi_{h-1}|+|\xi_h|\to0\). In these two steps, the ratios of the three weights are
\(\ee^{\xi}:\ee^{-\xi}:\ee^{-2Y}\), hence all tend to \(1:1:0\).
Thus \(w_{h-1}\) and \(w_h\) tend to the weights of two equal-amplitude main components, while \(s_h=\mu(w_{h-1})\) tends to the midpoint of the two spectral points,
and step \(h\) falls into the corresponding \(\D_P\), contradicting the exterior segment.
Hence there exists \(\tau>0\) such that \(|\xi_{h-1}| + |\xi_h| \ge \tau\).
By the quadratic form in \eqref{eq:real-norm} and \(2|uv|\le u^2+v^2\), we have
\begin{equation}\label{eq:energy-lower}
 E_h^2\ge \frac12(\xi_h^2+\xi_{h-1}^2)
 \ge\frac14\left(|\xi_h|+|\xi_{h-1}|\right)^2 .
\end{equation}
This gives \(E_h\ge\tau/2 = e_*\).

Under the map \((u,v)\mapsto(u-2v,u)\), by \eqref{eq:rec-energy},
the norm \(\sqrt{u^2-uv+2v^2}\) is multiplied by exactly \(\sqrt2\).
In the actual iteration, \eqref{eq:real-rec} at \(h-1\) shows that only the first coordinate has an extra \(O(\ee^{-cR})\).
In the norm \((u^2-uv+2v^2)^{1/2}\), the error \((\eta,0)\) in the first coordinate alone has norm \(|\eta|\).
By the reverse triangle inequality for the norm, we obtain \(|E_{h+1}-\sqrt2 E_h|\le K'e^{-cR}\).
Take \(R\) sufficiently large so that the error is less than \((\sqrt2-13/10)e_*\); combined with \(E_h \ge e_*\), this gives the growth.
\end{proof}

\subsection{Sum estimates for amplitude gaps}
\begin{lemma}[Summation of logarithmic amplitude gaps]\label{lem:sum-back}
Define \(E_h\) by \eqref{eq:real-norm}. Suppose \(m\ge1\), and \(E_{h+1}\ge\gamma_E E_h\) holds for \(1\le h<m\).
Then for \(1\le h\le m\),
\[
 |\xi_h|\le\sqrt2 E_m\gamma_E^{-(m-h)},\qquad
 |\xi_0|\le\sqrt2 E_m\gamma_E^{-(m-1)},
\]
In particular,
\[
 \sum_{h=0}^m|\xi_h|\le\sqrt2\left(1+\frac{\gamma_E}{\gamma_E-1}\right)E_m.
\]
\end{lemma}
\begin{proof}
Applying \(E_h\le E_{h+1}/\gamma_E\) repeatedly backward from \(m\) gives
\(E_h\le E_m\gamma_E^{-(m-h)}\).
By \eqref{eq:energy-lower} in the proof of Lemma~\ref{lem:energy},
we have \(|\xi_h|\le\sqrt2 E_h\) and \(|\xi_0|\le\sqrt2 E_1\), so
\[
 \sum_{h=0}^{m}|\xi_h|\le\sqrt2 E_m
 \left(\gamma_E^{-(m-1)}+\sum_{r=0}^{m-1}\gamma_E^{-r}\right)
 \le\sqrt2 E_m\left(1+\frac{\gamma_E}{\gamma_E-1}\right).
\]
\end{proof}

\section{Uniform scale bounds and the BB1 probability estimate}\label{app:tech}
The scale estimates through Appendix~\ref{app:uniform} apply to both methods. In Appendix~\ref{app:uniform-prob} we specialize to BB1.
The proof for fixed \(t\) used \(F_n\le C_t\) to control \(y_n\) at the first step outside the neighborhood.
Here we need to give an explicit relation between the upper bound and \(L=\log(4/d_*)\). We first prove a stronger conclusion than Lemma~\ref{lem:neighborhood} for two adjacent equal-amplitude neighborhoods,
so that we can restrict the analysis to iterations that remain outside both neighborhoods. Then we fix the spectrum and prove that, except for a set of directions of surface measure zero,
every exceptional direction has bounded \(F\). Finally we allow the spectrum to vary, establish a common upper bound \(C_5L^2\) outside the two neighborhoods, and substitute it into the angle estimate.
\subsection{No return to an adjacent equal-amplitude neighborhood after leaving}
\begin{lemma}[The state preceding entry into an adjacent equal-amplitude neighborhood]\label{lem:prev}
Take a sufficiently small absolute constant \(\sigma>0\) in \eqref{eq:adjacent-neighborhood}.
If the states before and after the update are both finite and the state after the update lies in \(\D_\ell\),
then the state before the update also lies in the same \(\D_\ell\).
\end{lemma}
\begin{proof}
Use the adjacent-pair coordinates of Section~\ref{sec:prob}. We only need to consider \(0<\sigma\le1/4\).
We know the three conditions after the update:
\[
 0<r^+<\ell,\qquad E(\xi^+,z^+)<\sigma d_*,\qquad 0<y^+<\sigma^2d_*^8 .
\]
We must prove that the same three conditions hold before the update. We first determine the range of \(r\), so that \(z\) can be defined.

\atopstep{First step: prove \(0<r<\ell\)}
With only the first two components, the mean is
\(\ell/(1+\ee^{2\xi})\); adding the component at \(1\) can only increase it.
By the normalized Rayleigh quotient \eqref{eq:adjacent-mean}, \(r^+\ge\ell/(1+\ee^{2\xi})\), so \(\xi\ge-z^+\).
Indeed, \(r^+<\ell\), so substituting the lower bound into the increasing function
\(\tfrac12\log(r^+/(\ell-r^+))\) gives \(z^+\ge-\xi\).
Assume for contradiction that \(r>\ell\). Since \(r\le1\) and \(\ell\ge d_*\), we have
\[
 \log\frac{r}{r-\ell}=-\log(1-\ell/r)\ge-\log(1-\ell)\ge\ell\ge d_*.
\]
Here \(-\log(1-\ell)\ge\ell\) follows by integrating \(1/(1-u)\ge1\) from \(0\) to \(\ell\).
By the component update \eqref{eq:amplitude-update},
\(\xi^+=\xi+\log(r/(r-\ell))\ge-z^++d_*\).
But from \(E^2=(\xi+z/2)^2+7z^2/4\), \(|\xi^+|+|z^+|\le 3E(\xi^+,z^+)<3\sigma d_*\).
Taking \(\sigma<1/3\) contradicts \(\xi^++z^+\ge d_*\). Finite states exclude \(r=0,\ell\), hence \(0<r<\ell\).

\atopstep{Second step: first give a coarse upper bound on \(y\)}
From the amplitude update formula in \eqref{eq:local}, since \(1-r\ge1-\ell\ge d_*\) and \(r(\ell-r)\le\ell^2/4\le1/4\), we have
\[
 K(z)=\frac{(1-r)^2}{r(\ell-r)}\ge4d_*^2,\qquad
 y=\frac{y^+}{K(z)}<\frac{\sigma^2d_*^8}{4d_*^2}=\tfrac14\sigma^2d_*^6.
\]
This upper bound does not yet meet the requirement on \(y\) in \eqref{eq:adjacent-neighborhood}, but it suffices to control the change of the step size.

\atopstep{Third step: prove \(E(\xi,z)<\sigma d_*\)}
Rewrite \eqref{eq:adjacent-mean} using the definition of \(z^+\):
\[
 \ee^{2z^+}=\frac{\ee^{-\xi}+y/\ell}{\ee^\xi-(1/\ell-1)y}
\]
Rearranging gives
\[
 \ee^\xi-\ee^{-2z^+}\ee^{-\xi}
       =y\big[(1/\ell-1)+\ee^{-2z^+}/\ell\big].
\]
Multiplying both sides by \(\ee^{z^+}\) and setting \(u=\xi+z^+\), we obtain
\[
 \ee^u-\ee^{-u}=y\big[(1/\ell-1)\ee^{z^+}+\ee^{-z^+}/\ell\big].
\]
The right-hand side is nonnegative, so \(u\ge0\). Since \(|z^+|\le E(\xi^+,z^+)<\sigma d_*\le1/4\),
both \(\ee^{z^+}\) and \(\ee^{-z^+}\) are less than \(2\). Also \(\ell\ge d_*\), so the right-hand side is at most \(4y/d_*\).
The left-hand side is zero at \(u=0\) and its derivative \(\ee^u+\ee^{-u}\) is at least \(2\), so
\[
 0\le 2u\le\ee^u-\ee^{-u}\le4y/d_*,\qquad
 0\le u\le 2y/d_*<\tfrac12\sigma^2d_*^5 .
\]
From \(\xi^+=\xi+2z\) and \(z^+-u=-\xi\), we have
\(J(\xi,z)=(\xi^+,z^+)-(0,u)\).
By \eqref{eq:two-mode-norm} and the triangle inequality for the norm,
\[
 \sqrt2 E(\xi,z)\le E(\xi^+,z^+)+\sqrt2\,u,\qquad
 E(\xi,z)<\sigma d_*\bigl(1/\sqrt2+\sigma d_*^4/2\bigr)<\sigma d_* .
\]
The last step uses only \(1/\sqrt2+1/8<1\).

\atopstep{Fourth step: improve the upper bound on \(y\) to \(\sigma^2d_*^8\)}
At this point \(|z|\le E(\xi,z)<\sigma d_*\). The estimate
\(\log K(z)\ge\log\gamma-2|z|\) obtained after \eqref{eq:local} in Section~\ref{sec:prob} used only \(z\), so it can now be used.
From \(\log\gamma\ge4d_*\), we obtain
\[
 \log K(z)\ge(4-2\sigma)d_*>0,\qquad y=y^+/K(z)<y^+<\sigma^2d_*^8 .
\]
Thus the three conditions of \eqref{eq:adjacent-neighborhood} are verified one by one.
\end{proof}
It follows that if all states are finite, then as long as some step is outside \(\D_\ell\), every later step is also outside it.
Otherwise, the step preceding the first entry would contradict Lemma~\ref{lem:prev}.
If initially inside, then \(y_0>0\). As long as the first \(n\) updates all start from within the neighborhood,
the growth estimate in Section~\ref{sec:prob} gives \(y_n\ge(1+d_*)^n y_0\).
For a fixed spectrum, the right-hand side eventually exceeds \(\sigma^2d_*^8\), so the iteration must leave the neighborhood within finitely many steps.
Apply this conclusion to the two adjacent pairs of eigenvalues respectively, and take the later of the two exit times
(taking \(0\) if initially outside); from that step on the iteration remains outside both neighborhoods.

\subsection{Zero-measure estimate near the two-endpoint equal-amplitude state}

\begin{lemma}[Bounded logarithmic variables for almost every initial point that is not root-superlinearly convergent]\label{lem:finite}
Fix the matrix. Except for a set of initial directions of surface measure zero, every full-spectrum initial point in \(\mathcal N\) satisfies
\begin{equation}\label{eq:finite}
                   \sup_{n\ge0} F_n<\infty .
\end{equation}
\end{lemma}
\begin{proof}
\atopstep{If the scale is unbounded, which neighborhood does the iteration eventually remain in?}
Fix the matrix and consider the iteration sequence generated by a full-spectrum initial point in \(\mathcal N\).
By the second case of Theorem~\ref{thm:main}, \(|s_n-\lambda_i|\ge\delta_A\) for all \(n\) and \(i\), so every state is finite.
By the discussion after Lemma~\ref{lem:prev}, from some step on, the states always remain outside the two adjacent equal-amplitude neighborhoods.

If \(F_n\) is unbounded, take increasing step indices \(n_j\) such that \(F_{n_j}\to\infty\).
For an arbitrary open neighborhood \(\mathcal U\) of \(P_{13}\), apply Lemma~\ref{lem:outside} to \(\mathcal U\) and the two adjacent equal-amplitude neighborhoods.
Then there exists a constant \(M_{\mathcal U}\) such that \(F\le M_{\mathcal U}\) outside the three neighborhoods.
For sufficiently large \(j\), \(F_{n_j}>M_{\mathcal U}\), while step \(n_j\) is already outside the two adjacent neighborhoods,
so it must lie in \(\mathcal U\). Since \(\mathcal U\) is arbitrary, the chosen subsequence tends to \(P_{13}\).
Below we show that there is also a whole tail of the iteration starting from some step that remains near \(P_{13}\).

Near $P_{13}$ take $\xi=\log(G_1/G_3)$, $z=\frac12\log(r/(1-r))$,
$y=G_2^2/(G_1G_3)$, where $r=(s-\lambda_1)/D$. Let $\mathbf Z=(\xi,z)$,
$J(\xi,z)=(\xi+2z,-\xi)$, and use $E$ to measure the size of $\mathbf Z$.
Substituting directly into \eqref{eq:map} gives
\[
 \mathbf Z^+=J\mathbf Z+(0,\varphi(\mathbf Z,y)),\qquad y^+=y\,k(z),\qquad
 \varphi=\frac12\log\frac{1+ty\ee^\xi}{1+(1-t)y\ee^{-\xi}},\quad
 k(z)=\frac{(r-t)^2}{r(1-r)} .
\]
Since $k(0)=(1-2t)^2<1$, we can take a sufficiently small closed neighborhood
\(B=\{E(\mathbf Z)\le a,\ 0\le y\le a\}\) around $P_{13}$ such that \(k(z)\le q<1\) in it.
Along the subsequence above, eventually the states all lie in \(B\), and \(y_{n_j}\to0\).
Suppose for contradiction that the iteration eventually leaves \(B\) after every such \(n_j\). Denote the first exit step by \(l_j\).
At steps \(n_j,\ldots,l_j-1\) we all have \(k(z)\le q\), so
\[
 0<y_{l_j}\le q^{l_j-n_j} y_{n_j}\le y_{n_j}\to0.
\]
Take an open neighborhood of \(P_{13}\) contained in \(B\). Step \(l_j\) is outside it,
and for sufficiently large \(j\) it is also outside the two adjacent equal-amplitude neighborhoods. By Lemma~\ref{lem:outside}, \(F_{l_j}\) is uniformly bounded.
On the other hand, by \eqref{eq:real-pair},
\[
 F_{l_j}\ge W_{l_j}\ge\log\frac{\sqrt{G_{l_j,1}G_{l_j,3}}}{G_{l_j,2}}
 =-\tfrac12\log y_{l_j}\to\infty ,
\]
a contradiction. Hence there is at least one \(n_j\) such that from that step on the iteration remains in \(B\).

\atopstep{How many states can remain in a small neighborhood forever?}
Below we estimate the distance between two iteration sequences that always remain in $B$. Let
$M_Z=\sup_{j\ge0}E(\mathbf Z_j-\widetilde{\mathbf Z}_j)$,
$M_y=\sup_{j\ge0}|y_j-\widetilde y_j|$.
Since \(\varphi(\mathbf Z,0)=0\), its derivative in \(\mathbf Z\) vanishes at \(y=0\). Smoothness on a fixed small box gives \(\norm{\partial_{\mathbf Z}\varphi}\le C_t y\), and the derivatives \(\partial_y\varphi\) and \(k'\) are bounded there. Choose all derivative bounds before decreasing \(a\).
For differences \(\Delta\) between the two sequences at a common step, the mean value theorem gives
\[
 |\Delta\varphi|\le C_t(a E(\Delta\mathbf Z)+|\Delta y|),\qquad
 |\Delta y^+|\le q|\Delta y|+C_t a E(\Delta\mathbf Z).
\]
For the second estimate, expand \(yk(z)-\widetilde y k(\widetilde z)\) as
\((y-\widetilde y)k(z)+\widetilde y(k(z)-k(\widetilde z))\).
The first update and \eqref{eq:two-mode-norm} imply
\(\sqrt2 E(\Delta\mathbf Z)\le E(\Delta\mathbf Z^+)+\sqrt2|\Delta\varphi|\).
Taking suprema, including the initial difference in \(y\), and increasing \(C_t\) if needed gives
\[
 \sqrt2 M_Z\le M_Z+C_t a M_Z+C_t M_y,\qquad
 M_y\le |y_0-\widetilde y_0|+qM_y+C_t a M_Z .
\]
Choose \(a\) so that \(C_t a\le(\sqrt2-1)/2\). The first inequality gives \(M_Z\le C'_t M_y\) with \(C'_t=2C_t/(\sqrt2-1)\). Substitution in the second gives
\[
 (1-q-C_t C'_t a)M_y\le |y_0-\widetilde y_0|.
\]
With \(q\) fixed, choose \(a\) small enough that \(C_t C'_t a\le(1-q)/2\). Then
\(M_Z\le 2C'_t |y_0-\widetilde y_0|/(1-q)\). The preceding argument for eventual residence in \(B\) applies to this choice of \(a\).
Hence each $y_0$ corresponds to at most one $\mathbf Z_0$, and the resulting function is Lipschitz.

Next we only need to look at the weight plane. Take \(P=w_1/w_3=\ee^{2\xi}\) and
\(Q=w_2/w_3=y\,\ee^\xi\). Substituting the \(\xi\) uniquely determined by \(y\) into these two formulas, the resulting \((P,Q)\) satisfies
a Lipschitz condition with respect to \(y\), i.e., the distance between two points is at most a fixed multiple of the difference in their \(y\)-coordinates.
Divide \([0,a]\) into \(N\) equal subintervals; the image of each subinterval can be covered by squares of side length \(O_t(1/N)\).
The total area is \(O_t(1/N)\); letting \(N\to\infty\) shows that this projection has zero area.

\atopstep{Returning from the zero-area set at step \(j\) to the initial direction}
Two facts from multivariable calculus are used here. First, a smooth map has bounded derivatives on a sufficiently small closed ball,
so it maps any sufficiently small square of side length \(r\) into a square of side length at most \(Cr\) and therefore preserves sets of zero area.
Second, the inverse function theorem gives a smooth local inverse at points where the Jacobian determinant is nonzero.
These local regions can be taken countably many, because every point can be placed in a small ball with rational center and rational radius contained in the corresponding region.
Finally we pull the zero-area conclusion at step \(j\) back to the initial direction. Write \(P_n=w_{n,1}/w_{n,3}\), \(Q_n=w_{n,2}/w_{n,3}\) for the weight ratios.
Write \(b_\kappa=\lambda_2/\lambda_3\). The initial squared gradient components are proportional to \(\lambda_i^{-\epsilon}w_{0,i}\). Thus the initial mean uses ratios \(\kappa^\epsilon P_0,b_\kappa^{-\epsilon}Q_0,1\), whereas later means use the weights of \(h_n\).
By \eqref{eq:bb} and \eqref{eq:map},
\begin{equation}\label{eq:ratio-map}
 \begin{aligned}
 r_0&=\frac{1+t b_\kappa^{-\epsilon} Q_0}{1+\kappa^\epsilon P_0+b_\kappa^{-\epsilon}Q_0},&
 r_{n+1}&=\frac{1+tQ_n}{1+P_n+Q_n},\\
 P_{n+1}&=P_n\left(\frac{r_n}{1-r_n}\right)^2,&
 Q_{n+1}&=Q_n\left(\frac{r_n-t}{1-r_n}\right)^2 .
 \end{aligned}
\end{equation}
For full-spectrum initial points, \(r_n<1\) and the weights of both endpoints are always positive.
Hence, for fixed \(j\), \((P_0,Q_0)\mapsto(P_j,Q_j)\) is a rational map.
To see that its Jacobian determinant is not identically zero, evaluate the map on the boundary \(Q_0=0\).
For each \(0\le n<j\), the equation \(r_n=t\) excludes at most one positive \(P_0\), by \eqref{eq:boundary} and \eqref{eq:odd-exponents}. Choose \(P_0>0\) avoiding all these finitely many values. Then \(0<r_n<1\) there, and the finite composition in \eqref{eq:ratio-map} extends smoothly to a neighborhood of \((P_0,0)\).
On the boundary \(P_j=c_jP_0^{b_j}\) and \(Q_j=0\) for all \(P_0>0\).
Off the boundary the last equation of \eqref{eq:ratio-map} gives
\(Q_j=Q_0\prod_{n<j}[(r_n-t)/(1-r_n)]^2\).
Differentiating at the chosen boundary point therefore gives
\[
 \frac{\partial(P_j,Q_j)}{\partial(P_0,Q_0)}
 =
 \begin{pmatrix}
 b_jP_j/P_0 & *\\
 0 & \displaystyle\prod_{n<j}\left(\frac{r_n-t}{1-r_n}\right)^2
 \end{pmatrix}.
\]
Here the left-hand side denotes the derivative matrix. Its first diagonal entry is nonzero because \(b_j\) is odd by \eqref{eq:odd-exponents} and \(P_j,P_0>0\). Every factor in the second is positive by the choice of \(P_0\). For \(j=0\) the product is \(1\).
To see the BB1 specialization directly, take logarithms in \eqref{eq:boundary} with \(\epsilon=0\).
For \(\xi_n=\tfrac12\log P_n\) this gives \(\xi_1=-\xi_0\) and \(\xi_{n+1}=\xi_n-2\xi_{n-1}\) for \(n\ge1\). Thus \(P_j=P_0^{b_j}\), and one may simply take \(P_0=1\). Then \(r_n=1/2\) and the second diagonal entry is \((1-2t)^{2j}\).
Thus the determinant is a rational function with a nonzero polynomial numerator. Away from the zero set of this polynomial the inverse function theorem gives a smooth local inverse.
In each such region, pull back the zero-area set above by the smooth local inverse; the resulting set still has zero area.
The part where the determinant vanishes is contained in the zero set of a nonzero polynomial and also has zero area.
The union over all these regions and over \(j=0,1,\ldots\) is countable, so the resulting set of initial ratios has zero area.
Finally \(h_0=A^{1+\epsilon/2}e\). Up to a common positive factor the absolute coordinates of the initial error are therefore
\[
 \left(\frac{\sqrt{P_0}}{\lambda_1^{1+\epsilon/2}},
       \frac{\sqrt{Q_0}}{\lambda_2^{1+\epsilon/2}},
       \frac1{\lambda_3^{1+\epsilon/2}}\right).
\]
Dividing by the length gives a smooth map from the positive quadrant to the first octant of the unit sphere. On compact rectangles inside the quadrant its area distortion is bounded, and countably many such rectangles cover the quadrant. The other octants differ only by signs. Thus the preimage in the space of initial directions has surface measure zero.
\end{proof}

\subsection{Upper bound when the relative spectral gap varies}\label{app:uniform}
We prove Theorem~\ref{thm:scale}(iii) in the following form. In a sequence of finite states, if one state is outside both adjacent neighborhoods, Lemma~\ref{lem:prev} puts every subsequent finite state outside both as well. We can therefore start the infinite sequence at any such index.
\begin{lemma}[Uniform upper bound for varying spectra]\label{lem:uniform}
There exists an absolute constant $C_5>0$. In iterations where every state is finite and \eqref{eq:finite} holds, whenever the state lies outside
the two adjacent equal-amplitude neighborhoods, we have
\begin{equation}
                              F\le C_5 L^2 .                  \label{eq:uniform}
\end{equation}
\end{lemma}
\begin{proof}
If the conclusion fails, take a sequence of counterexamples, indexed by \(m\). The spectra and \(L_m\) may vary from example to example.
In the \(m\)-th counterexample, choose a state outside the two neighborhoods satisfying \(F\ge m L_m^2\), and number this step \(0\).
By Lemma~\ref{lem:prev}, all states starting from here lie outside the two neighborhoods.
Take \(R_m=\sup_{n\ge0}F_n^{(m)}\). By \eqref{eq:finite}, each \(R_m<\infty\), and
\[
 R_m/L_m^2\longrightarrow\infty,\qquad L_m=o(\sqrt{R_m}).
\]
Below we omit the counterexample index \(m\) and write \(R,L\).
Here \(R\) is the supremum of \(F\) over all subsequent steps from the chosen position, so \(W_j\le F_j\le R\) holds for every \(j\).
Since \(L\ge\log 8\), \(R\ge mL^2\) implies \(R\to\infty\).

\paragraph{The limit point set when the spectrum varies}
Here each counterexample has infinitely many subsequent states starting from step \(0\), so every nonnegative integer step index can be chosen.
Continue to use \(q_{m,n}\) from \eqref{eq:normalized-vector}, and denote by \(\K_{\rm v}\) the limit point set corresponding to this sequence of counterexamples:
\begin{equation}\label{eq:var-K}
 \K_{\rm v}=\left\{q:\ \exists\,m_1<m_2<\cdots,\quad
 n_{m_j}\in\{0,1,\ldots\},\quad
 q_{m_j,n_{m_j}}\to q\right\}.
\end{equation}
The subscript \({\rm v}\) is used to distinguish this counterexample sequence, in which the spectrum may vary, from the segment sequence with fixed spectrum in the main text.
Since \(F_n^{(m)}\le R_m\), \eqref{eq:q-bounds} still holds.
Hence \(\K_{\rm v}\) is a subset of \([0,1]^6\), and choosing \(n_m=0\) yields a convergent subsequence.
To prove closedness, suppose \(q^{[j]}\in\K_{\rm v}\) tends to \(q\).
As in Lemma~\ref{lem:compact}, choose a vector on the subsequence producing \(q^{[j]}\)
such that the counterexample index \(m_j>m_{j-1}\) (with \(m_0=0\)) and
\(\norm{q_{m_j,n_{m_j}}-q^{[j]}}<1/j\).
The triangle inequality gives \(q_{m_j,n_{m_j}}\to q\), hence \(q\in\K_{\rm v}\).
This proves that \(\K_{\rm v}\) is compact.

Let \(B_{\rm v}=\max_{q\in\K_{\rm v}}W(q)\).
Since \(R_m\) is a supremum, we can take \(n\) such that \(F_n^{(m)}\ge R_m/2\).
Using \eqref{eq:F-W} on the spectrum of the \(m\)-th counterexample gives
\[
 \max(W_n^{(m)},W_{n+1}^{(m)})\ge\tfrac25(R_m/2-3K_{0,m}),
 \qquad K_{0,m}=\log(2/d_{*,m})=L_m-\log 2 .
\]
Choose the larger depth sum among these two steps, divide by \(R_m\), and then take a convergent subsequence.
Since \(K_{0,m}/R_m\to0\), the resulting limit point has depth sum at least \(1/5\).
Hence \(1/5\le B_{\rm v}\le1\).

\atopstep{This upper bound remains valid after changing the selected position arbitrarily}
In this appendix, the two endpoint components may be nearly equal for a very long time. To allow the waiting time to vary with the counterexample,
we first prove
\begin{equation}\label{eq:uniform-peak}
 \begin{gathered}
  \text{For every }\eta>0\text{ and all sufficiently large }m,\\
  W_n^{(m)}/R_m\le B_{\rm v}+\eta\quad\text{for all }n\ge0.
 \end{gathered}
\end{equation}
Otherwise there exists some \(\eta>0\) such that in infinitely many counterexamples one can choose \(n_m\) satisfying
\(W_{n_m}^{(m)}/R_m>B_{\rm v}+\eta\).
Take a convergent subsequence of \(q_{m,n_m}\); its limit belongs to \(\K_{\rm v}\) by \eqref{eq:var-K},
but its depth sum is at least \(B_{\rm v}+\eta\), a contradiction.

\atopstep{Equal-amplitude limit state attaining the maximum}
Choose a point attaining the maximum on \(\K_{\rm v}\) and apply the method of Appendix~\ref{sec:diagonal} to take a single further subsequence of the one giving that point.
Every position obtained by a fixed number of forward steps is allowed in \eqref{eq:var-K}, giving
\(q_0,q_1,\ldots\in\K_{\rm v}\), where \(W(q_h)\le W(q_0)=B_{\rm v}\).
Since \(L_m=o(\sqrt{R_m})\), we have \(L_m/R_m\to0\).
Hence the argument at the end of Appendix~\ref{app:limit-rule} shows that the adjacent relations of Lemma~\ref{lem:limit} still hold.
Applying Lemma~\ref{lem:peak-tie}, at step \(0\) or step \(2\) we obtain an equal-amplitude limit state with depth sum \(B_{\rm v}\).

In the corresponding actual counterexamples, renumber this position as step \(0\), denote the labels of the two main components by \(i<j\),
and the remaining label by \(f\). Define \(\xi_h,Y_h\) by \eqref{eq:real-pair}.
The same derivation as from \eqref{eq:real-pair-zero} to \eqref{eq:real-pair-start},
using the fact that the normalized step terms at step \(0\) tend to zero and \eqref{eq:Ydiff}, gives
\begin{equation}\label{eq:var-start}
 \xi_0/R,\ \xi_1/R\to0,\qquad Y_0/R,\ Y_1/R\to B_{\rm v}.
\end{equation}

\paragraph{Adjacent components and endpoint components}
Below $r_{h+1}=(\mu_h-\lambda_1)/D$, and the three normalized spectral points are $0,t,1$ in order.
Set $\beta=B_{\rm v}/2$, take \(C_8=80\), and fix \(0<\delta<\min\{\beta/4,B_{\rm v}/(32C_8)\}\).
The coefficient \(2\) in the loss estimate \eqref{eq:error} below and the factor \(40\) from Lemma~\ref{lem:sum-back} give \(C_8=2\cdot40\). A loss smaller than \(B_{\rm v}/32\) will leave enough for the strict increase in \eqref{eq:gain}, since \((16/15)(31/32)=31/30>1\).
As long as \(Y_h\ge\beta R\) and \(|\xi_h|\le\delta R\), we can follow the proof of Lemma~\ref{lem:real-rec}.
Indeed, in \eqref{eq:rayleigh-pair-lower} and \eqref{eq:rayleigh-pair-upper},
both relative errors are at most a constant multiple of
\[
 d_*^{-1}\exp(-2Y_h+|\xi_h|)\le\tfrac14\exp(L-3\beta R/2)=O(\ee^{-\beta R}).
\]
Specifically, the ratio of the squared amplitude of the third component to that of the smaller of the two main components is
\(\exp(-2Y_h+|\xi_h|)\). The ratio of spectral differences in the two fractions is at most \(1/d_*\),
and \(L/R\to0\) ensures that eventually \(L\le\beta R/2\), so the error above holds uniformly for all \(h\) satisfying the conditions.
Hence \(r_{h+1}\) lies strictly between the normalized spectral points \(a<b'\) of the two main components.
Let \(i\) be the label corresponding to \(a\), and write \(z_{h+1}=\tfrac12\log[(r_{h+1}-a)/(b'-r_{h+1})]\).
Taking the logarithm of the ratio of the two formulas and using \eqref{eq:amplitude-update} gives
\begin{align}
 z_{h+1}&=-\xi_h+O(\ee^{-\beta R}),\qquad
 \xi_{h+2}=\xi_{h+1}+2z_{h+1},\nonumber\\
 Y_{h+2}&\ge Y_{h+1}-L-2|\xi_h|. \label{eq:error}
\end{align}
The last formula uses
\(\max(p_{h+1,i},p_{h+1,j})\le\log(4D/\Delta_{ij})+2|\xi_h|\) at the end of the proof of Lemma~\ref{lem:real-rec},
where \(\log(4D/\Delta_{ij})\le L\).

Define \(E_h\) by \eqref{eq:real-norm}. Eliminating \(z_{h+1}\) in \eqref{eq:error} gives
\(\xi_{h+2}=\xi_{h+1}-2\xi_h+O(\ee^{-\beta R})\).
As in the proof of Lemma~\ref{lem:energy}, applying \eqref{eq:rec-energy} and the reverse triangle inequality for the norm to the vector formed by two adjacent terms gives
\begin{equation}\label{eq:var-energy}
 |E_{h+2}-\sqrt2 E_{h+1}|\le C_7\ee^{-\beta R},\qquad
 \frac{\ee^{-\beta R}}{d_*}=\tfrac14\exp(L-\beta R)\to0 .
\end{equation}
Compared with the fixed-spectrum case, here we also need to find a time when \(E_h\) is at least a fixed multiple of \(d_*\).
Take \(0<c_{\rm pair}<\min\{\sigma/2,1/16\}\).

\atopstep{The two main components correspond to adjacent eigenvalues}
If \(i,j\) are adjacent, we claim that \(E_1\ge c_{\rm pair}d_*\).
The quantity \(E_1\) is computed from two consecutive logarithmic differences, while \(E\) in the neighborhood definition uses the current logarithmic difference and the coordinate of the reciprocal step size.
By definition \(E_1=E(\xi_1,-\xi_0)\). By \eqref{eq:error} and \eqref{eq:var-energy},
when \(m\) is sufficiently large, \(\sqrt2\,|z_1+\xi_0|\le(\sigma/2)d_*\). If \(E_1<c_{\rm pair}d_*\), then
\[
 E(\xi_1,z_1)\le E_1+E(0,z_1+\xi_0)
  <c_{\rm pair}d_*+(\sigma/2)d_*<\sigma d_* .
\]
Also \(y_1=\exp(-2Y_1)\); from \(Y_1/R\to B_{\rm v}>0\) and \(L/R\to0\), we obtain
\(\log(y_1/d_*^8)=-2Y_1+8\log(1/d_*)\to-\infty\), hence \(y_1<\sigma^2d_*^8\).
We have already proved \(a<r_1<b'\). If the higher adjacent pair is selected, after reflection \(\xi_1,z_1\) both change sign,
and the values of \(E\) and \(y_1\) are unchanged. Thus step \(1\) satisfies all conditions of \eqref{eq:adjacent-neighborhood}, a contradiction.

\atopstep{The two endpoints are the main components}
In this case \(E_1\) can be very small. If \(E_{h+1}<c_{\rm pair}d_*\) and \(Y_h,Y_{h+1}\ge\beta R\),
then by \eqref{eq:energy-lower}, \(|\xi_h|\le\sqrt2 c_{\rm pair}d_*<\delta R\) holds for sufficiently large \(R\).
Hence \eqref{eq:error} can be used at step \(h\), giving
\(|z_{h+1}|\le\sqrt2 c_{\rm pair}d_*+O(\ee^{-\beta R})\le d_*/4\).
The two endpoint spectral points are \(0,1\), so \(r=\ee^{2z}/(1+\ee^{2z})\) satisfies
\(\mathrm dr/\mathrm dz=2r(1-r)\le1/2\). Since \(r=1/2\) at \(z=0\),
we have \(|r_{h+1}-1/2|\le d_*/8\). In particular,
\[
 \sqrt{r_{h+1}(1-r_{h+1})}\ge\tfrac12-d_*/8,\quad
 |r_{h+1}-t|\le d_*/8+|\tfrac12-t|=\tfrac12-7d_*/8 .
\]
Here we used \(d_*=\min(t,1-t)\). By \eqref{eq:real-pair} and the component update \eqref{eq:amplitude-update},
the common factor of the three multipliers cancels, giving
\begin{equation}\label{eq:endpoint-depth-gain}
 Y_{h+2}-Y_{h+1}
 =\log\frac{\sqrt{r_{h+1}(1-r_{h+1})}}{|r_{h+1}-t|}
 \ \ge\ \log\frac{1/2-d_*/8}{1/2-7d_*/8}>0.
\end{equation}
We argue by induction starting from \(h=0\). By \eqref{eq:var-start}, initially \(Y_0,Y_1\ge\beta R\).
As long as \(E_{h+1}<c_{\rm pair}d_*\), the formula above gives \(Y_{h+2}>Y_{h+1}\ge\beta R\),
so the two \(Y\) lower bounds required for the next step still hold. For each fixed counterexample,
the right-hand side of \eqref{eq:endpoint-depth-gain} is a positive number independent of \(h\).
If the threshold is never reached, summing this formula step by step gives \(Y_h\to\infty\), contradicting \(Y_h\le W_h\le R\).

\atopstep{A unified starting point for the two cases}
Take \(\omega=\min\{h\ge1:E_h\ge c_{\rm pair}d_*\}\). If \(\omega=1\), keep the existing numbering.
If \(\omega>1\), by the estimate \eqref{eq:var-energy} at \(h=\omega-2\),
\[
 E_\omega\le\sqrt2 E_{\omega-1}+C_7\ee^{-\beta R}
 \le\sqrt2 c_{\rm pair}d_*+o(d_*)=O(d_*).
\]
Hence \(|\xi_{\omega-1}|+|\xi_\omega|\le2E_\omega=o(R)\), and during the waiting period \(Y_\omega\ge Y_{\omega-1}\ge Y_1\).
Rename steps \(\omega-1,\omega\) as steps \(0,1\), respectively, with the scale \(R\) unchanged. In both cases we have
\(\xi_0,\xi_1=o(R)\), \(Y_0,Y_1\ge(B_{\rm v}-o(1))R\), and \(E_1\ge c_{\rm pair}d_*\).
By \(Y_h\le W_h\) and \eqref{eq:uniform-peak}, in the new numbering we also have \(Y_0/R,Y_1/R\to B_{\rm v}\).
Indeed, for any \(\eta>0\), when \(m\) is sufficiently large, the two values of \(Y_h/R\) at steps \(0\) and \(1\) in the new numbering are at most \(B_{\rm v}+\eta\).
Combining with the lower bounds above gives these two limits. This argument allows the waiting time to vary with the counterexample.

\paragraph{The logarithmic amplitude gap reaches a fixed proportion of the scale}
Starting from \(E_1\ge c_{\rm pair}d_*\), let \(N\) be the first time satisfying \(Y_N\le\beta R\) or \(|\xi_N|\ge\delta R\).
If neither condition is ever satisfied, first set \(N=+\infty\).
By the initial-value estimate just obtained, for sufficiently large \(R\), neither of the first two steps satisfies a stopping condition.
If \(1\le h<N\) and \(E_h\ge c_{\rm pair}d_*\), applying \eqref{eq:var-energy} at step \(h-1\) gives
\[
 \frac{E_{h+1}}{E_h}\ge\sqrt2-\frac{C_7\ee^{-\beta R}}{c_{\rm pair}d_*}
 \ge13/10=\gamma_E.
\]
The last step holds for sufficiently large \(R\), uniformly in \(h\). Starting from \(E_1\), the growth continues until \(E_N\).
This growth guarantees that a stopping time exists; otherwise \(|\xi_h|<\delta R\) would keep \(E_h\) bounded.
By \eqref{eq:error}, \(|\xi_N|\le3\delta R+O(\ee^{-\beta R})\), hence \(E_N\le5\delta R\).
From \(c_{\rm pair}d_*\,\gamma_E^{N-1}\le5\delta R\) and Lemma~\ref{lem:sum-back},
\[
 N=O(L+\log R),\qquad \sum_{h=0}^{N}|\xi_h|\le40\delta R .
\]
Since \(L=o(\sqrt R)\) and \(\log R=o(\sqrt R)\), we obtain \(NL=O(L^2+L\log R)=o(R)\).
For \(2\le h\le N\), summing the last formula of \eqref{eq:error} from step \(0\) to step \(h-2\) gives
\[
 Y_h\ge Y_1-(h-1)L-2\sum_{j=0}^{h-2}|\xi_j|
 \ge Y_1-NL-80\delta R .
\]
Combining with the lower bounds on \(Y_0,Y_1\) from the renumbering and \(C_8=80\), we obtain
\[
 Y_h\ge(B_{\rm v}-C_8\delta-o(1))R,\qquad 0\le h\le N .
\]
By the initial choice of \(\delta\), \(C_8\delta<B_{\rm v}/32\). This lower bound rules out \(Y_N\le\beta R\).
Hence \(N\) is the first time \(|\xi_N|\) reaches \(\delta R\).
The two starting terms \(\xi_0,\xi_1\) are both \(o(R)\); by \eqref{eq:error},
if \(N\) remained bounded along a subsequence, then \(\xi_N=o(R)\), a contradiction. Hence \(N\to\infty\).

\paragraph{Contradiction after the switch}
Since \(N\to\infty\), eventually \(N\ge6\). Below we write the step indices used in this limit back in the original numbering of the \(m\)-th counterexample.
Let \(v_m\) denote the original step index of step \(0\) in \eqref{eq:var-start} in the \(m\)-th counterexample, and write \(\omega=\omega_m,\ N=N_m\).
After the waiting period ends, step \(0\) corresponds to the original step \(v_m+\omega_m-1\).
Going another \(N_m-6\) steps from this step gives the original step number \(v_m+\omega_m-1+N_m-6\).
It is a nonnegative integer, and all subsequent steps exist.
Apply the method of Appendix~\ref{sec:diagonal} to take a common subsequence with this position as the new step \(0\), obtaining
\[
 \bar q_j=\lim_{m\to\infty}q_{m,\,v_m+\omega_m-1+N_m-6+j}\in\K_{\rm v}\qquad(j\ge0).
\]
By Appendix~\ref{app:limit-rule}, the resulting limit sequence satisfies the adjacent relations of Lemma~\ref{lem:limit}.
Each \(\bar q_j\) satisfies \eqref{eq:var-K} regardless of how long the waiting period lasted, so
we have \(\bar W_j=W(\bar q_j)\le B_{\rm v}\).
Here \(\bar W_j,\bar Y_j,\bar\xi_j\) are all computed from the new limit depths. As in the proof of \eqref{eq:gain-contradiction},
dividing the estimates for original steps \(N-6,\ldots,N\) by \(R\) and taking limits gives
\[
 |\bar\xi_6|\ge\delta,\quad |\bar\xi_j|\le3\delta,\quad
 \bar Y_j\ge B_{\rm v}-C_8\delta,\quad
 \bar Y_j-|\bar\xi_j|/2>0\qquad(0\le j\le6).
\]
The last inequality follows from \(C_8\delta<B_{\rm v}/32\) and \(\delta<\beta/4=B_{\rm v}/8\).
Hence in steps \(0\) through \(6\), component \(f\) is always strictly smallest, and the depths of the two main components at step \(6\) are different.
By Lemma~\ref{lem:six}, there exist \(s\in\{1,2,3\}\) and \(r>6\) such that
\[
 B_{\rm v}\ge \bar W_r\ge\tfrac{16}{15}\bar W_s\ge\tfrac{16}{15}\bar Y_s
 \ge\tfrac{16}{15}(B_{\rm v}-C_8\delta)>B_{\rm v} .
\]
This contradicts that \(B_{\rm v}\) is the maximum depth sum on \(\K_{\rm v}\), so \eqref{eq:uniform} holds.
\end{proof}
\subsection{Substituting the common upper bound into the angle and probability estimates}\label{app:uniform-prob}
For the rest of this appendix let \(\epsilon=0\), and use the coordinates in \eqref{eq:phys}.
\begin{lemma}[Angle restriction valid uniformly for varying spectra]\label{lem:angle-all}
There exist absolute constants \(A_*,C_{10}>0\); let \(H_{\rm ang}=\exp(A_*L^2)\).
For all full-spectrum initial points with finite states satisfying \eqref{eq:finite}, we have
\begin{equation}
 R_0\le H_{\rm ang}\tau_\kappa u
 \quad\text{or}\quad
 |\theta-\arctan b_\kappa|\le C_{10}
       \left(\frac{H_{\rm ang}\tau_\kappa u}{R_0}\right)^{\min(1,\alpha)}.          \label{eq:angle}
\end{equation}
\end{lemma}
\begin{proof}
Assume \(R_0>H_{\rm ang}\tau_\kappa u\). By \eqref{eq:phys}, after dividing by \(\lambda_3\), the maximum amplitude of the two higher spectral points
is at least \(d_*R_0/\sqrt2\), and the amplitude of the lowest spectral point is \(\tau_\kappa u\),
so \(F_0\ge X_{0,1}\ge\log(d_*H_{\rm ang}/\sqrt2)\).
Take \(A_*\) sufficiently large; by \eqref{eq:uniform} of Lemma~\ref{lem:uniform}, the initial state must lie in one of the two adjacent equal-amplitude neighborhoods. Since \(\tau_\kappa u\) is much smaller than the maximum of the other two amplitudes,
the state cannot lie in the neighborhood dominated by the smallest and middle eigenvalues. Hence the initial state lies in \(\D_\ell\). In this neighborhood the ratio of \(b_\kappa v\) to \(w\) lies between \(1/2\) and \(2\).
Here choose \(A_*\) so that \(A_*L^2+\log(d_*/\sqrt2)>C_5L^2\),
because \(\log(1/d_*)< L\) and \(L\ge\log 8\); such an absolute constant exists.
Following the derivation in Lemma~\ref{lem:angle}, we obtain
\[
 y_0\le C(\tau_\kappa u/(d_* R_0))^2,\qquad
 |\theta-\arctan b_\kappa|\le|\xi_0|/2 .
\]
At the first step \(n\) of leaving \(\D_\ell\), using \eqref{eq:exit-bounds} (with \(\sigma_t=\sigma\)) gives \(|\mathbf Z_n|\le C\sigma d_*\),
\(y_n\le C\sigma^2 d_*^6\), so this step is also outside the other adjacent neighborhood.
From \(W\ge X_1-(X_2+X_3)/2=-\frac12\log y_n\) and \eqref{eq:uniform},
\(y_n\ge\exp(-C_{13}L^2)\).
Up to this point the derivation of \eqref{eq:reverse} applies completely. Below we estimate the sum in it.
Take \(\beta=\min(1,\alpha)/2\); then \(\gamma^\beta\le\nu\).
From \(y_j\le C\gamma^{j-n}\),
\(\sum_{j<n}\nu^{-j}y_j\le C\gamma^{-\beta n}\sum_{j<n}\gamma^{-(1-\beta)(n-j)}
\le Cd_*^{-1}\gamma^{-\beta n}\).
The formula above uses \(\nu^{-j}\le\gamma^{-\beta j}\) and
\(\sum_{r\ge1}\gamma^{-(1-\beta)r}=1/(\gamma^{1-\beta}-1)\le1/(2d_*)\),
the latter following from \((1-\beta)\log\gamma\ge2d_*\).
Also \(\nu^{-n}\le\gamma^{-\beta n}\le C(y_0/y_n)^\beta\).
Combining the upper bound on \(y_0\) with the lower bound on \(y_n\) gives
\[
 |\theta-\arctan b_\kappa|\le
 Cd_*^{-2-2\beta}\exp(C_{13}\beta L^2)(\tau_\kappa u/R_0)^{2\beta}.
\]
From \(\log\eta\le L\) we have \(2\beta\ge(\log\sqrt2)/L\), and \(\log d_*^{-1}<L\).
Hence \((2+2\beta)\log d_*^{-1}\le3L\le(3/\log\sqrt2)\,2\beta L^2\).
Thus, in addition to the lower bounds used to ensure entry near \(P_{23}\), it suffices to require \(A_*\ge C_{13}/2+3/\log\sqrt2\). Indeed, exponentiating the last inequality gives
\[
 d_*^{-2-2\beta}\exp(C_{13}\beta L^2)\le H_{\rm ang}^{2\beta},
\]
which yields \eqref{eq:angle}.
\end{proof}
\begin{proof}[Proof of \eqref{eq:uniform-prob} in Theorem~\ref{thm:prob}]
For each given spectrum, Lemma~\ref{lem:finite} shows that, except for a spherical zero-area set,
all full-spectrum initial points that are not root-superlinearly convergent satisfy \eqref{eq:finite}.
This zero-area conclusion is used spectrum by spectrum, while the constants in the probability bound are uniform over all spectra satisfying the conditions.
Hence we can apply \eqref{eq:angle} of Lemma~\ref{lem:angle-all}. Let \(\rho_t=\min(1,\alpha)\); given \(Z\),
if \(H_{\rm ang}Z/\kappa\ge1\), use \(1\le(H_{\rm ang}Z/\kappa)^{\rho_t}\),
otherwise use the angle-interval width bound.
Since \(0<\rho_t\le1\), we have \(Z^{\rho_t}\le1+Z\).
And \(\mathbb E[Z]=\int_0^\infty z(1+z^2)^{-3/2}\,\mathrm dz=1\), hence
\(\Prob(\mathcal N)\le C(H_{\rm ang}/\kappa)^{\rho_t}\).
The inequality \(\log\eta\le L\) gives \(\rho_t\ge(\log\sqrt2)/L\).
Indeed \(\eta=(1+t)/(1-t)\le 2/d_*\), while \(L\ge\log8>\log\sqrt2\).
When \(\log\kappa\ge2A_*L^2\), we have \(H_{\rm ang}\le\sqrt\kappa\) and hence
\[
 \Prob(\mathcal N)\le C\kappa^{-\rho_t/2}
 \le C\exp\left(-\frac{\log\sqrt2}{2}\frac{\log\kappa}{L}\right).
\]
Taking \(C_{\rm th}=2A_*\), \(C_0=C\) and \(c_0=(\log\sqrt2)/2\) proves \eqref{eq:uniform-prob}.
\end{proof}
\subsection{A region of initial points that can be described directly}\label{app:cone}
Fix \(t\) and an orthonormal eigenbasis. To apply \eqref{eq:fixed-angle},
and take \(M>0\) and \(0<\omega<\pi/4\). Consider full-spectrum initial points satisfying
\begin{equation}\label{eq:cone}
 u\le M\sqrt{v^2+w^2},\qquad
 |\arctan(w/v)-\arctan t|\ge\omega
\end{equation}
There exists \(\kappa_0\), depending only on \(t,M,\omega\),
such that for every \(\kappa\ge\kappa_0\) these initial points all produce root-superlinear convergence.
Indeed, \(\tau_\kappa u/R_0\le M/\kappa\),
and \(|\arctan b_\kappa-\arctan t|\le1/\kappa\).
When \(\kappa\) is sufficiently large, the angle difference is at least \(\omega/2\),
\(C_t\tau_\kappa u/R_0\le C_tM/\kappa<1\),
and when \(\alpha\le2\) we further take \(C_t(M/\kappa)^\alpha<\omega/2\),
which rules out the second case of \eqref{eq:fixed-angle}.
For uniform directions, the probability of \(Z\le M\) is \(M/\sqrt{1+M^2}\) by \eqref{eq:Z}.
The interval \(|\theta-\arctan t|<\omega\) has length at most \(2\omega\) in \((0,\pi/2)\), so its probability is at most \(4\omega/\pi\).
By independence, the proportion of any Euclidean ball centered at \(x_*\) occupied by \eqref{eq:cone} is therefore at least
\[
 \frac{M}{\sqrt{1+M^2}}\left(1-\frac{4\omega}{\pi}\right).
\]
For example, when \(M=10\) and \(\omega=\pi/400\), the ratio is at least \(9.9/\sqrt{101}>98.5\%\).
For each fixed non-equidistant relative spectral gap, when the condition number is sufficiently large the whole region lies in the root-superlinear initial-point open set of Corollary~\ref{cor:open}.

\end{document}